\documentclass[11pt,a4paper,reqno]{amsart}
\usepackage[T1]{fontenc}
\usepackage{lmodern}
\usepackage{amssymb,esint,needspace,booktabs,mathtools}
\usepackage[width=164mm,height=255mm,centering,headheight=14pt,headsep=7mm]{geometry}
\usepackage[expansion=false]{microtype}
\usepackage{xcolor,ragged2e,tikz}
\usetikzlibrary{arrows}
\usepackage[font=small,labelfont=bf,labelsep=period]{caption}
\definecolor{link}{RGB}{22,57,91}
\usepackage[colorlinks,allcolors=link,bookmarksnumbered=true,
  pdfauthor={Da Liu and Shujun Shi},
  pdftitle={Sharp solvability thresholds and radial multiplicity for Lane--Emden equations with a gradient term},
  pdfsubject={Entire solutions, solvability thresholds and radial multiplicity},
  pdfkeywords={Liouville theorem, gradient source, gradient absorption, radial fold, critical exponent, radial multiplicity}]{hyperref}
\usepackage{bookmark}
\makeatletter
\renewcommand{\paragraph}{\@startsection{paragraph}{4}%
  \z@\z@{-\fontdimen2\font}{\normalfont\bfseries}}
\makeatother
\allowdisplaybreaks[1]
\AtBeginDocument{\lefthyphenmin=3\righthyphenmin=3\hyphenpenalty=300}
\numberwithin{equation}{section}
\newtheorem{theorem}{Theorem}[section]
\newtheorem{lemma}[theorem]{Lemma}
\newtheorem{proposition}[theorem]{Proposition}
\newtheorem{corollary}[theorem]{Corollary}
\theoremstyle{definition}

\theoremstyle{remark}
\newtheorem{remark}[theorem]{Remark}

\newcommand{\R}{\mathbb R}
\newcommand{\Rn}{\mathbb R^n}
\newcommand{\Sn}{\mathbb S^{n-1}}
\newcommand{\dd}{\,\mathrm d}
\newcommand{\dx}{\,\mathrm dx}
\newcommand{\dr}{\,\mathrm{d}r}
\newcommand{\ds}{\,\mathrm ds}
\newcommand{\eps}{\varepsilon}
\newcommand{\M}{\mathcal M}
\newcommand{\N}{\mathcal N}
\newcommand{\F}{\mathcal F}
\newcommand{\loc}{\mathrm{loc}}
\newcommand{\sphere}{|\Sn|}
\newcommand{\B}{\mathrm B}
\newcommand{\norm}[1]{\left\lVert #1\right\rVert}
\DeclareMathOperator{\arsinh}{arsinh}

\DeclareMathOperator{\tr}{tr}

\newcommand{\Sph}{\mathbb S^n}
\newcommand{\dvol}{\dd\sigma}

\newcommand{\Bs}{\mathcal B}
\newcommand{\A}{\mathcal A}
\newcommand{\T}{\mathcal T}
\newcommand{\LS}{\mathcal L}
\newcommand{\Res}{\mathcal R}
\newcommand{\Err}{\mathcal E}
\newcommand{\grad}{\nabla_{\Sph}}

\DeclareMathOperator{\sech}{sech}

\newcommand{\figMain}{\ref*{thm:L}}
\newcommand{\figBranch}{\ref*{thm:gap}}
\newcommand{\LiouvilleDiagram}{%
\begin{tikzpicture}[
    x=25.5mm,y=25.5mm,
    trim left=25.5mm,trim right=163.5mm,
    every node/.style={inner sep=0pt,outer sep=0pt},
    tick/.style={font=\fontsize{8}{9}\selectfont,text=figInk},
    inplot/.style={font=\fontsize{8}{10}\selectfont\sffamily,align=center},
    key/.style={anchor=base west,font=\fontsize{9}{10}\selectfont\sffamily,
                text=figInk},
    formula/.style={anchor=base west,font=\fontsize{9}{10}\selectfont,
                    text=figInk},
    group/.style={anchor=base west,font=\fontsize{10}{11}\selectfont\sffamily\bfseries},
    bandedge/.style={draw=figSlate,line width=.48pt,dash pattern=on 1pt off 1.6pt},
    oldedge/.style={line width=.53pt,dash pattern=on 2.2pt off 1.6pt},
    greenedge/.style={draw=figTeal,line width=1.15pt},
    balance/.style={draw=figViolet,line width=1.08pt},
    quadratic/.style={draw=figBlue,line width=.82pt,
                      dash pattern=on 4.4pt off 1.5pt on .9pt off 1.5pt},
    approach/.style={draw=figRed,line width=.92pt,
                    -stealth},
    axis/.style={line width=.57pt,draw=figInk,-stealth}
  ]
  \definecolor{figInk}{HTML}{142F43}
  \definecolor{figGreen}{HTML}{C6EEE1}
  \definecolor{figTeal}{HTML}{00665A}
  \definecolor{figStrip}{HTML}{E6EDF2}
  \definecolor{figSlate}{HTML}{577289}
  \definecolor{figHW}{HTML}{A3C2EB}
  \definecolor{figBlue}{HTML}{1D416E}
  \definecolor{figLZ}{HTML}{FFE8AC}
  \definecolor{figGold}{HTML}{926311}
  \definecolor{figBGV}{HTML}{F7B16E}
  \definecolor{figOchre}{HTML}{8D4305}
  \definecolor{figViolet}{HTML}{6A3198}
  \definecolor{figPink}{HTML}{FBE4E2}
  \definecolor{figRed}{HTML}{A22B3D}
  \path[use as bounding box] (.695,-.245) rectangle (6.73,3.83);
  \def\figmaxr{4.14}
  \def\figmaxq{3.62}
  \fill[figGreen] (1,0) rectangle (3,3);
  \fill[figStrip] (1,0) rectangle (2,\figmaxq)
                  (1,0) rectangle (\figmaxr,{4/3});
  \fill[figPink] (3,\figmaxq)--(3,1.5)--
     plot[domain=3:4.14,samples=80,variable=\t] (\t,{2*\t/(\t+1)})
     --(\figmaxr,\figmaxq)--cycle;
  \draw[oldedge,figRed] (3,3)--(3,\figmaxq);
  \draw[oldedge,figRed] plot[domain=3:4.14,samples=75,variable=\t]
                 (\t,{2*\t/(\t+1)});
  \fill[figHW] (1,0)--(1,{7/3})--({5/3},{7/3})
      arc[start angle=90,end angle=0,radius=2/3]--({7/3},0)--cycle;
  \fill[figLZ] (1,0) rectangle ({7/3},{5/3});
  \fill[figBGV] (1,1) rectangle ({7/3},1.5);
  \draw[oldedge,figBlue] (1,{7/3})--({5/3},{7/3})
      arc[start angle=90,end angle=0,radius=2/3];
  \draw[oldedge,figGold] (1,{5/3})--({7/3},{5/3})--({7/3},0);
  \draw[oldedge,figOchre] (1,1)--({7/3},1)--({7/3},1.5)--(1,1.5);
  \draw[bandedge] (2,0)--(2,\figmaxq) (1,{4/3})--(\figmaxr,{4/3});
  \draw[quadratic] (1,2)--(3,2);
  \draw[greenedge] (1,3)--(3,3)--(3,0);
  \draw[balance,preaction={draw=white,line width=2.1pt}]
       plot[domain=1:3,samples=120,variable=\t] (\t,{2*\t/(\t+1)});
  \draw[approach] (2.44,3.275)--(2.978,3.275);
  \node[inplot,text=figRed] at (2.69,3.43) {$p\uparrow 3$};
  \node[inplot,text=figSlate] at (1.5,3.31) {$p\le 2$};
  \node[inplot,text=figSlate] at (3.57,.64) {$q\le 4/3$};
  \node[inplot,text=figTeal] at (2.515,2.59) {\bfseries Theorem~\figMain};
  \node[inplot,text=figTeal,anchor=north east] at (2.725,2.94) {$(3,3)$};
  \node[inplot,text=figBlue] at (1.5,2.165) {He--Wang};
  \node[inplot,text=figGold!75!black] at (1.50,.535) {Liang--Zhang};
  \node[inplot,text=figOchre!78!black,font=\sffamily\fontsize{8}{9}\selectfont]
       at (1.697,1.10) {BGV, FSZ};
  \node[inplot,text=figRed,align=center] at (3.57,2.55) {Positive\\radial solutions};
  \draw[axis] (1,0)--(4.245,0) node[right=2pt,text=figInk] {$p$};
  \draw[axis] (1,0)--(1,3.735) node[above=1.6pt,text=figInk] {$q$};
  \foreach \v/\lab in {1/1,1.666667/{5/3},2/2,2.333333/{7/3},3/3,4/4}
    \draw[figInk,line width=.5pt] (\v,0)--++(0,-.047)
       node[tick,below=2.1pt] {$\lab$};
  \foreach \v/\lab in {0/0,1/1,1.333333/{4/3},1.5/{3/2},1.666667/{5/3},2/2,2.333333/{7/3},3/3}
    \draw[figInk,line width=.5pt] (1,\v)--++(-.047,0)
       node[tick,left=1.9pt] {$\lab$};
  \filldraw[draw=figTeal,fill=white,line width=.8pt]
      (1,3) circle[radius=1.65pt] (3,0) circle[radius=1.65pt];
  \filldraw[draw=figViolet,fill=white,line width=.75pt] (1,1) circle[radius=1.6pt];
  \fill[figViolet] (3,1.5) circle[radius=2.0pt];
  \filldraw[fill=figTeal,draw=white,line width=.45pt] (3,3) circle[radius=2.55pt];
  \node[anchor=west,font=\fontsize{9}{10}\selectfont\sffamily\bfseries,text=figInk]
     at (1.12,3.76) {(a) Global exponent ranges};
  \draw[figInk,line width=.48pt,dash pattern=on 1.5pt off 1.5pt]
     (2.78,2.81) rectangle (3.04,3.195);
  \node[font=\fontsize{7.5}{9}\selectfont\bfseries,text=figInk,anchor=west,
    fill=white,inner sep=1pt] at (3.071,3.09) {(b)};
  \def\figKeyX{4.47}
  \def\figTextX{4.735}
  \node[group,text=figSlate] at (\figKeyX,3.69) {No positive supersolutions};
  \draw[figSlate!45,line width=.4pt] (4.47,3.625)--(6.695,3.625);
  \foreach \v/\fc/\sc in {3.425/figStrip/figSlate,2.815/figGreen/figTeal,
         2.475/figHW/figBlue,2.135/figLZ/figGold,1.795/figBGV/figOchre,
         .485/figPink/figRed}
     \draw[draw=\sc,fill=\fc,line width=.55pt] (\figKeyX,\v) rectangle ++(.188,.105);
  \node[key] at (\figTextX,3.43) {Known supersolution criterion};
  \node[formula] at (\figTextX,3.28) {$p\le 2\quad\text{or}\quad q\le 4/3$};
  \node[group,text=figTeal] at (\figKeyX,3.08) {No positive solutions};
  \draw[figSlate!45,line width=.4pt] (4.47,3.015)--(6.695,3.015);
  \node[key] at (\figTextX,2.82) {\bfseries Theorem~\figMain(i)};
  \node[formula] at (\figTextX,2.67) {$1<p\le 3,\quad 0<q\le3$};
  \node[key] at (\figTextX,2.48) {He--Wang};
  \node[formula] at (\figTextX,2.33) {$(p-5/3)_+^2+(q-5/3)_+^2<4/9$};
  \node[key] at (\figTextX,2.14) {Liang--Zhang};
  \node[formula] at (\figTextX,1.99) {$1<p<7/3,\quad 0<q<5/3$};
  \node[key] at (\figTextX,1.80) {Bidaut-V\'eron et al., Filippucci et al.};
  \node[formula] at (\figTextX,1.65) {$1<p<7/3,\quad 1<q<3/2$};
  \draw[balance] (\figKeyX,1.50)--++(.188,0);
  \node[key] at (\figTextX,1.46) {Ma--Wu--Zhang};
  \node[formula] at (\figTextX,1.31) {$q=q_{\mathrm b}(p)=2p/(p+1),\quad 1<p\le 3$};
  \draw[quadratic] (\figKeyX,1.16)--++(.20,0);
  \node[key] at (\figTextX,1.12) {Li--Zhang via substitution};
  \node[formula] at (\figTextX,.97) {$q=2,\quad 1<p\le 3$};
  \node[group,text=figRed] at (\figKeyX,.75) {Positive radial solutions};
  \draw[figSlate!45,line width=.4pt] (4.47,.685)--(6.695,.685);
  \node[key] at (\figTextX,.49) {Bidaut-V\'eron et al. and scaling};
  \node[formula] at (\figTextX,.34) {$p>3,\quad q>q_{\mathrm b}(p)$};
  \draw[approach] (\figKeyX,.16)--++(.202,0);
  \node[key] at (\figTextX,.12) {\bfseries Theorems~\figBranch\ and~\ref*{thm:multi}};
  \node[formula] at (\figTextX,-.03) {Fixed $q>3$, \enspace $p\uparrow 3$};
\end{tikzpicture}%
}

\newcommand{\LocalFoldDiagram}{%
\begin{tikzpicture}[
 x=10mm,y=10mm,
 trim left=5.2mm,trim right=143.2mm,
 font=\fontsize{9}{11}\selectfont,
 every node/.style={inner sep=1pt,outer sep=0pt},
 foldaxis/.style={draw=foldInk,line width=.65pt,-stealth},
 foldedge/.style={draw=foldRed,line width=1.1pt},
 foldkey/.style={anchor=west,inner xsep=0pt,align=left,text=foldInk,font=\fontsize{9}{10.5}\selectfont\sffamily},
 foldmath/.style={anchor=west,inner xsep=0pt,align=left,text=foldInk,font=\fontsize{9}{11}\selectfont}
 ]
 \definecolor{foldInk}{HTML}{142F43}
 \definecolor{foldOld}{HTML}{C6EEE1}
 \definecolor{foldNew}{HTML}{80C9BB}
 \definecolor{foldTeal}{HTML}{00665A}
 \definecolor{foldPink}{HTML}{EF9292}
 \definecolor{foldRed}{HTML}{A22B3D}
 \path[use as bounding box] (0,-.16) rectangle (15.4,5.8);
 \node[anchor=west,inner sep=0pt,font=\fontsize{9}{10}\selectfont\sffamily\bfseries,text=foldInk]
   at (.826,5.1416) {(b) Local fold near $(3,3)$, $p\le3$};
 \fill[foldOld] (.52,.20) rectangle (7.15,1.10);
 \fill[foldNew] (.52,1.10) rectangle (7.15,4.80);
 \fill[foldPink] (7.15,1.10)
    plot[domain=0:3.70,samples=100,variable=\t] ({7.15-.275*\t*\t},{1.10+\t})
    --(7.15,4.80)--cycle;
 \draw[foldTeal,line width=.8pt] (.52,1.10)--(7.15,1.10);
 \draw[foldTeal,line width=.8pt] (7.15,.20)--(7.15,1.10);
 \draw[foldRed,densely dashed,line width=.9pt] (7.15,1.10)--(7.15,4.80);
 \draw[foldedge] plot[domain=0:3.70,samples=100,variable=\t] ({7.15-.275*\t*\t},{1.10+\t});
 \draw[foldaxis] (.52,.20)--(7.55,.20) node[right] {$p$};
 \draw[foldaxis] (.52,.20)--(.52,5.08) node[above=1.6pt,inner sep=0pt,font=\normalsize,text=foldInk] {$q$};
 \draw[foldInk,line width=.5pt] (.47,1.10)--(.57,1.10) node[left=4pt] {$3$};
 \draw[foldInk,line width=.5pt] (7.15,.15)--(7.15,.25) node[below=3pt] {$3$};
 \filldraw[fill=foldTeal,draw=white,line width=.45pt] (7.15,1.10) circle[radius=2.2pt];
 \node[anchor=north east,font=\fontsize{8}{9}\selectfont,text=foldTeal] at (7.10,1.07) {$(3,3)$};
 \node[align=center,font=\fontsize{9}{11}\selectfont\sffamily\bfseries,text=foldTeal]
    at (2.25,3.05) {No positive\\solutions};
 \node[align=center,font=\fontsize{8.5}{10}\selectfont\sffamily\bfseries,text=foldRed!55!black]
    at (6.045,4.17) {$\geq 2$ radial\\solutions};
 \def\foldKeyX{9.3685}
 \def\foldTextX{10.04425}
 \draw[draw=foldTeal,fill=foldOld,line width=.5pt] (\foldKeyX,4.64) rectangle ++(.4794,.26775);
 \node[foldkey] at (\foldTextX,4.78) {Nonexistence by Theorem~\figMain(i)};
 \node[foldmath] at (\foldTextX,4.43) {$p\le3,\ q\le3$ (local part)};
 \draw[draw=foldTeal,fill=foldNew,line width=.5pt] (\foldKeyX,3.74) rectangle ++(.4794,.26775);
 \node[foldkey] at (\foldTextX,3.88) {\bfseries Nonexistence by Theorem~\ref*{th:main}};
 \node[foldmath] at (\foldTextX,3.53) {$3<q<3+\eta_4,\ \ p<3-\F(q-3)$};
 \draw[foldedge] (\foldKeyX,2.98)--++(.4794,0);
 \node[foldkey] at (\foldTextX,2.98) {\bfseries Unique up to translation on the fold};
 \node[foldmath] at (\foldTextX,2.63) {$3<q<3+\eta_4,\ \ p=3-\F(q-3)$};
 \draw[draw=foldRed,fill=foldPink,line width=.5pt] (\foldKeyX,1.94) rectangle ++(.4794,.26775);
 \node[foldkey] at (\foldTextX,2.08) {\bfseries At least two fast-decaying};
 \node[foldkey] at (\foldTextX,1.73) {\bfseries radial solutions (Theorem~\ref*{th:main})};
 \node[foldmath] at (\foldTextX,1.38) {$3<q<3+\eta_4,\ \ 3-\F(q-3)<p<3$};
 \draw[foldRed,densely dashed,line width=.9pt] (\foldKeyX,.83)--++(.4794,0);
 \node[foldkey] at (\foldTextX,.83) {Existence at $p=3$, $3<q<3+\eta_4$};
 \node[foldmath,font=\fontsize{8}{10}\selectfont] at (\foldTextX,.46) {No multiplicity assertion on this edge};
\end{tikzpicture}%
}
\DeclareCaptionFont{legendtext}{\fontsize{10pt}{10.8pt}\selectfont}

\title[Sharp solvability thresholds and radial multiplicity]{Sharp solvability thresholds and radial multiplicity\\ for Lane--Emden equations with a gradient term}

\author{Da Liu}
\address[Da Liu]{School of Mathematical Sciences, Harbin Normal University, Harbin 150025, Heilongjiang Province, China}
\email{\href{mailto:2024400034@stu.hrbnu.edu.cn}{2024400034@stu.hrbnu.edu.cn}}

\author{Shujun Shi}
\address[Shujun Shi, corresponding author]{School of Mathematical Sciences, Harbin Normal University, Harbin 150025, Heilongjiang Province, China}
\email{\href{mailto:shjshi@hrbnu.edu.cn}{shjshi@hrbnu.edu.cn}}

\makeatletter
\@namedef{subjclassname@2020}{%
	\textup{2020} Mathematics Subject Classification}
\makeatother

\begin{document}
\begin{abstract}
We study nonnegative classical solutions of $-\Delta u=u^p+M|\nabla u|^q$
in $\Rn$, where $n\ge3$, $p>1$, $q>0$ and $M\ne0$.
Let $P=(n+2)/(n-2)$. Without assuming symmetry, decay or finite energy, we prove
that for fixed $M$ and $q$, all such solutions vanish for every $1<p\le P$
if and only if $M(q-P)\le0$. For $M<0$ and $1<q<p$, the nonpositivity
of an explicit discriminant also implies that $u\equiv0$. Near $(P,P)$ with $p<P$,
positive solutions exist precisely when $Ms>0$ and $P-p\le\F(s)$,
where $s=q-P$ and $\F(s)=\Gamma_ns^2-\Lambda_ns^3+O(s^4)$ with
$\Gamma_n,\Lambda_n>0$. At the fold, the positive solution is radial
and unique up to translation. Fix $q>P$. As $p\uparrow P$, the
second smallest admissible positive coefficient for radial solutions
with central value one is asymptotic to twice the smallest.
Moreover, the number of fast-decaying positive radial solutions with distinct central values is bounded below by a positive multiple of \((P-p)^{-1}\) as \(p\uparrow P\), uniformly in \(M>0\).
\end{abstract}
\maketitle
\markboth{Da Liu and Shujun Shi}{Sharp solvability thresholds and radial multiplicity}

\section{Introduction}\label{sec:intro}
We study entire solutions of
\begin{equation}\label{eq:main}
 -\Delta u=u^p+M|\nabla u|^q\quad\text{in }\Rn,\qquad
 n\ge3,\quad p>1,\quad q>0,\quad M\in\R .
\end{equation}
Throughout, solutions of \eqref{eq:main} are nonnegative and classical.
The gradient term is a source for $M>0$ and an absorption term for $M<0$.
In the latter case we obtain the stationary Chipot--Weissler equation
$-\Delta u+|M|\,|\nabla u|^q=u^p$. Let
\[
P=\frac{n+2}{n-2}
\]
denote the Sobolev critical exponent. For $M=0$, Gidas and Spruck \cite{GS} proved the nonexistence of
positive solutions for $1<p<P$, while Caffarelli, Gidas and Spruck
\cite{CGS} classified all positive solutions at $p=P$ as critical
bubbles. Chen and Li \cite{CL91} gave an alternative proof of this
classification via the method of moving planes. In this paper, we show that for $M\ne0$, the Sobolev exponent
$P$ also serves as a critical threshold for the gradient exponent
$q$. We further investigate how the sign of $M$ affects
solvability near $(P,P)$ and establish quantitative multiplicity
results for positive radial solutions.

\subsection{Background and open questions}\label{sec:previous}
For $A>0$, the dilation $u(x)\mapsto Au(A^{(p-1)/2}x)$
preserves the coefficient of $u^p$ and replaces $M$ by
$MA^{-\kappa}$, where $\kappa=\kappa(p,q)=(p+1)q/2-p$.
Thus, for $M\ne0$, equation \eqref{eq:main} is invariant
under this dilation if and only if $q=q_{\mathrm b}(p):=2p/(p+1)$.
Away from this curve, any nonzero $M$ can be normalized
to $\pm1$ by scaling. On the scaling-invariant curve, Bidaut-V\'eron,
Garc\'ia-Huidobro and V\'eron (BGV)
\cite[Theorems~C and~E]{BGV} proved nonexistence of positive
solutions for sufficiently large positive $M$ and, when
$1<p<P$, for sufficiently small $|M|$.
For a correction to part~2 of their Theorem~B$'$, see \cite{BGVcorr}.
Ma, Wu and Zhang \cite[Theorem~1.4]{MWZ} established
nonexistence for all $M>0$ and $1<p\le P$.
See also \cite{WZ} for the quasilinear case. Since $q_{\mathrm b}(P)=(n+2)/n<P$, the double critical
point $(P,P)$ lies strictly above the scaling-invariant curve. For independent exponents and $M>0$, the estimates of BGV \cite{BGV},
Filippucci, Sun and Zheng \cite{FSZ}, He and Wang \cite{HW}, and
Liang and Zhang \cite{LiangZhang} yield several Liouville regions
but leave the boundary near $(P,P)$ open (Subsection~\ref{sec:plane}).

For $M<0$, Chipot and Weissler \cite{CW} and Serrin and Zou
\cite{SZ} investigated the existence and nonexistence of radial
ground states. In particular, Serrin and Zou \cite{SZ} proved
that, for $M=-1$ and $p=P$, a radial ground state exists
if and only if $0<q<p$. Related quasilinear problems were
studied in \cite{XC,BR}. Liouville-type theorems for positive supersolutions in exterior
domains with gradient absorption were established in
\cite{AGQ,ABGQ16} for scalar equations and in \cite{BPGM18}
for systems. Bidaut-V\'eron and V\'eron studied isolated
singularities and asymptotic behavior at infinity \cite{BV},
as well as boundary traces and boundary singularities
for $1<q<2$
\cite{BVtrace}. 

In related work on the fractional Laplacian $(-\Delta)^s$, $0<s<1$, we established
the sharp uniform Liouville threshold $q=(n+2s)/(n-2s)$ for $M>0$
and constructed a radial branch for larger $q$ \cite[Theorem~1.1]{LiuShiFrac}. 

The local equation raises three questions. Given $M\ne0$ and $q>0$,
when does nonexistence hold for \emph{every} $1<p<P$? Near $(P,P)$,
which \emph{individual} pairs $(p,q)$ with $p<P$ admit positive
solutions? For fixed $q>P$ and $M>0$, how many radial solutions
can coexist at the same $p$?

We give sharp answers to the first two questions and establish
a quantitative lower bound on the number of positive radial
solutions as $p\uparrow P$ for the third.

\subsection{Main results}
We begin with two Liouville theorems for general solutions.
\begin{theorem}[Liouville theorem for both signs]\label{thm:L}
Let $n\ge3$ and $1<p\le P$. Every nonnegative classical solution
of \eqref{eq:main} vanishes identically if either of the following conditions holds.
\begin{enumerate}
 \item[(i)] $M>0$ and $0<q\le P$.
 \item[(ii)] $M<0$ and $q\ge p$.
\end{enumerate}
\end{theorem}

Neither conclusion requires any symmetry, decay or finite
energy assumption. For $M>0$, Proposition~\ref{prop:super} rules out positive
supersolutions whenever $p\le n/(n-2)$ or $q\le n/(n-1)$.
In particular, part~(i) establishes the nonexistence of
positive solutions even in the range
\[
\frac{n}{n-2}<p\le P,\qquad
\frac{n}{n-1}<q\le P,
\]
where smooth bounded positive supersolutions exist. For $M<0$ we also obtain a sufficient condition for nonexistence
below the diagonal $q=p$.

\begin{theorem}[Liouville theorem below the diagonal]\label{thm:disc}
Let $n\ge3$, $M<0$ and $1<q<p$. Suppose
\begin{equation}\label{eq:disc}
 \mathfrak D(p,q):=
 \left(q-1-\frac{2}{n-1}\right)^2
 -\frac{4}{n-1}\left(\frac qp-\frac{n-2}{n-1}\right)\le0.
\end{equation}
Then every nonnegative classical solution of \eqref{eq:main}
vanishes identically.
\end{theorem}

We emphasize that the borderline case $\mathfrak D(p,q)=0$
is included. A comparison with the radial nonexistence
criterion of Serrin and Zou \cite{SZ} is given in
Subsection~\ref{sec:plane}.

\paragraph{The boundary near the double critical point.}
For $M>0$, Theorem~\ref{thm:L}(i) rules out positive solutions
for $1<p\le P$ and $0<q\le P$, but leaves open the case
$p<P$ and $q>P$ near $(P,P)$. For $M<0$, the criterion in
Theorem~\ref{thm:disc} does not apply in a neighborhood of $(P,P)$
since $\mathfrak D(P,P)>0$. To describe the solvability boundary
near $(P,P)$ for both signs of $M$, we set
\[
 \delta=P-p,\qquad \eps=P-q,\qquad s=q-P=-\eps.
\]
We use $\eps$ to parametrize the radial family and $s$ to describe
the boundary as a function of $q$. For $r=|x|$, let
$U(r)=\bigl(1+r^2/[n(n-2)]\bigr)^{-(n-2)/2}$ be the standard
critical bubble satisfying $-\Delta U=U^P$ and $U(0)=1$.
We also use the rescaled bubble $U_0(r)=U\bigl(\sqrt{n(n-2)}\,r\bigr)=(1+r^2)^{-(n-2)/2}$, 
which satisfies $-\Delta U_0=n(n-2)U_0^P$. We say that a radial solution $u$ has \emph{fast decay} if,
for some $b>0$,
\[
 r^{n-2}u(r)\to b,\qquad r^{n-1}u_r(r)\to-(n-2)b
 \quad\text{as }r\to\infty.
\]

In Section~\ref{sec:rad}, we construct a smooth family
$(w_{\mu,\eps},D(\mu,\eps))$ for $(\mu,\eps)$ near $(0,0)$,
with $(w_{0,0},D(0,0))=(U_0,0)$. The radial profiles
$w=w_{\mu,\eps}$ have fast decay and satisfy
\begin{equation}\label{neg-eq:branch}
 -\Delta w=n(n-2)w^{P-D}-\mu |w_r|^{P-\eps},\qquad
 w_r(0)=0,\qquad w_r(1)+\frac{n-2}{2}w(1)=0,
\end{equation}
where $D=D(\mu,\eps)$.

For $M\ne0$, the scaling in \eqref{eq:recover} yields a
solution of \eqref{eq:main} whenever $D(\mu,\eps)=\delta$
and $\mu M<0$. To determine the largest possible value of
$\delta$ along this radial family, we define
\begin{equation}\label{eq:defDf}
	\F(s)=\max_{|\mu|\le\mu_0}D(\mu,-s),
	\qquad |s|\ \text{small},
\end{equation}
where $\mu_0>0$ is sufficiently small. This radial family determines
the exact solvability boundary for general positive solutions.

\begin{theorem}[Solvability and rigidity at the fold]\label{th:main}
For each $n\ge3$, there exists $\eta_n\in(0,P-1)$ with the following
properties. If $M\ne0$, $0<P-p<\eta_n$ and $|q-P|<\eta_n$, then
\eqref{eq:main} admits a positive solution if and only if
\begin{equation}\label{eq:iff}
M(q-P)>0,\qquad P-p\le\F(q-P).
\end{equation}
For $|\eps|<\eta_n$, the maximum $\F(-\eps)$ in \eqref{eq:defDf}
is attained at a unique interior point $\mu_*(\eps)$, where
$D_{\mu\mu}(\mu_*(\eps),\eps)<0$. The function $\F$ is smooth
and $\F(0)=\F'(0)=0$.

Suppose $M(q-P)>0$ in the above neighborhood.
\begin{itemize}
 \item If $P-p=\F(q-P)$, there is a unique positive solution up to
 translation. It is radial about its maximum point, decreases
 strictly with the radius and has fast decay.
 \item If $0<P-p<\F(q-P)$, there are at least two positive,
 strictly decreasing radial solutions with fast decay and distinct
 maximum values.
\end{itemize}
For $M>0$ and $P<q<P+\eta_n$, the criterion extends to the full
range $1<p\le P$. In this range a positive solution exists if and
only if $p\ge P-\F(q-P)$. We make no claim about uniqueness or multiplicity
at $p=P$.
\end{theorem}

At $p=P$ in the last assertion, the root $\mu=0$ of
$D(\mu,\eps)=0$ is incompatible with $\mu M<0$. Thus only the
nonzero root yields a solution by this construction.

\paragraph{Asymptotic behavior of the solvability boundary.}
The boundary $p=P-\F(q-P)$ is symmetric about $q=P$ to second order.
Its first asymmetric term is cubic.
\begin{theorem}[Cubic asymmetry]\label{th:cubic}
For every $n\ge3$, there exist constants $\Gamma_n>0$ and
$\Lambda_n>0$ such that, as $s\to0$ from either side,
\begin{equation}\label{neg-eq:expansion}
 \F(s)=\Gamma_ns^2-\Lambda_ns^3+O_n(s^4).
\end{equation}
\end{theorem}

Section~\ref{sec:third} gives explicit formulas for both coefficients.
Since $\Lambda_n>0$, for all sufficiently small $h>0$ we have
\begin{equation}\label{eq:quadratic-sides}
 \F(h)<\Gamma_n h^2<\F(-h).
\end{equation}
Thus, at $p=P-\Gamma_n h^2$, Theorem~\ref{th:main} gives at least
two positive radial solutions for $q=P-h$ and $M<0$, whereas
no positive solution exists for $q=P+h$ and $M>0$.

For $M<0$, the gap $\F(-h)-\Gamma_n h^2$ is
$\Lambda_n h^3+O_n(h^4)$. The next corollary relates this gap to
the separation of the two central values at the same $M$.

\begin{corollary}[Separation on the quadratic curve]\label{cor:split}
Fix $n\ge3$ and $M<0$. If $\delta=\Gamma_n\eps^2$ and $\eps>0$ is
sufficiently small, then \eqref{eq:main} admits at least two positive
radial solutions with fast decay. Two such solutions $u_1$ and $u_2$,
centered at the origin and labeled so that $u_1(0)<u_2(0)$, satisfy
\begin{equation}\label{eq:height}
 \log\frac{u_2(0)}{u_1(0)}
 =\frac{2}{\kappa(P,P)}\sqrt{\frac{\Lambda_n}{\Gamma_n}}\,\eps^{1/2}
 +O_n(\eps^{3/2}),\qquad \kappa(P,P)=\frac{P(P-1)}2.
\end{equation}
The threshold for $\eps$ depends only on $n$, and the error is uniform for $M<0$.
\end{corollary}

\begin{figure}[!htb]
\centering
\begin{tikzpicture}[x=30mm,y=27mm,>=stealth,font=\small,
  limit/.style={draw=Ax!70,line width=.85pt,dash pattern=on 3.3pt off 2.1pt},
  branch/.style={line width=1.35pt,line cap=round}]
\definecolor{Src}{HTML}{006D70}
\definecolor{Abs}{HTML}{9B3D25}
\definecolor{Ax}{HTML}{293F54}
\pgfmathsetmacro{\peakL}{sqrt(1-.19)}
\pgfmathsetmacro{\peakR}{sqrt(1+.19)}
\pgfmathsetmacro{\rootL}{\peakR-sqrt(.19)}
\pgfmathsetmacro{\rootR}{\peakR+sqrt(.19)}
\path[fill=Src!6] (-2*\peakL,0) parabola bend (-\peakL,.81) (0,0) --cycle;
\path[fill=Abs!6] (0,0) parabola bend (\peakR,1.19) (2*\peakR,0) --cycle;
\draw[Ax,->] (-2.30,0)--(2.43,0) node[right]{$\mu$};
\draw[Ax,->] (0,-.20)--(0,1.39) node[above]{$D(\mu,\eps)$};
\foreach \pos/\ticktext in {-2/{-2\lambda_*h},-1/{-\lambda_*h},
                            1/{\lambda_*h},2/{2\lambda_*h}}
  \draw[Ax] (\pos,.023)--(\pos,-.023) node[below]{$\ticktext$};
\node[Ax,below left,inner sep=2.5pt] at (0,-.023) {$0$};
\draw[Ax!85,line width=.55pt] (-2.27,1)--(2.29,1);
\node[Ax,fill=white,inner sep=2pt] at (0,1) {$\Gamma_n h^2$};
\draw[limit] (-2,0) parabola bend (-1,1) (0,0);
\draw[limit] (0,0) parabola bend (1,1) (2,0);
\draw[branch,Src] (-2*\peakL,0) parabola bend (-\peakL,.81) (0,0);
\draw[branch,Abs] (0,0) parabola bend (\peakR,1.19) (2*\peakR,0);
\foreach \root/\index in {\rootL/1,\rootR/2}{
  \filldraw[fill=Abs,draw=white,line width=.65pt] (\root,1) circle (2.4pt);
}
\node[Abs,above left,inner sep=3pt]  at (\rootL,1) {$\mu_1$};
\node[Abs,above right,inner sep=3pt] at (\rootR,1) {$\mu_2$};
\node[Src] at (-1.08,1.40) {$q=P+h,\quad M>0$};
\node[Abs] at ( 1.09,1.40) {$q=P-h,\quad M<0$};
\node[Src] at (-\peakL,.39) {$\F(h)<\Gamma_n h^2$};
\node[Abs] at (\peakR,.39) {$\F(-h)>\Gamma_n h^2$};
\end{tikzpicture}
\caption{Radial branches near $(P,P)$ for small $h>0$. The dashed
parabolas show the quadratic approximations in \eqref{eq:normal}.
The solid curves illustrate schematically the effect of the cubic
term in \eqref{neg-eq:expansion} on the two maxima. The horizontal
line $D=\Gamma_n h^2$ misses the left branch and intersects the
right branch at $\mu_1$ and $\mu_2$, corresponding to $u_1$ and
$u_2$ in Corollary~\ref{cor:split}.}
\label{fig:fold}
\end{figure}
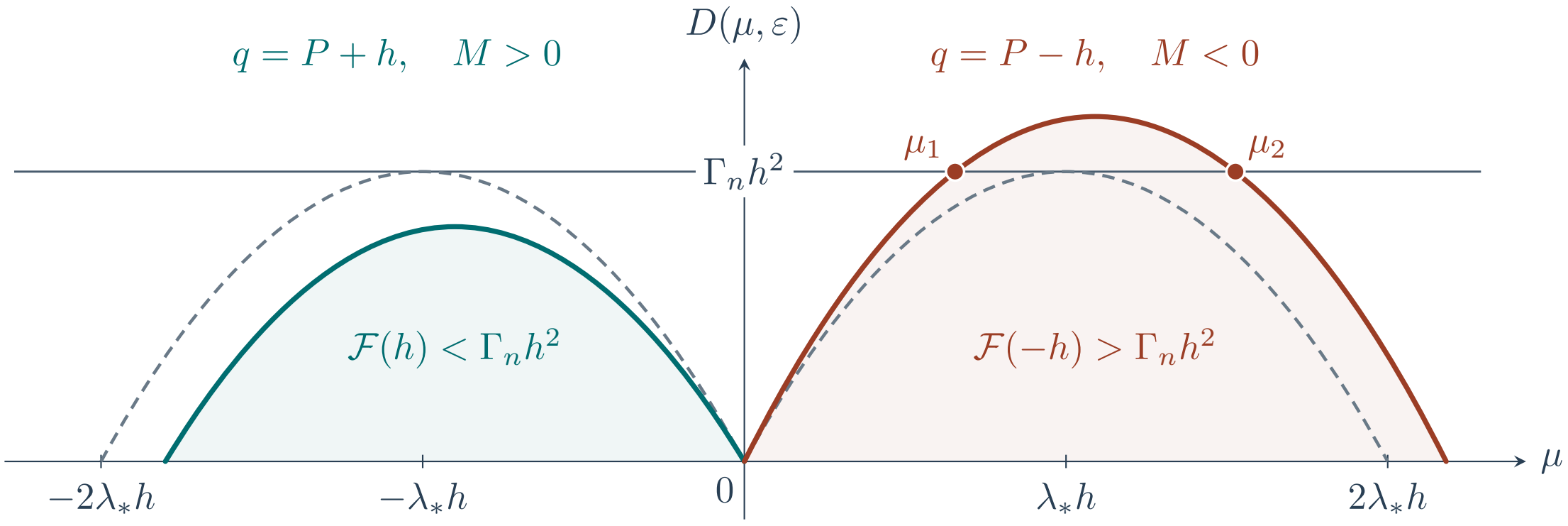

Figure~\ref{fig:fold} illustrates \eqref{eq:quadratic-sides}
by showing the radial branches for $q=P+h$ and $q=P-h$.
The corresponding quadratic approximations attain their maxima
at $\mu=-\lambda_*h$ and $\mu=\lambda_*h$, respectively,
where $\lambda_*>0$ is defined in Subsection~\ref{sec:fold}. For $q=P-h$, the two roots $\mu_1<\mu_2$ of
$D(\mu,h)=\Gamma_n h^2$ lie at a distance of order $h^{3/2}$
from the maximizer $\mu_*(h)=\lambda_*h+O_n(h^2)$.
Their relative separation is therefore of order $h^{1/2}$,
explaining the exponent $1/2$ in \eqref{eq:height}.

\paragraph{The uniform threshold and the maximal rectangle.}
Theorem~\ref{thm:L} and the radial existence results for $p$ just
below $P$ answer the first question in Subsection~\ref{sec:previous}.

\begin{corollary}[Sharp uniform Liouville threshold]\label{cor:sharp}
	Let $n\ge3$, $M\ne0$ and $q>0$. Equation \eqref{eq:main} has
	only the zero solution for every $1<p<P$ if and only if
	\begin{equation}\label{eq:signed-uniform}
		M(q-P)\le0.
	\end{equation}
	The equivalence also holds for $1<p\le P$. If $M(q-P)>0$, there
	is an $\eta_-=\eta_-(n,q)>0$, independent of $|M|$, such that a positive
	radial solution exists for every $P-\eta_-<p<P$.
\end{corollary}

The uniformity in $p$ is essential in
Corollary~\ref{cor:sharp}. Indeed, even when $M>0$ and $q>P$,
Proposition~\ref{prop:super} rules out positive supersolutions
for $1<p\le n/(n-2)$. We next show that the nonexistence rectangle in
Theorem~\ref{thm:L}(i) cannot be enlarged in either
the $p$- or the $q$-direction.

\begin{corollary}[Maximality of the Liouville rectangle]\label{cor:rectangle}
Let $n\ge3$ and $M>0$. The rectangle
\[
 (1,P]\times(0,P]
\]
is maximal with respect to inclusion among axis-parallel rectangles
in $(1,\infty)\times(0,\infty)$ on which \eqref{eq:main} admits
no positive classical solutions. Moreover, for each fixed $q_{\mathrm b}(P)<q\le P$,
there exists $\eta_+=\eta_+(n,q)>0$ such that
\eqref{eq:main} admits a positive radial solution
for every $P<p<P+\eta_+$.
\end{corollary}

Maximality in the $q$-direction follows from
Corollary~\ref{cor:sharp}. For the $p$-direction, we rescale
the radial solutions obtained in \cite[Theorem~5.5]{BGV}
(see Subsection~\ref{sec:uniform}).

\paragraph{Central values of positive radial solutions.}
Fix $M>0$ and $q>P$, and let $1<p\le P$. Each positive radial solution centered at
the origin is uniquely determined by $A=u(0)=\max_{\Rn}u$.
To study the admissible values of $A$ as $p\uparrow P$, write
$u(x)=Av(A^{(p-1)/2}x)$. Then
\begin{equation}\label{eq:normalized}
	-\Delta v=v^p+\nu|\nabla v|^q,\qquad
	v>0\ \text{in }\Rn,\qquad v(0)=1,
\end{equation}
where
\begin{equation}\label{eq:change}
	\nu=MA^\kappa,
\end{equation}
with $\kappa=\kappa(p,q)>0$ as in Subsection~\ref{sec:previous}.
Thus $A$ and $\nu$ have the same ordering. Let $\M_{p,q}$ be the set
of all $\nu>0$ for which \eqref{eq:normalized} admits a positive
solution radial about the origin, with no decay assumption. At $p=P$ and $\nu=0$,
the critical bubble $U$ solves \eqref{eq:normalized}. Its dilation mode is
\begin{equation}\label{eq:bubble}
	Z(r)=\frac{n-2}{2}U(r)+rU'(r).
\end{equation}
For $q>2/(n-1)$, set
\begin{equation}\label{eq:GK}
	G=\frac{n}{(P+1)^2}\int_{\Rn}U^{P+1}\dx,
	\qquad
	K_q=\int_{\Rn}Z|\nabla U|^q\dx.
\end{equation}
For $q>P$, we write $\nu_\delta$ for the least admissible coefficient
and $v_\delta$ for the corresponding radial profile with $v_\delta(0)=1$.
The ratio $G/K_q$ gives the slope of $\nu_\delta$ at $\delta=0$.
Let $X$ be the Banach space of functions
$h\in C^1([0,\infty))$ satisfying $h'(0)=0$ and
\begin{equation}\label{eq:X}
	\norm h_X=
	\sup_{r\ge0}(1+r)^{n-2}|h(r)|
	+\sup_{r\ge0}(1+r)^{n-1}|h'(r)|<\infty.
\end{equation}

\Needspace{8\baselineskip}
\begin{theorem}[Minimal radial branch and sharp gap]
	\label{thm:gap}
	Let $n\ge3$ and $q>P$. Then $K_q>0$, and there exists
	$\delta_0=\delta_0(n,q)>0$ such that, for $p=P-\delta$
	and $0<\delta<\delta_0$, the following assertions hold.
	
	\begin{enumerate}
		\item[(i)]
		The set $\M_{p,q}$ has an isolated minimum
		$\nu_\delta>0$. At this minimum, the equation
		\begin{equation}\label{eq:branch}
			-\Delta v_\delta=v_\delta^p+\nu_\delta|\nabla v_\delta|^q,
			\qquad v_\delta(0)=1,
		\end{equation}
		admits a unique positive radial solution $v_\delta$
		centered at the origin.
		The solution is strictly decreasing for $r>0$
		and has fast decay. The map $\delta\mapsto(v_\delta,\nu_\delta)$ extends
		to a $C^1$ curve in $X\times\R$ through $(U,0)$
		at $\delta=0$. Moreover, as $\delta\downarrow0$,
		\begin{equation}\label{eq:expansion}
			\norm{v_\delta-U}_X=O(\delta),\qquad
			\nu_\delta=\frac{G}{K_q}\delta+O(\delta^2).
		\end{equation}
		
		\item[(ii)]
		The set $\M_{p,q}$ has a second smallest element
		\begin{equation}\label{eq:ratio}
			\nu_{2,\delta}:=
			\min\bigl(\M_{p,q}\setminus\{\nu_\delta\}\bigr),
			\qquad
			\lim_{\delta\downarrow0}
			\frac{\nu_{2,\delta}}{\nu_\delta}=2.
		\end{equation}
		For $\nu=\nu_{2,\delta}$, equation \eqref{eq:normalized}
		admits a unique positive radial solution centered at
		the origin, which is strictly decreasing for $r>0$
		and has fast decay. In particular, for every $\theta\in(0,1)$ and all
		sufficiently small $\delta>0$ depending only on $n,q,\theta$,
		\begin{equation}\label{eq:gap}
			\M_{p,q}\cap\big(0,(2-\theta)\nu_\delta\big]
			=\{\nu_\delta\}.
		\end{equation}
		
		\item[(iii)]
		For every $M>0$, the two smallest central values of
		positive radial solutions of \eqref{eq:main} satisfy
		\begin{equation}\label{eq:central-gap}
			A_{\min}=(\nu_\delta/M)^{1/\kappa},\qquad
			A_{\mathrm{next}}=(\nu_{2,\delta}/M)^{1/\kappa},\qquad
			\lim_{\delta\downarrow0}
			\frac{A_{\mathrm{next}}}{A_{\min}}
			=2^{1/\kappa(P,q)}.
		\end{equation}
	\end{enumerate}
\end{theorem}

Neither minimality nor the gap requires an a priori decay assumption.
The factor $2$ in \eqref{eq:gap} is asymptotically optimal by
\eqref{eq:ratio} and reflects the appearance of a second critical
profile at a radius tending to infinity (Remark~\ref{rem:second-profile}).

\paragraph{Quantitative radial multiplicity.}
For fixed $q>P$ close to $P$, the roots of $D(\mu,P-q)=\delta$,
in order of increasing modulus, give $\nu_\delta$ and a coefficient bounded away from zero
(Subsection~\ref{sec:localbranch}). Since $\nu_{2,\delta}\sim2\nu_\delta$,
this yields three distinct radial solutions for each $M>0$ and small $\delta$.
For any fixed $q>P$, the count below diverges as $p\uparrow P$.

\begin{theorem}[Quantitative radial multiplicity]\label{thm:multi}
Fix $n\ge3$ and $q>P$. There exist $C_{n,q},\delta_0>0$ depending
only on $n,q$ such that, for $0<\delta=P-p<\delta_0$ and every
$M>0$, equation \eqref{eq:main} admits at least
\begin{equation}\label{eq:count}
 N_\delta=\left\lfloor\frac{C_{n,q}}{\delta}\right\rfloor
\end{equation}
fast-decaying positive radial classical solutions with distinct
central values.

More precisely, one can choose coefficients
$\nu_\delta=\nu_{1,\delta}<\nu_{2,\delta}<\cdots<\nu_{N_\delta,\delta}$
in $\M_{p,q}$, with the first two as in Theorem~\ref{thm:gap}.
For $1\le k\le N_\delta$, the normalized radial profile $v$ at
$\nu=\nu_{k,\delta}$ has fast decay, and $r^{2/(p-1)}v(r)$
has exactly $k$ local maxima on $(0,\infty)$. Let $u_{k,\delta}$
be the corresponding solution of \eqref{eq:main} with central value
$(\nu_{k,\delta}/M)^{1/\kappa}$. For each fixed integer $k\ge1$,
as $\delta\downarrow0$,
\begin{equation}\label{eq:integer}
 \frac{\nu_{k,\delta}}{\nu_\delta}\longrightarrow k,\qquad
 \nu_{k,\delta}=k\frac{G}{K_q}\delta+o(\delta),\qquad
 \frac{u_{k,\delta}(0)}{u_{1,\delta}(0)}
       \longrightarrow k^{1/\kappa(P,q)}.
\end{equation}

For $2\le k\le N_\delta$, set $d=(k-1)\delta$. Then, uniformly
over all such pairs $(\delta,k)$ as $k\delta\to0$,
\begin{equation}\label{eq:uniform-k}
 1-\frac{\nu_{k,\delta}}{k\nu_\delta}
 =
 \begin{cases}
 \displaystyle\frac{n-2}{4}\,d\log(1/d)+O_{n,q}(d), & q\ge2,\\[5pt]
 (b_n d)^\vartheta\bigl(1+o(1)\bigr), & P<q<2,
 \end{cases}
\end{equation}
where $\vartheta=(nq-n-2)/(n-2)$,
$b_n=\frac{n-2}{4}\B(n/2,n/2)$ and $\B$ is the beta function.
\end{theorem}

In the range of \eqref{eq:uniform-k}, the ratio
$\nu_{k,\delta}/(k\nu_\delta)$ tends to one from below.
For $k\ge3$, we do not claim that $\nu_{k,\delta}$ is the
$k$th smallest element of $\M_{p,q}$. The count in \eqref{eq:count} is for fixed $q>P$.
By Theorem~\ref{th:main}, the existence interval below $P$ shrinks
to zero as $q\downarrow P$.

\subsection{Comparison with previous results}\label{sec:plane}
\begin{figure}[!htb]
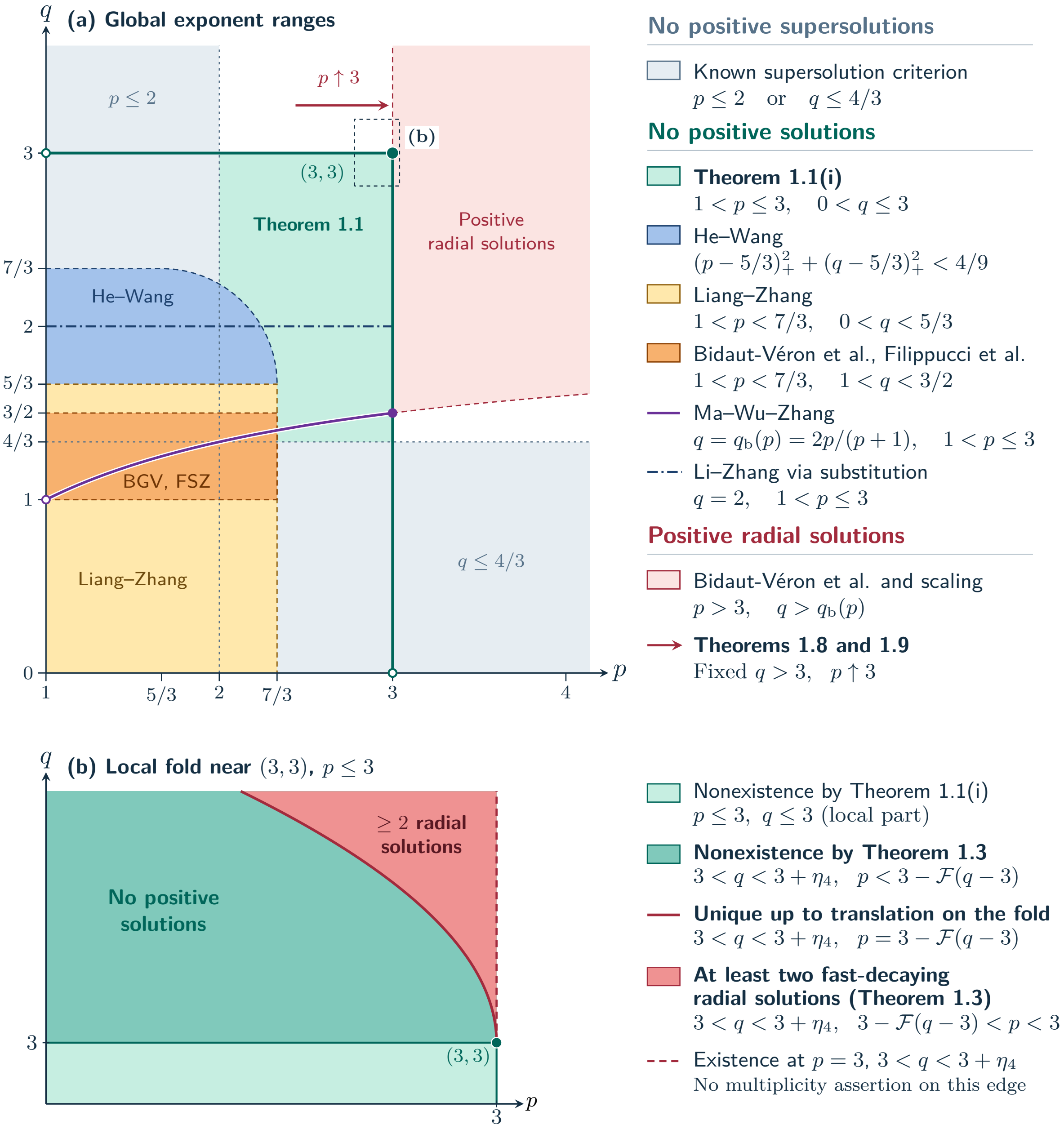

\centering
\captionsetup{font=legendtext}
\LiouvilleDiagram
\par\smallskip
\LocalFoldDiagram
\caption[The Liouville rectangle and local fold in dimension four]{%
(a) The Liouville rectangle $(1,3]\times(0,3]$ for $n=4$ and $M>0$.
The regions overlap. The gray strips $p\le2$ or $q\le4/3$ mark the
known range of nonexistence of positive supersolutions
(Proposition~\ref{prop:super}). The pale pink region follows by scaling
\cite[Theorem~5.5]{BGV}. Corollary~\ref{cor:rectangle} uses
the portion just beyond $p=3$. The arrow indicates $p\uparrow3$
at fixed $q>3$.
(b) The local fold near $(3,3)$ for $p\le3$ (Theorem~\ref{th:main}).
The arrow in (a) and the enlargement in (b) are schematic and not to scale.
For $3<q<3+\eta_4$, the solid red curve separates nonexistence (dark green)
from the region with at least two fast-decaying radial solutions (coral).
On the curve the positive solution is unique up to translation.
On the dashed edge $p=3$, $3<q<3+\eta_4$, a positive solution exists.
No multiplicity assertion is made here at $p=3$.
There is no positive solution at $(3,3)$.
The figure omits size-dependent criteria and the radial exclusions of
\cite{BGV}.}
\label{fig:rectangle}
\end{figure}

Figure~\ref{fig:rectangle} shows the exponent ranges for $M>0$ in dimension four.
Panel~(b) shows schematically the part of the marked neighborhood
with $p\le3$. The box in panel~(a) locates the corner $(3,3)$
without specifying the size of the neighborhood in Theorem~\ref{th:main}.

\paragraph{Gradient sources.}
For $M>0$ and $1<p<(n+3)/(n-1)$, BGV
\cite[Theorem~D]{BGV} and Filippucci, Sun and Zheng
\cite[Theorem~1.9, $m=2$]{FSZ} established nonexistence
for $1<q<(n+2)/n$.
Liang and Zhang \cite[Theorem~1.3]{LiangZhang}
extended the range of $q$ to $0<q<(n+1)/(n-1)$.
Both regions are contained in the range of the gradient
estimate of He and Wang \cite{HW},
\[
\left(p-\frac{n+1}{n-1}\right)_+^2
+\left(q-\frac{n+1}{n-1}\right)_+^2
<\frac{4}{(n-1)^2},
\qquad x_+=\max\{x,0\}.
\]
On $\Rn$, letting the radius tend to infinity in their
gradient estimate rules out positive $C^1$ weak solutions.
Since this condition implies $\max\{p,q\}<\frac{n+3}{n-1}<P$,
Theorem~\ref{thm:L}(i) strictly enlarges all these
exponent ranges and includes the double critical point
$(P,P)$. Liang and Zhang \cite[Theorem~1.2]{LiangZhang} also
allow $(P,P)$ under the positive lower bound in their~(1.8).
For an entire solution with $M>0$, however, \eqref{eq:localmass} gives
\[
 \inf_{\Rn}u^p\le \fint_{B_R}u^p\dx
 \le C R^{-2p/(p-1)}\longrightarrow0\quad \text{as}\quad R\to\infty.
\]
Thus $\inf_{\Rn}u=0$.

For $n=4$, among the nonexistence results in
Figure~\ref{fig:rectangle}(a) for general solutions without size
restrictions, only Theorem~\ref{thm:L}(i) meets the square
$(7/3,3]^2$. For radial solutions, BGV \cite[Theorem~5.4]{BGV}
already established nonexistence on the part of this square
where $q\le p<3$.

\paragraph{Gradient absorption.}
For $M<0$, Alarc\'on, Garc\'ia-Meli\'an and Quaas
\cite{AGQ} ruled out positive supersolutions in $\Rn$
for $1<p\le n/(n-2)$ and $q>q_{\mathrm b}(p)$.
For $n/(n-2)<p\le P$ and $q\ge p$,
Theorem~\ref{thm:L}(ii) removes the radial symmetry
assumption in the result of Serrin and Zou
\cite[Theorem~C]{SZ}. For $n/(n-2)<p<P$ and $q_{\mathrm b}(p)<q<p$,
the criterion of Serrin and Zou \cite[Theorem~C]{SZ}
rules out positive radial solutions whenever
\begin{equation}\label{eq:SZ}
 (n-1)(p-q)^2\le 2(n-2)(P-p)q\kappa(p,q).
\end{equation}
Theorem~\ref{thm:disc} requires no symmetry assumption
and also covers a range of exponents for which
\eqref{eq:SZ} fails.
In particular, this occurs on the portion of
$\mathfrak D=0$ where
$p>n/(n-2)$ and $1<q<1+8/[3(n-1)]$.
A detailed comparison is given in
Remark~\ref{rem:disccomparison}. For $q=P-\eps$ with $\eps\downarrow0$, the equality curve in
\eqref{eq:SZ} satisfies
\[
 P-p=\frac{n-1}{4P^2}\eps^2+O_n(\eps^3),
 \qquad \frac{n-1}{4P^2}>\Gamma_n.
\]
Thus, for fixed $\Gamma_n<c<(n-1)/(4P^2)$ and sufficiently small
$\eps>0$, the radial test is inconclusive at $p=P-c\eps^2$,
whereas Theorem~\ref{th:main} rules out all positive solutions
for $M<0$. At $c=\Gamma_n$, the positivity of $\Lambda_n$ yields
at least two positive radial solutions with fast decay
(see Subsection~\ref{sec:foldcomparison}).

\subsection{Main ideas of the proofs and organization}

For $M>0$, we adapt the method of moving spheres
\cite{LiZhang,LiZhu}. As in \cite{LiuShiFrac}, we vary the center
of inversion to eliminate a radial term of indefinite sign.
Depending on the range of $q$, we use either variable radii
with bounded centers or a common radius with uniform estimates.
A contact argument inspired by Bony \cite{Bony} yields the
strong comparison principle needed in the proof.

For $M<0$ and $q\ge p$, gradient and height bounds allow us to
apply the common-radius comparison. For $1<q<p$ with $\mathfrak D\le0$, we establish
a pointwise gradient estimate and apply the Bochner identity
to a negative power of $u$. Completing the square reveals the
role of $\mathfrak D$. The borderline case $\mathfrak D=0$
requires a refined analysis of maximizing sequences and,
when the double root is zero, a second rescaling.

Near $(P,P)$, maximizing $D(\mu,\eps)$ along the radial family
gives a nondegenerate fold. To prove necessity for general solutions,
we match the value and gradient at one point. This eliminates the
first spherical harmonics in the normalized limit. The projection of
the nonnegative convexity remainder onto the axial harmonic equals
minus its mass up to a higher-order error. The key estimate
\eqref{eq:relative} controls this error and the gradient contribution
relative to the sum of the mass and the absolute difference of the
reaction exponents. It yields both the exact boundary and a quantitative
rigidity estimate at the fold. A cubic expansion distinguishes the
two sides of $q=P$.

For fixed $q>P$, prescribing the central value removes the dilation
mode and determines the first local branch. Separating the shooting
parameters for successive turns yields \eqref{eq:count} without
assuming monotonicity of the shooting map. As $\delta+\nu\to0$,
each excursion in \eqref{eq:energy} contributes $I_0+o(1)$ to the integral of $\dot x^2$,
while the weighted gradient integral tends to $J_0$.
For $q\ge2$, the loss in the first integral near the minima gives
the logarithmic term in \eqref{eq:uniform-k}. For $P<q<2$, the
second peak gives the leading correction through the gradient integral.
Two radial flux identities determine the position of this peak.

This paper is organized as follows.
Section~\ref{sec:prelim} collects some preliminary results on
positive supersolutions, local estimates and the radial Newton
operator. Section~\ref{sec:kelvin} proves Theorem~\ref{thm:L}(i)
for gradient sources. Section~\ref{sec:bounds} treats gradient
absorption and proves Theorems~\ref{thm:L}(ii) and~\ref{thm:disc}.
Section~\ref{sec:rad} establishes the solvability criterion and
rigidity at the fold in Theorem~\ref{th:main}.
Section~\ref{sec:third} computes the coefficients $\Gamma_n$ and
$\Lambda_n$ and proves Theorem~\ref{th:cubic} and
Corollary~\ref{cor:split}. Section~\ref{sec:branch} constructs
local radial branches and proves Corollaries~\ref{cor:sharp}
and~\ref{cor:rectangle}. Finally, Section~\ref{sec:energy}
establishes the minimality of the first radial branch, the sharp
gap and quantitative radial multiplicity, completing the proofs
of Theorems~\ref{thm:gap} and~\ref{thm:multi}.

\section{Preliminaries}\label{sec:prelim}
Let $B_R(x)$ denote the open ball of radius $R$ centered at $x$
in the ambient Euclidean space, and write $B_R=B_R(0)$.
On $\Sph$, $\mathrm d\sigma$ denotes area measure and
$\fint_{\Sph}$ the average with respect to this measure.
For vectors $a,b$, vector fields $F$ and matrices $A$, we use $(a\otimes b)_{ij}=a_i b_j$,
 $(\nabla F)_{ij}=\partial_j F_i$,
 $|A|^2=\sum_{i,j}A_{ij}^2$. Constants $c,C>0$ may change from line to line.
For positive quantities $A$ and $B$, we write $A\asymp B$ if
$cB\le A\le CB$ for some constants $c,C>0$ independent of the
varying parameters, and $A\sim B$ if $A/B\to1$ in the limit
under consideration.
\paragraph{Positive supersolutions and local mass bounds.}
For $M>0$, we recall the following criterion for the existence
of positive classical supersolutions of \eqref{eq:main}, that is, solutions of the inequality
\begin{equation}\label{eq:super}
	-\Delta u\ge u^p+M|\nabla u|^q\quad\text{in }\Rn.
\end{equation}
\begin{proposition}[Existence of positive supersolutions]
	\label{prop:super}
	Let $n\ge2$, $M>0$, $p>1$ and $q>0$.
	Then \eqref{eq:super} admits a positive classical solution
	if and only if
	\[
	(n-2)p>n\qquad\text{and}\qquad (n-1)q>n.
	\]
	Moreover, such a solution can be chosen smooth and bounded.
\end{proposition}

Since $-\Delta u\ge u^p$, the condition $(n-2)p>n$ follows
from \cite[Theorem~2.1]{BGVprod} for $n=2$ and
\cite[Theorem~1.1]{AGQ16} for $n\ge3$.
For $0<q\le1$, applying \cite[Theorem~2.1]{BGVprod}
with exponents $(0,q)$ to $u(M^{-1/(2-q)}x)$ forces
$u$ to be constant, a contradiction.
For $q>1$, the remaining assertions follow from
\cite[Theorem~2.1 and Remark~2.5]{CG} with $\lambda=\Lambda=1$,
since the coefficient $M>0$ can be adjusted by multiplying
$u$ by a sufficiently small positive constant.

The following bound is uniform in the center and independent of $M,q$.
\begin{lemma}[Uniform local mass bound]\label{lem:localmass}
	Let $n\ge2$, $p>1$. If $u\in C^2(\Rn)$ is a nonnegative
	solution of $-\Delta u\ge u^p$ in $\Rn$, then
	\begin{equation}\label{eq:localmass}
		\int_{B_R(\xi)}u^p\dx\le C R^{n-\frac{2p}{p-1}}
	\end{equation}
	for all $R>0$ and $\xi\in\Rn$, where $C=C(n,p)$ is locally
	uniform in $p\in(1,\infty)$.
\end{lemma}

\begin{proof}
	Let $\chi$ be a standard cutoff supported in $B_{2R}(\xi)$
	with $0\le\chi\le1$ and $\chi=1$ in $B_R(\xi)$.
	Testing with $\chi^{\frac{2p}{p-1}}$ and using
	$|\Delta(\chi^{\frac{2p}{p-1}})|
	\le CR^{-2}\chi^{\frac{2}{p-1}}$,
	we obtain by H\"older's inequality
	\[
	\int u^p\chi^{\frac{2p}{p-1}}\dx
	\le CR^{\frac{n(p-1)}p-2}
	\left(\int u^p\chi^{\frac{2p}{p-1}}\dx\right)^{1/p}.
	\]
	This proves \eqref{eq:localmass}, with $C$ locally uniform in $p$.
\end{proof}

\paragraph{Regularity and positivity.}
Henceforth assume $n\ge3$. By interior Schauder estimates
\cite[Chapter~6]{GT}, every solution $u$ of \eqref{eq:main} belongs
to $C^{2,\min\{q,\alpha\}}_{\loc}$ for all $0<\alpha<1$
and to $C^{3,\alpha}_{\loc}$ for some $0<\alpha<1$ if $q>1$.
Moreover, $u$ is smooth wherever $u>0$ and $\nabla u\ne0$. If $M\ge0$ or $q>1$, every nontrivial solution is positive
by the strong minimum principle. Indeed, for $M<0$ and $q>1$,
the vector field $|M||\nabla u|^{q-2}\nabla u$ extends
continuously by zero at critical points.

We use the following estimates for positive solutions of linear equations.
\begin{lemma}[Harnack and gradient estimates]\label{lem:unit}
	Let $n\ge3$ and $v>0$ satisfy
	\[
	-\Delta v=b\cdot\nabla v+cv\quad\text{in }B_2(y),
	\qquad |b|+|c|\le K.
	\]
	Then, for every $0<\alpha<1$,
	\[
	\sup_{B_1(y)}v\le C\inf_{B_1(y)}v,\qquad
	\|v\|_{C^{1,\alpha}(B_1(y))}\le Cv(y).
	\]
	In particular, $|\nabla\log v(y)|\le C$.
	If the equation and the coefficient bound hold in $\Rn$
	and $v$ is superharmonic, then
	\[
	v(x)\ge C^{-1}v(y)(1+|x-y|)^{2-n}
	\qquad\text{for all }x,y\in\Rn.
	\]
	Here $C=C(n,K,\alpha)$.
\end{lemma}

The local estimates follow from the Harnack inequality and
interior $W^{2,r}$ estimates \cite[Chapter~9]{GT}, together
with Sobolev embedding. The global lower bound follows by
comparison with harmonic functions on expanding annuli.
\paragraph{The radial Newton operator.}
Let $X$ be defined by \eqref{eq:X}. For $0<\alpha\le1$,
let $Y_\alpha$ be the space of continuous radial functions
$g$ such that
\[
\norm g_{Y_\alpha}
=\sup_{r\ge0}(1+r)^{n+\alpha}|g(r)|<\infty.
\]
The Newton potential of $g$ is given by
\cite[Chapter~4]{GT}
\begin{equation}\label{eq:newton}
	\N g(r)=\frac{1}{n-2}\left(
	r^{2-n}\int_0^r s^{n-1}g(s)\dd s
	+\int_r^\infty s g(s)\dd s\right).
\end{equation}
It is the unique classical solution of $-\Delta w=g$
in $\Rn$ vanishing at infinity.

\begin{lemma}[Compactness and decay estimates]\label{lem:newton}
	The operator $\N:Y_\alpha\to X$ is compact.
	Moreover, for $g\in Y_\alpha$ and $r\ge1$,
	\begin{equation}\label{eq:mass}
		\left|r^{n-2}\N g(r)-\frac{m_g}{n-2}\right|
		+\left|r^{n-1}(\N g)'(r)+m_g\right|
		\le Cr^{-\alpha}\norm g_{Y_\alpha},
	\end{equation}
	where $m_g=\int_0^\infty s^{n-1}g(s)\dd s$
	and $C=C(n,\alpha)$.
\end{lemma}

\begin{proof}
	Differentiating \eqref{eq:newton} gives
	\[
	-r^{n-1}(\N g)'(r)=\int_0^r s^{n-1}g(s)\dd s.
	\]
	Estimating the tails of both integrals yields \eqref{eq:mass}.
	For bounded sequences in $Y_\alpha$, the above identity gives
	locally uniform bounds on $(\N g)''$, including at the origin.
	By the Arzel\`a--Ascoli theorem, we may extract a subsequence
	along which the masses converge and the potentials converge
	in $C^1_{\loc}$. Estimate \eqref{eq:mass} then gives
	convergence in $X$.
\end{proof}

\section{The Liouville theorem for gradient sources}\label{sec:kelvin}\label{sec:moving}

By the strong minimum principle and Proposition~\ref{prop:super},
it suffices to prove Theorem~\ref{thm:L}(i) for
\[
\frac{n}{n-2}<p\le P,\qquad
\frac{n}{n-1}<q\le P.
\]
We distinguish two cases according to the gradient exponent $q$.
For $q\le (n+2)/(n-1)$, we vary the radius of inversion
to keep the centers bounded.
For $q>(n+2)/(n-1)$, since
$q>q_{\mathrm b}(P)\ge q_{\mathrm b}(p)$,
the global estimates in Lemma~\ref{lem:global} allow us
to use a common radius for all centers.

\subsection{Kelvin transforms with variable centers}

To accommodate the normalization used in
Subsection~\ref{sec:common}, we consider the more general equation
\begin{equation}\label{eq:two}
	-\Delta u=c_1u^p+c_2|\nabla u|^q,
	\qquad u>0\quad\text{in }\Rn,
\end{equation}
where $c_1,c_2>0$, $1<p\le P$ and $1<q\le P$. Let $\Omega\subset\Rn$ be open.
For each center $\xi\in\Omega$, take a radius $\lambda=\lambda(\xi)>0$
depending smoothly on $\xi$. For $0<r=|z|<\lambda$, set
\[
e=\frac zr,\qquad t=\frac r\lambda,\qquad
y=\xi+z,\qquad x=\xi+t^{-2}z.
\]
Then $x$ is the inversion of $y$ with respect to
$\partial B_\lambda(\xi)$. Define
\begin{equation}\label{eq:inversion}
	V(\xi,z)=t^{2-n}u(x),\qquad
	W(\xi,z)=V(\xi,z)-u(y).
\end{equation}
Our aim is to establish $W\ge0$ in
\[
\mathcal O_\lambda
=\{(\xi,z):\xi\in\Omega,\ 0<|z|<\lambda(\xi)\}.
\]
Let $R_e=I-2e\otimes e$ denote the reflection across $e^\perp$.
We write $\nabla_\xi$ and $\nabla_z$ for the gradients with respect
to $\xi$ and $z$, respectively, and $\Delta_z$ for the Laplacian
in $z$. Thus $\nabla W=(\nabla_\xi W,\nabla_z W)$ is the full
gradient of $W$. The key observation is that, when $\lambda$ is constant,
varying $\xi$ at fixed $z$ translates $x$ and $y$
simultaneously and leaves the Kelvin weight unchanged.
Consequently,
\[
 \nabla_\xi W=t^{2-n}\nabla u(x)-\nabla u(y).
\]
The $z$ derivative also acts on the Kelvin weight.
We use the center derivative both in the comparison and in the
rigidity argument at $p=q=P$.

\begin{lemma}[Differential inequalities for the Kelvin comparison]
	\label{lem:center}
	Let $u$ be a solution of \eqref{eq:two}.
	The following assertions hold wherever $W\ge0$.
	
	\begin{enumerate}
		\item[(1)] \emph{Constant radius.}
		If $\lambda$ is constant, then
		\begin{equation}\label{eq:fixeddrift}
			-\Delta_z W\ge
			c_2q|\nabla u(y)|^{q-2}\nabla u(y)\cdot\nabla_\xi W.
		\end{equation}
        Here $|\nabla u|^{q-2}\nabla u$ is understood to be zero
        at critical points.
		
		\item[(2)] \emph{Variable radius.}
		If $|\nabla\lambda|\le1/4$ and $q\le(n+2)/(n-1)$, then
		\begin{equation}\label{eq:degen}
			\Delta_z W\le C|\nabla W|.
		\end{equation}
		Moreover, $-\Delta_z W>0$ whenever
		$\nabla W=0$ and $\nabla u(x)\ne0$.
	\end{enumerate}
	
	In both cases, \eqref{eq:degen} holds with a constant $C$
	depending only on $c_2$, $q$ and an upper bound for
	$|\nabla u|$ at the inner points $y$.
\end{lemma}
\begin{proof}
In this proof, write $A=t^{2-n}\nabla u(x)$ and $B=\nabla u(y)$.
At fixed $\xi$ the classical Kelvin identity
$\Delta_z V=t^{-n-2}\Delta u(x)$ gives
\begin{equation}\label{eq:KW}
 -\Delta_z W=c_1\big(t^{(n-2)(p-P)}V^p-u(y)^p\big)
          +c_2\big(t^{(n-2)(q-P)}|A|^q-|B|^q\big).
\end{equation}
The first bracket is nonnegative wherever $W\ge0$, since $p\le P$.

\emph{Constant radius.}
We have $\nabla_\xi W=A-B$. Since $(n-2)q\le n+2$, convexity gives
\[
 t^{(n-2)(q-P)}|A|^q-|B|^q\ge |A|^q-|B|^q
 \ge q|B|^{q-2}B\cdot \nabla_\xi W,
\]
with the vector $|B|^{q-2}B$ defined to be zero at $B=0$.
This proves \eqref{eq:fixeddrift}.

\emph{Variable radius.}
Here we seek a bound for $|B|$ by $t^{-1}|A|$ up to a multiple
of $|\nabla W|$. The weight in \eqref{eq:KW} can absorb this factor
precisely when $(n-2)(q-P)\le-q$, or $q\le (n+2)/(n-1)$. Set $b=\nabla\lambda(\xi)$.
Since $\nabla_\xi x=I+(2/t)e\otimes b$, we have
\begin{align}
 \nabla_z W&=t^{-2}R_e A-B-\frac{(n-2)V}{r}e,\label{eq:Wz}\\
 \nabla_\xi W&=A-B+b\left(\frac{(n-2)V}{\lambda}+\frac2t A\cdot e\right).
 \label{eq:Wxi}
\end{align}
At a contact point with $\nabla_z W=0$, \eqref{eq:Wz} gives
$t^{-4}|A|^2=|B+\tfrac{(n-2)V}{r}e|^2$. The cross term $\tfrac{2(n-2)V}{r}B\cdot e$
has no prescribed sign. To eliminate the radial term, we use both
derivatives. The radial component of \eqref{eq:Wz} gives
\[
 \frac{(n-2)V}{\lambda}=-t^{-1}A\cdot e-tB\cdot e-t\,e\cdot \nabla_z W.
\]
Substitution in \eqref{eq:Wxi} yields
\[
 (I+t b\otimes e)B=(I+t^{-1}b\otimes e)A-\nabla_\xi W-t b(e\cdot \nabla_z W).
\]
Since $t|b|\le1/4$, the inverse of $I+t b\otimes e$ has operator norm
at most $4/3$. The rank-one formula gives
\[
 (I+t b\otimes e)^{-1}(I+t^{-1}b\otimes e)
 =I+\frac{t^{-1}-t}{1+t b\cdot e}\,b\otimes e .
\]
After multiplication by the inverse, the sum of the two terms
involving derivatives of $W$ has norm at most
$\tfrac43\sqrt{1+t^2|b|^2}\,|\nabla W|\le(\sqrt{17}/3)|\nabla W|$. Therefore
\begin{equation}\label{eq:gain}
 |B|\le \Lambda(t)|A|+\frac{\sqrt{17}}{3}|\nabla W|,\qquad
 \Lambda(t)=1+\frac{(t^{-1}-t)|b|}{1-t|b|}.
\end{equation}
The precise margin is
\[
 t^{-1}-\Lambda(t)
 =\frac{(1-t)\big[1-(1+2t)|b|\big]}{t(1-t|b|)}>0,
 \qquad 0<t<1.
\]
For $q\le (n+2)/(n-1)$ we thus obtain,
\[
 \big(|B|^q-t^{(n-2)(q-P)}|A|^q\big)_+
 \le q|B|^{q-1}(|B|-t^{-1}|A|)_+
 \le \frac{\sqrt{17}}3 q|B|^{q-1}|\nabla W|.
\]
This proves \eqref{eq:degen}. If $\nabla W=0$ and $A\ne0$, we have
$|B|<t^{-1}|A|$. Hence the gradient bracket in \eqref{eq:KW} is strictly
positive even when $q=(n+2)/(n-1)$.
\end{proof}

A key feature of \eqref{eq:degen} is that no gradient bound
at infinity is required as $z\to0$. Since the gap
$t^{-1}-\Lambda(t)$ in \eqref{eq:gain} vanishes as $t\uparrow1$,
a separate argument is needed to establish the strict
boundary derivative in Subsection~\ref{sec:strong}.
\subsection{Strong comparison and exclusion of equality}\label{sec:strong}
The differential inequality \eqref{eq:degen} is degenerate,
since the Laplacian acts only on the $z$ variables, whereas
the right-hand side involves the full gradient of $W$.
Thus the classical strong maximum principle cannot be applied
directly to $W(\xi,\cdot)$ for fixed $\xi$.
We use the Hopf lemma at noncharacteristic boundary points
and Bony's tangency criterion to propagate zeros in the $z$ variables.

\begin{lemma}[Boundary point lemma and propagation of zeros]\label{lem:prop}
Let $\mathcal O\subset\Rn\times\Rn=\R^{2n}$ be open and write $X=(\xi,z)$.
Suppose $W\in C^2(\mathcal O)$ is nonnegative and satisfies
\eqref{eq:degen} locally.
\begin{enumerate}
\item[(1)] Let $B\subset\mathcal O$ be a ball on which $W>0$.
Suppose $W$ is $C^1$ up to $X_*\in\partial B$ and $W(X_*)=0$.
Assume that \eqref{eq:degen} holds with a uniform constant in $B$ near
$X_*$. If the inward unit normal $\nu$ to $\partial B$ at $X_*$
has a nonzero $z$ component, then $\partial_\nu W(X_*)>0$.
\item[(2)] If $W(\xi_0,z_0)=0$ at some $(\xi_0,z_0)\in\mathcal O$, then
$W(\xi_0,\cdot)$ vanishes on the connected component of
$\{z:(\xi_0,z)\in\mathcal O\}$ containing $z_0$.
\end{enumerate}
\end{lemma}

\begin{proof}
(1) In a sufficiently small ball internally tangent to $B$ at $X_*$, write
\eqref{eq:degen} as
$\Delta_z W+b\cdot\nabla W\le0$, where
$b=-C\nabla W/|\nabla W|$ if $\nabla W\ne0$ and $b=0$ otherwise.
The drift is bounded and the principal matrix is
$\operatorname{diag}(0,I_n)$. Thus the condition on $\nu$ makes
$X_*$ noncharacteristic. Applying
\cite[Lemma~2.2 and Remark~2.7]{Monticelli} to $-W$ with
outward normal $-\nu$ gives
$\partial_\nu W(X_*)=\partial_{-\nu}(-W)(X_*)>0$.

(2) Let $F=\{X\in\mathcal O:W(X)=0\}$. Since $\nabla W=0$ on $F$,
part~(1) applied to each exterior tangent ball shows that every
normal to $F$ in the sense of \cite[Definition~2.1]{Bony} has zero
$z$ component. Thus every constant vector field $(0,e)$, $e\in\Rn$,
is tangent to $F$ in the sense of \cite[Definition~2.2]{Bony}.
By \cite[Theorem~2.1]{Bony}, every segment in $\mathcal O$ with
fixed $\xi$ and one endpoint in $F$ lies entirely in $F$.
The conclusion follows by joining points of the indicated component
by polygonal paths.
\end{proof}

\begin{lemma}[A uniform bound at the puncture]\label{lem:puncture}
	Let $W\ge0$ be $C^2$ on $|\xi-\xi_0|\le\ell$,
	$0<|z|\le\rho_1$. There exists $\rho_0\in(0,\rho_1)$
	depending only on $n,C,\ell,\rho_1$ such that, if $W\ge m>0$
	on $|z|=\rho_0$ for all $|\xi-\xi_0|\le\ell$ and
	\eqref{eq:degen} holds with constant $C$ wherever $W\le m$,
	then $W\ge m/4$ for $|\xi-\xi_0|\le\ell/2$,
	$0<|z|\le\rho_0$.
\end{lemma}

\begin{proof}
	Choose $K>0$ sufficiently large and then
	$\rho_0\in(0,\rho_1)$ sufficiently small such that
	\[
	K\rho_0^2<\frac12,\qquad
	2nK>C(4/\ell+2K\rho_0),\qquad
	C\rho_0<\frac{n-2}{2}.
	\]
	In particular, $\rho_0$ is independent of $m$. For $\iota>0$, define
	\[
	H_\iota=\frac m2\left(1-
	\frac{2|\xi-\xi_0|^2}{\ell^2}+K|z|^2\right)
	-\iota|z|^{-(n-2)/2}.
	\]
	Writing $r=|z|$, we obtain
	\begin{align*}
		\Delta_z H_\iota-C|\nabla H_\iota|
		&\ge \frac m2\big[2nK-C(4/\ell+2K\rho_0)\big]\\
		&\quad+\iota\frac{n-2}{2}r^{-(n+2)/2}
		\left(\frac{n-2}{2}-C\rho_0\right)>0.
	\end{align*}
	Moreover, $H_\iota<0$ on $|\xi-\xi_0|=\ell$ and
	for sufficiently small $r>0$, uniformly in $\xi$,
	while $H_\iota\le3m/4$ on $0<r\le\rho_0$.
	Consequently, $W-H_\iota\ge0$ on the boundary
	of the cylinder truncated at a sufficiently small
	positive radius. If $W-H_\iota$ attained a negative interior minimum,
	then $W<H_\iota\le3m/4$, and hence \eqref{eq:degen}
	would imply
	\[
	\Delta_z H_\iota\le\Delta_z W
	\le C|\nabla W|=C|\nabla H_\iota|,
	\]
	a contradiction. Thus $W\ge H_\iota$ throughout the
	punctured cylinder. Letting $\iota\downarrow0$ yields
	$W\ge m/4$ whenever $|\xi-\xi_0|\le\ell/2$
	and $0<|z|\le\rho_0$.
\end{proof}

\Needspace{7\baselineskip}
We now use Lemma~\ref{lem:prop} to exclude interior contact
and establish the strict boundary derivative.
\begin{proposition}\label{prop:strict}
	Let $u$ solve \eqref{eq:two} with $1<p\le P$. Suppose $W$ in
	\eqref{eq:inversion} is nonnegative for all $\xi\in\Omega$ and
	$0<|z|<\lambda(\xi)$. In either case of Lemma~\ref{lem:center},
	\[
	W(\xi,z)>0\quad(0<|z|<\lambda(\xi)),\qquad
	\partial_r W(\xi,\lambda(\xi)e)<0\quad(e\in\Sn).
	\]
\end{proposition}

\begin{proof}
	\emph{Step 1. Strict positivity in the interior.}
	Suppose $W(\xi,z_0)=0$ at an interior point.
	By Lemma~\ref{lem:prop}(2) and connectedness,
	$W(\xi,\cdot)=0$ throughout the punctured ball.
	Thus $\nabla_z W=0$ and $\Delta_z W=0$ there.
	Since $W$ is nonnegative for all centers, each point of this
	slice is a minimum of $W$ in $\mathcal O_\lambda$.
	Consequently, $\nabla_\xi W=0$ as well.
	
	In the variable-radius case, if $\nabla u(x)=0$, then
	\eqref{eq:gain} gives $\nabla u(y)=0$, contradicting
	\eqref{eq:Wz} since $V>0$. Thus $\nabla u(x)\ne0$, and
	Lemma~\ref{lem:center}(2) gives $-\Delta_z W>0$, a contradiction. In the constant-radius case, the identity $\nabla_\xi W=0$
	gives $t^{2-n}\nabla u(x)=\nabla u(y)$.
	By \eqref{eq:Wz},
	\[
	(t^{-2}R_e-I)\nabla u(y)=\frac{(n-2)u(y)}r e.
	\]
	In particular, $\nabla u(y)\ne0$. If $p<P$ or $q<P$,
	the corresponding bracket in \eqref{eq:KW} is strictly
	positive, contradicting $\Delta_z W=0$.
	
	It remains to consider the double endpoint $p=q=P$,
	where both weights in \eqref{eq:KW} equal one.
	The matrix $t^{-2}R_e-I$ acts by $t^{-2}-1>0$ on $e^\perp$
	and by $-t^{-2}-1$ on $e$. Hence the tangential component
	of $\nabla u(y)$ vanishes, while its radial component gives
	\[
	\nabla\log u(\xi+z)
	=-\frac{(n-2)z}{\lambda^2+|z|^2}.
	\]
	Integrating, we obtain
	\[
	u(\xi+z)=C_*(\lambda^2+|z|^2)^{-(n-2)/2}
	\]
	throughout the punctured ball. Substituting this expression
	into \eqref{eq:two} yields
	\[
	n(n-2)\lambda^2 C_*^{1-P}
	=c_1+c_2\left(\frac{(n-2)r}{\lambda^2+r^2}\right)^P.
	\]
	Since the right-hand side is strictly increasing on
	$0<r<\lambda$, we again obtain a contradiction.
	
	\medskip
	\emph{Step 2. Strict radial derivative at the boundary.}
	At any point on $|z|=\lambda(\xi)$, there is an interior
	tangent ball in $\mathcal O_\lambda$, and the inward unit
	normal is
	\[
	\nu_{\mathrm{in}}
	=\frac{(\nabla\lambda,-e)}{\sqrt{1+|\nabla\lambda|^2}}.
	\]
	Its $z$ component is nonzero. Since the inner gradients
	are locally bounded up to the boundary,
	Lemma~\ref{lem:prop}(1) gives
	$\partial_{\nu_{\mathrm{in}}}W>0$.
	As $W$ vanishes along the boundary, all its tangential
	derivatives vanish. Therefore,
	\[
	\partial_r W=\nabla W\cdot(0,e)
	=-\frac{\partial_{\nu_{\mathrm{in}}}W}
	{\sqrt{1+|\nabla\lambda|^2}}<0.
	\]
\end{proof}
\subsection{Moving spheres with bounded centers}

\begin{proposition}\label{prop:bounded-centers}
Let $n\ge3$, $M>0$, $1<p\le P$ and $1<q\le(n+2)/(n-1)$.
Then \eqref{eq:main} admits no positive classical solution.
\end{proposition}

\begin{proof}
Suppose that $u$ is a positive classical solution of \eqref{eq:main}.
We first show how comparison for all spheres forces $u$ to be constant.
For the inverse points $y=\xi+z$ and $x=\xi+t^{-2}z$, let $h=|x-y|$. Then
\begin{equation}\label{eq:mod}
 h=\lambda(t^{-1}-t),\qquad
 W\ge0\ \Longleftrightarrow\
 \log u(y)-\log u(x)\le (n-2)\,\arsinh\frac{h}{2\lambda}.
\end{equation}
For any ordered pair $x\ne y$ and any prescribed $\lambda>0$, set
\[
 t=\exp\left(-\arsinh\frac{|x-y|}{2\lambda}\right),\qquad
 \xi=\frac{y-t^2x}{1-t^2},\qquad z=y-\xi .
\]
Then $z=t^2(x-y)/(1-t^2)$ and $|z|=\lambda t$, so these data
give $y=\xi+z$ and $x=\xi+t^{-2}z$. If comparison holds
for every sphere, we may fix $x,y$, let $\lambda\to\infty$ in
\eqref{eq:mod} and then exchange $x,y$. It follows that $u$ is constant.

We record a uniform starting criterion. Suppose for $y$ in a set
$K\subset\Rn$ we have, with the same $c,C$ for all $y\in K$,
\begin{equation}\label{eq:start}
 u(x)\ge c u(y)(1+|x-y|)^{2-n}\quad(x\in\Rn),\qquad
 \sup_{B_1(y)}|\nabla\log u|\le C .
\end{equation}
Then for all sufficiently small $\lambda$ we have $W>0$ whenever
the inner point is in $K$. For $h\le1$, concavity of $\arsinh$ on
$[0,\infty)$ gives the lower bound
$(n-2) h\,\arsinh(1/(2\lambda))$ on the right side of \eqref{eq:mod},
whereas the left side is at most $Ch$ by integration along the
segment from $y$ to $x$. For $h\ge1$, the bound $t\le\lambda/h$
yields
\[
 \frac{t^{2-n}u(x)}{u(y)}\ge c\left(\frac{h}{\lambda(1+h)}\right)^{n-2}
 \ge c(2\lambda)^{2-n}.
\]
Both comparisons are strict once $\lambda$ is sufficiently small
in terms of $n,c,C$.

For compact $K$, \eqref{eq:start} follows from positivity, local
$C^1$ regularity and exterior comparison with a multiple of $|x|^{2-n}$. We now use a family of spheres with bounded centers.
For $R>1/4$, consider all centers for which
\begin{equation}\label{eq:radii}
 \lambda_R(\xi)=R-\tfrac14\sqrt{1+|\xi|^2}>0.
\end{equation}
We have $|\nabla\lambda_R|\le1/4$. If $R\le R_1$ and
$\lambda_R(\xi)>0$, then $|\xi|<4R_1$ and $|y|<5R_1$.
Since $\lambda_R(\xi)\le R-1/4$, the starting criterion applies
simultaneously to all admissible centers for $R$ close to $1/4$.

Denote the comparison function for this family by $W_R$.
Suppose comparison fails for some radius parameter, and set
\[
 R_*=\inf\{R>1/4:\ W_R(\xi,z)<0\ \text{for some }
                   (\xi,z)\in\mathcal O_{\lambda_R}\}.
\]
By the starting criterion, $R_*>1/4$. Fix a point in
$\mathcal O_{\lambda_{R_*}}$. It remains admissible for $R$ just
below $R_*$, so continuity gives $W_{R_*}\ge0$ at that point.
This proves comparison on the entire open set without assuming
monotonicity in $R$. Choose $R_j\downarrow R_*$ and points with
$W_{R_j}(\xi_j,z_j)<0$. Write $\lambda_j=\lambda_{R_j}(\xi_j)$,
$r_j=|z_j|$ and $e_j=z_j/r_j$. The inner points lie in a common
compact set. By \eqref{eq:start} and the starting criterion,
$\inf_j\lambda_j>0$. After passage to a subsequence,
\[
 \xi_j\to\xi_*,\quad r_j\to r_*,\quad e_j\to e_*,\quad
 \lambda_j\to\lambda_{R_*}(\xi_*)>0 .
\]
In particular $\xi_*$ is an admissible center at $R_*$.
There are three possible limits for the displacements. We treat
the two cases $r_*>0$ together and then consider the puncture.

\emph{Interior and boundary contact.}
If $0<r_*<\lambda_{R_*}(\xi_*)$, continuity contradicts the strict interior
inequality of Proposition~\ref{prop:strict}. If $r_*=\lambda_{R_*}(\xi_*)$,
the radial derivative at $(\xi_*,\lambda_{R_*}(\xi_*)e_*)$ is strictly
negative. By continuity in the center, radius and displacement
away from the puncture, this derivative remains negative along
each segment from $r_j e_j$ to $\lambda_j e_j$ for large $j$. Hence
\[
 W_{R_j}(\xi_j,z_j)
 =-\int_{r_j}^{\lambda_j}\partial_r W_{R_j}(\xi_j,se_j)\ds>0,
\]
a contradiction.

\emph{Contact at the puncture.}
Suppose $r_*=0$. Choose $\ell>0$ so that
$K=\overline B_\ell(\xi_*)$ consists of admissible centers at $R_*$.
Take $0<\rho_1<\min_K\lambda_{R_*}$. On $K\times\{0<|z|\le \rho_1\}$
the inner gradients are uniformly bounded. Hence
\eqref{eq:degen} holds there for $W_{R_*}$ with a common constant.
Choose $\rho_0$ by Lemma~\ref{lem:puncture}. Proposition~\ref{prop:strict}
and compactness now give
\[
 m=\min_{\,\xi\in K,\,|z|=\rho_0}W_{R_*}(\xi,z)>0 .
\]
It follows that $W_{R_*}\ge m/4$ for
$|\xi-\xi_*|\le\ell/2$ and $0<|z|\le \rho_0$. As $z_j\to0$, the inverted points may escape to infinity. We
therefore change the displacement along with the radius so that
both transforms evaluate $u$ at the same exterior point. Set
\[
 \lambda'_j=\lambda_{R_*}(\xi_j),\qquad
 \alpha_j=\lambda'_j/\lambda_j,\qquad z'_j=\alpha_j^2 z_j.
\]
Then $\alpha_j\to1$ and $(\xi_j,z'_j)$ lies in the region just
described for all large $j$. Both comparisons involve the same inverted point
\[
 x_j=\xi_j+\frac{\lambda_j^2z_j}{|z_j|^2}
     =\xi_j+\frac{(\lambda'_j)^2z'_j}{|z'_j|^2}.
\]
Since $t'_j=|z'_j|/\lambda'_j=\alpha_j t_j$ with $t_j=r_j/\lambda_j$,
the violation and the critical comparison give
\begin{equation}\label{eq:recenter}
 \begin{aligned}
 u(\xi_j+z_j)&>t_j^{2-n}u(x_j)
 =\alpha_j^{n-2}(t'_j)^{2-n}u(x_j)\\
 &\ge\alpha_j^{n-2}\big(u(\xi_j+z'_j)+m/4\big).
 \end{aligned}
\end{equation}
The value at the common inverted point has canceled. Passing to the
limit now gives
$u(\xi_*)\ge u(\xi_*)+m/4$, a contradiction.

Thus comparison holds for every $R>1/4$. Given any center $\xi$ and radius
$\lambda>0$, the choice $R=\lambda+\sqrt{1+|\xi|^2}/4$ realizes
this sphere in \eqref{eq:radii}. By \eqref{eq:mod}, $u$ is constant,
contradicting \eqref{eq:main}.
\end{proof}

\subsection{Moving spheres with a common radius}\label{sec:unit}\label{sec:common}
We need a starting radius independent of the center, even where $u$ is
small. Lemma~\ref{lem:unit} gives the starting bounds \eqref{eq:start}
once the coefficients of the equation written in linear form are uniformly bounded.

\begin{lemma}\label{lem:global}
Let $M>0$, $p>1$ and $q>q_{\mathrm b}(p)$. Every positive classical entire solution of \eqref{eq:main} satisfies
\[
 \sup_{\Rn}\big(u+|\nabla u|+|\nabla\log u|\big)<\infty .
\]
The bound is uniform for $(p,q,M)$ in compact subsets of
$\{p>1,\ q>q_{\mathrm b}(p),\ M>0\}$.
In particular, \eqref{eq:start} holds with $K=\Rn$.
\end{lemma}
\begin{proof}
We use the gradient estimate of \cite[Theorem~A]{BGV}
and \cite[Theorem~1.1, $m=2$]{FSZ}. For the uniformity needed
in Subsection~\ref{sec:heights}, note that for $w=|\nabla u|^2>0$
the Bochner inequality and Young's inequality give
\[
 \Delta w+Mq w^{q/2-1}\nabla u\cdot\nabla w
 \ge \tfrac2n(u^p+Mw^{q/2})^2-2pu^{p-1}w\ge c w^q-C .
\]
The constants are uniform on compact subsets of $M>0$, $p>1$,
$q>q_{\mathrm b}(p)$, since the power $2p/(p+1)$ from Young's
inequality stays below $q$. At a positive maximum of $\chi^m w$,
with a standard unit-ball cutoff and a fixed integer $m\ge2/(q-1)$
throughout the parameter set, the maximum principle gives
\[
 c(\chi^m w)^q\le C\bigl(1+\chi^m w+(\chi^m w)^{(q+1)/2}\bigr).
\]
Thus $|\nabla u|\le C$. Averaging $u(y)\le u(x)+C$ on $B_1(y)$
and using Lemma~\ref{lem:localmass} bounds $u$.
Lemma~\ref{lem:unit} with $b=M|\nabla u|^{q-2}\nabla u$ and $c=u^{p-1}$
now gives the remaining estimates with the same uniformity.
\end{proof}
The following lemma isolates the common-radius argument shared by
both signs of $M$. Write $W_{u,\lambda}$ for \eqref{eq:inversion}
at constant radius $\lambda$.

\begin{lemma}[First failure of common-radius comparison]\label{lem:common-failure}
Let $n\ge3$, $p,q>1$ and let $u$ be a bounded positive classical
solution of \eqref{eq:main} satisfying \eqref{eq:start} with
$K=\Rn$. If $W_{u,\lambda}$ is negative at some admissible point for some
$\lambda>0$, let $\lambda_{\mathrm c}$ be the infimum of such radii.
Then $\lambda_{\mathrm c}>0$, and there exist centers $\xi_j$ such that
\[
 H_j=u(\xi_j)\to H\ge0,\qquad
 v_j(X)=\frac{u(\xi_j+X)}{H_j}\to v(X)
 \quad\text{in }C^2_{\loc}(\Rn),
\]
where $v>0$, $v(0)=1$ and
\[
 -\Delta v=H^{p-1}v^p+MH^{q-1}|\nabla v|^q,
 \qquad W_{v,\lambda_{\mathrm c}}\ge0
\]
for all admissible centers and displacements.
\Needspace{6\baselineskip}
At least one of the following two conditions must fail.
\begin{enumerate}
 \item[(i)] $W_{v,\lambda_{\mathrm c}}$ is strictly positive inside
 each punctured ball and has strictly negative radial derivative
 on its outer sphere.
 \item[(ii)] The functions $W_{v_j,\lambda_{\mathrm c}}$ satisfy
 \eqref{eq:degen} with a constant independent of $j$ on
 $|\xi|\le1$, $0<|z|\le\lambda_{\mathrm c}/2$ wherever
 $0\le W_{v_j,\lambda_{\mathrm c}}\le1$, for all sufficiently large $j$.
\end{enumerate}
\end{lemma}

\begin{proof}
The starting criterion gives $\lambda_{\mathrm c}>0$. Approaching
it from below gives $W_{u,\lambda_{\mathrm c}}\ge0$ for all
centers and all admissible displacements. Choose
$\lambda_j\downarrow\lambda_{\mathrm c}$ and points with
$W_{u,\lambda_j}(\xi_j,z_j)<0$. We may assume $z_j\to z_*$ and
$z_j/|z_j|\to e_*$. The centers may escape to infinity.

\emph{Step 1. Normalization and convergence.}
Set $H_j=u(\xi_j)$ and $v_j(X)=u(\xi_j+X)/H_j$.
By \eqref{eq:start}, the normalized functions satisfy
$e^{-CR}\le v_j\le e^{CR}$ and $|\nabla v_j|\le Cv_j$ on $B_R$.
Moreover,
\[
 -\Delta v_j=H_j^{p-1}v_j^p+MH_j^{q-1}|\nabla v_j|^q,
 \qquad v_j(0)=1.
\]
The right sides are locally uniformly bounded. Interior $W^{2,r}$
estimates for $r>n$, followed by Schauder estimates and diagonal
extraction, give $H_j\to H\ge0$ and $v_j\to v>0$ in
$C^2_{\loc}(\Rn)$. In particular, $v(0)=1$, and $v$ satisfies the
asserted limiting equation. For each fixed $\xi$ and
$0<|z|<\lambda_{\mathrm c}$,
\[
 W_{v_j,\lambda_{\mathrm c}}(\xi,z)
 =H_j^{-1}W_{u,\lambda_{\mathrm c}}(\xi_j+\xi,z)\ge0.
\]
Passing to the limit gives $W_{v,\lambda_{\mathrm c}}\ge0$ for
all centers.

\emph{Step 2. Exclusion of first failure.}
Suppose both (i) and (ii) hold. By construction,
$W_{v_j,\lambda_j}(0,z_j)<0$. If $0<|z_*|<\lambda_{\mathrm c}$,
local convergence contradicts (i). If $|z_*|=\lambda_{\mathrm c}$,
the evaluation points along the short radial segments from $z_j$ to
$\lambda_j z_j/|z_j|$ stay in a fixed compact set. Integration of the
radial derivative, which converges there to the negative derivative at
$(0,\lambda_{\mathrm c}e_*)$, gives the same contradiction. If $z_*=0$, choose $\rho_0$ by Lemma~\ref{lem:puncture} using
(ii), $\ell=1$ and $\rho_1=\lambda_{\mathrm c}/2$. On
$|\xi|\le1$, $|z|=\rho_0$, the inverted points have norm at most
$1+\lambda_{\mathrm c}^2/\rho_0$. By (i) and local convergence,
there is a common lower bound $0<m\le1$ there for all large $j$.
Since $m\le1$, condition (ii) suffices for the lemma, yielding
$W_{v_j,\lambda_{\mathrm c}}(0,z)\ge m/4$ for $0<|z|\le\rho_0$.
As in \eqref{eq:recenter}, setting $\alpha_j=\lambda_{\mathrm c}/\lambda_j$
keeps the inverted point fixed and yields
\[
 v_j(z_j)>\alpha_j^{n-2}\big(v_j(\alpha_j^2z_j)+m/4\big).
\]
Both inner points tend to zero, giving $1\ge1+m/4$.
This final contradiction completes the proof.
\end{proof}

We now apply the common-radius argument to the gradient source case.

\begin{proposition}\label{prop:common-radius}
Let $n\ge3$, $M>0$, $1<p\le P$ and $(n+2)/(n-1)<q\le P$.
Then \eqref{eq:main} admits no positive classical solution.
\end{proposition}

\begin{proof}
Suppose that $u$ is a positive classical solution of \eqref{eq:main}.
Since $q>q_{\mathrm b}(P)\ge q_{\mathrm b}(p)$,
Lemma~\ref{lem:global} supplies the starting bounds.
Suppose comparison fails and apply Lemma~\ref{lem:common-failure}.
For $H>0$ the limiting equation has two positive coefficients, so
Proposition~\ref{prop:strict} gives (i). For $H=0$, the limit $v$ is
positive harmonic with $v(0)=1$, so $v\equiv1$ and
$W_{v,\lambda_{\mathrm c}}=t^{2-n}-1$, again giving (i).
Condition (ii) follows from \eqref{eq:fixeddrift}, since
$M H_j^{q-1}$ and the inner gradients are uniformly bounded.
This contradicts Lemma~\ref{lem:common-failure}. Thus comparison
holds at every radius, forcing constancy by \eqref{eq:mod} and
contradicting \eqref{eq:main}.
\end{proof}

\begin{proof}[Proof of Theorem~\ref{thm:L}(i)]
By the strong minimum principle, any nonzero nonnegative solution
is positive. Proposition~\ref{prop:super} excludes positive solutions
when $p\le n/(n-2)$ or $q\le n/(n-1)$.
Propositions~\ref{prop:bounded-centers} and~\ref{prop:common-radius}
exclude positive solutions in the remaining parameter range.
\end{proof}

\section{Liouville theorems for gradient absorption}\label{sec:bounds}
We first establish global estimates for the absorption equation and
combine them with common-radius comparison to prove
Theorem~\ref{thm:L}(ii). These estimates are also uniform near
$(P,P)$ and will be used in Subsection~\ref{sec:heights}.
We then derive a local gradient estimate under the discriminant
condition and use an exact matrix identity to prove
Theorem~\ref{thm:disc}, including the equality case.
Finally, we compare our results with known nonexistence criteria.

\subsection{Global estimates and the case \texorpdfstring{$q\ge p$}{q >= p}}

We first apply Lemma~\ref{lem:common-failure} to bounded positive
superharmonic solutions. Proposition~\ref{prop:bounds} then shows
that both boundedness and superharmonicity are automatic when
$q\ge p$.

\begin{lemma}\label{lem:limit}
If $1<p\le P$ and $q\ge p$, there is no bounded positive superharmonic classical solution of $-\Delta u=u^p-|\nabla u|^q$ in $\Rn$.
\end{lemma}
\begin{proof}
Suppose such a solution exists. Since $0\le-\Delta u/u\le u^{p-1}\le C$,
Lemma~\ref{lem:unit} gives \eqref{eq:start}.
Suppose comparison fails and apply Lemma~\ref{lem:common-failure}.

\emph{Cancellation of the Kelvin weights.}
Write $v$ for $v_j$ or its limit. Then $-\Delta v=c_1v^p-c_2|\nabla v|^q\ge0$
with $c_1=H_j^{p-1}$, $c_2=H_j^{q-1}$ or their limits. At radius
$\lambda_{\mathrm c}$, write $A=t^{2-n}\nabla v(x)$ and $B=\nabla v(y)$.
For the weights in \eqref{eq:KW}, set $\Theta_a=t^{(n-2)(a-P)}$, $a=p,q$.
Since $p\le P$ and $q\ge p$, we have $\Theta_p\ge1$ and
$\Theta_p\ge\Theta_q$. Superharmonicity at the exterior point yields
$c_2\Theta_q|A|^q\le c_1\Theta_p V^p$. Thus
\begin{align*}
 -\Delta_z W&=c_1(V^p-v(y)^p)-c_2(|A|^q-|B|^q)+J,\\
 J&=c_1(\Theta_p-1)V^p-c_2(\Theta_q-1)|A|^q\ge0 .
\end{align*}
For $\Theta_q\le1$ both terms in $J$ are nonnegative.
For $\Theta_q>1$ the exterior inequality gives
$J\ge c_1V^p(\Theta_p/\Theta_q-1)\ge0$.
We can now discard $J$ before estimating the gradient difference.
For bounded centers and $0\le W\le1$, the logarithmic gradient
bound gives
\[
 |A|+|B|\le C(V+v(y))\le C(1+2v(y))\le C .
\]
Since $\nabla_\xi W=A-B$, the mean value inequality gives
$\Delta_z W\le C|\nabla_\xi W|$ on $0\le W\le1$, uniformly up to the
puncture on bounded sets of centers. This proves the second condition
and gives \eqref{eq:degen} on the open set $W<1$ for the limit.

\emph{Exclusion of contact.}
If $H=0$, the limit is positive harmonic with $v(0)=1$, so
$v\equiv1$ and (i) holds. Suppose $H>0$. By Lemma~\ref{lem:prop}(2)
on $W<1$, the zero set in a punctured slice is relatively open.
It is also closed there, so one interior zero forces equality on that slice. We use only the geometric
calculation based on \eqref{eq:Wz} in the proof of
Proposition~\ref{prop:strict}. On this slice $\nabla_\xi W=\nabla_z W=0$, so
$A=B\ne0$ and $\nabla\log v(\xi+z)=-(n-2)\,z/(\lambda_{\mathrm c}^2+|z|^2)$.
Thus $v$ agrees there with a positive multiple of a critical bubble.
In particular $-\Delta v>0$. Since $V=v(y)$ and $\Delta_z W=0$,
the transformed equation requires $J=0$.

If $q>p$ and $\Theta_q>1$, the lower bound for $J$ is strictly
positive because $\Theta_p/\Theta_q>1$. If $q>p$ and $\Theta_q\le1$,
at least one of $\Theta_p>1$ and $\Theta_q<1$ holds, again giving
$J>0$. For $q=p<P$ we have $J=(\Theta_p-1)(-\Delta v(y))>0$.
Finally, for $p=q=P$, division of the equation by $v^P$ gives a
constant on the left and a nonconstant function on the right.

Lemma~\ref{lem:prop}(1) now gives the strict boundary derivative, since
$W$ is small near the boundary and the normal has a nonzero $z$ component.
Thus (i) and (ii) of Lemma~\ref{lem:common-failure} both hold,
a contradiction. Comparison for all radii then forces constancy
by \eqref{eq:mod}, which is impossible.
\end{proof}
\paragraph{A gradient ratio criterion.}
We now establish the estimates needed to apply the preceding lemma.
Let $p>1$ and $q>q_{\mathrm b}(p)$, so that $\kappa>0$. Define
\[
 \mathcal Q(X)=\frac{(X-p/q)^2}{n-1}-\frac{p(p-q)}{q^2}+\frac{p(q-1)}q X .
\]
The dilation in Subsection~\ref{sec:previous} with amplitude
$|M|^{1/\kappa}$ reduces every $M<0$ to $-1$. Since $q>1$,
the positivity argument in
Section~\ref{sec:prelim} gives $u>0$ for every nonzero solution.

\begin{proposition}\label{prop:bounds}
Let $p>1$, $q>q_{\mathrm b}(p)$ and $M=-1$. Suppose $\mathcal Q(X)>0$ for every $X\ge0$. Every positive classical entire solution of \eqref{eq:main} satisfies
\begin{equation}\label{eq:grad}
 |\nabla u|^q\le u^p,\qquad \sup_{\Rn}u\le C,\qquad
 |\nabla u|+|\nabla^2 u|\le C u .
\end{equation}
Here $C$ depends on $n,p,q$ and can be chosen uniformly near $(P,P)$. The polynomial condition holds near $(P,P)$ and whenever $q\ge p>1$.
\end{proposition}

\begin{proof}
The gradient estimate makes $u$ superharmonic. We then use
superharmonicity to bound $u$ at an arbitrary point.
Positivity on the half-line implies $\mathcal Q(X)\ge c(1+X^2)$ there, by its leading term and compactness. At the double critical point the polynomial is $(X-1)^2/(n-1)+(P-1)X$. Thus the bound persists uniformly nearby. For $q\ge p$ we have $0<p/q\le1$ and $p(q-1)/q>0$, so all three terms are nonnegative on this half-line and cannot vanish simultaneously.

\emph{The gradient ratio.}
Fix $0<h<1$, set $s=u+h$ and choose $z=z(s)$ with $z_s=-s^{-p/q}$. Write $W=|\nabla z|^2$. On $\{W>0\}$ the equation is smooth and
\[
 X=\frac{s\Delta u}{|\nabla u|^2}
 =s^{2\kappa/q}\frac{W^{q/2}-(u/s)^p}{W},\qquad
 F(z,W)=\Delta z=s^{p/q-1} W(p/q-X).
\]
Differentiating with the other variable fixed gives
\[
 F_z=s^{2p/q-2} W\left(\frac{p(q-1)}q X-\frac{p(p-q)}{q^2}\right)-p h u^{p-1}/s,\qquad
 F_W=\frac pq s^{p/q-1}-\frac q2 s^{p(q-1)/q}W^{q/2-1}.
\]
For $e=\nabla z/\sqrt W$, we have $2Wz_{ee}=\nabla z\cdot\nabla W$. Using $|\nabla^2 z|^2\ge(\Delta z-z_{ee})^2/(n-1)$ in the Bochner formula yields
\begin{align*}
 \tfrac12\Delta W&\ge s^{2p/q-2}W^2(\mathcal Q(X)-E_h)
 +\left(F_W-\frac{\Delta z}{(n-1)W}\right)\nabla z\cdot\nabla W,\\
 E_h&=\frac{p h u^{p-1}}{s^{2p/q-1}W}.
\end{align*}

If the gradient inequality fails, fix a point and $\tau>0$ so that $W^{q/2}>1+\tau$ there for every sufficiently small $h$. Take a cutoff $0\le\chi\le1$ supported in the ball of radius $R$ about this point, equal to one at the center, with $|\nabla\chi|\le C/R$ and $|\Delta\chi|\le C/R^2$. At a maximum of $\chi^4W$,
\[
 W>\chi^{-4},\quad X\ge c_\tau s^{2\kappa/q} W^{q/2-1},\quad
 |\nabla W|\le CW/(R\chi),\quad \Delta W\le CW/(R\chi)^2.
\]
In particular $|F_W|\le C_\tau s^{p/q-1}(1+X)$. Dividing by $s^{2p/q-2}W^2$ gives
\begin{equation}\label{eq:shift}
 c(1+X^2)\le E_h+C_\tau\bigl((1+X)\omega+\omega^2\bigr),\qquad
 \omega=\frac1{R\chi s^{p/q-1}\sqrt W}.
\end{equation}
For $s\le1$, $E_h\le p h s^{2\kappa/q-1}\le p h^{\min(1,2\kappa/q)}$.
For $s>1$, the lower bound for $X$ gives $E_h\le C_\tau hX$.
If $q\le p$, then $\omega\le1/(Rh^{p/q-1})$.
If $q>p$, then $(2-q)_+<1$. From
$s^{2\kappa/q}\le C_\tau X W^{(2-q)_+/2}$ we obtain
\[
 \frac{\omega}{1+X}\le\frac{C_\tau}{R\chi}
 W^{-\left(1-(q-p)(2-q)_+/(2\kappa)\right)/2}\le\frac{C_\tau}{R},
\]
where $2\kappa=q(p-1)+2(q-p)$ for $q>p$, so
$(q-p)/(2\kappa)<1/2$. Taking $h$ small and then $R$ large contradicts \eqref{eq:shift}. Thus $-\Delta u\ge0$.

\emph{The height near the double critical point and for $q\le p$.}
Fix $x_0$, write $A=u(x_0)$ and $v(y)=u(x_0+A^{1-p/q}y)/A$. Then
\begin{equation}\label{eq:rescale-abs}
 -\Delta v=A^{2\kappa/q}(v^p-|\nabla v|^q)\ge0,\qquad
 |\nabla v|\le v^{p/q},\qquad v(0)=1 .
\end{equation}
Integration along line segments gives $|v^{1-p/q}-1|\le (|p-q|/q)|y|$
for $p\ne q$ and $|\log v|\le |y|$ for $p=q$. We need an annulus
$R\le|y|\le2R$ on which $v\ge c_R>0$ and $\rho_R=(n-2)(1/R+|p-q|/q)<1$.

Near $(P,P)$ take $R=2(n-2)$ and restrict $2R|p-q|/q\le1/2$. Then $c_R$
can be chosen uniformly and $\rho_R\le3/4$. For fixed $q<p$,
$\mathcal Q(0)=p[(n-1)q-(n-2)p]/[(n-1)q^2]>0$ allows us to take
\[
 R>\frac{(n-2)q}{(n-1)q-(n-2)p},\qquad
 c_R=\left(1+\frac{2(p-q)R}{q}\right)^{-q/(p-q)}.
\]
For $p=q$ take $R=2(n-2)$
and $c_R=e^{-2R}$.

Scale the positive first Dirichlet eigenfunction on this annulus
until it touches $v$ from below. Denote its eigenvalue by $\lambda_1$.
At a point of contact $y$, radial symmetry of the eigenfunction gives
$c=v(y)=\min_{|x|=r}v(x)$, where $r=|y|$. Superharmonicity gives
$v\ge c$ inside the sphere and $v(x)\ge c(r/|x|)^{n-2}$ outside, by
comparison on expanding annuli. The tangential derivatives vanish
at $y$, and the two comparisons give $-(n-2)c/r\le v_r\le0$. Hence
\[
 |\nabla v|/c^{p/q}\le ((n-2)/r)c^{1-p/q}\le \rho_R .
\]
At contact $-\Delta v\le\lambda_1 c$, hence $A^{2\kappa/q}(1-\rho_R^q)c_R^{p-1}\le\lambda_1$. This bounds $A$ independently of $x_0$.

\emph{The remaining case $q>p$.}
We no longer require proximity to $(P,P)$. At a minimum of $u+\xi |x|^2$ we have $|\nabla u|\le 2\sqrt{\xi u(0)}$ and $\Delta u\ge-2n\xi$. The equation gives $\inf u=0$ as $\xi\downarrow0$. Fix $K$ large and then $\ell>0$ small. The function $v(y)=\ell^{-1}u(\ell^{-(p-1)/2}y)$ solves
\[
 -\Delta v+\ell^\kappa|\nabla v|^q=v^p.
\]
We claim that every point lies within distance $K$ of $\{v\le1\}$. Otherwise a ball of radius $K$ inside $\{v>1\}$ touches that level set at a boundary point, by following a segment to a nearest point. About this ball's center use the barriers
\[
 w_1=1+\frac{K^2-r^2}{4n}\quad (r\le K),\qquad
 w_2=\frac{(K/r)^{n-1}-2^{1-n}}{1-2^{1-n}}\quad(K\le r\le2K).
\]
For fixed $K$ and small $\ell$,
\[
 -\Delta w_1+\ell^\kappa|\nabla w_1|^q<1,\qquad
 -\Delta w_2+\ell^\kappa|\nabla w_2|^q<0,
\]
since $\Delta w_2>0$ on the closed annulus. The boundary values
and comparison at an interior minimum give $v\ge w_1,w_2$ on
their respective domains. At the touching point we obtain
\[
 -\frac{n-1}{K(1-2^{1-n})}\le v_r\le-\frac K{2n},
\]
a contradiction for large $K$. Returning to $u$, every point is within distance $K\ell^{-(p-1)/2}$ of $\{u\le\ell\}$. Since $|\nabla u^{1-p/q}|\le1-p/q$, this bounds $u$ globally.

Finally, $0\le-\Delta u/u\le u^{p-1}\le C$. Lemma~\ref{lem:unit} gives
uniform interior $C^{1,\alpha}$ bounds
for $u/u(x_0)$ on $B_1(x_0)$, for some $\alpha>0$. The coefficients
$u(x_0)^{p-1}$ and $u(x_0)^{q-1}$ in the normalized equation are bounded,
so Schauder estimates give the last assertion of \eqref{eq:grad}.
\end{proof}

\begin{proof}[Completion of the proof of Theorem~\ref{thm:L}(ii)]
For $q\ge p>1$ we have $q>q_{\mathrm b}(p)$. If there were a nonzero nonnegative solution, the preceding normalization and Proposition~\ref{prop:bounds} would provide a bounded positive superharmonic solution with $M=-1$, contradicting Lemma~\ref{lem:limit}.
\end{proof}
\subsection{The discriminant and local gradient estimates}\label{sec:disclocal}

We now establish a local gradient estimate for the proof of
Theorem~\ref{thm:disc}. Assume $1<q<p$ and $\mathfrak D=\mathfrak D(p,q)\le0$ as in
\eqref{eq:disc}. The polynomial $\mathcal Q$ defined in the preceding subsection satisfies
\begin{equation}\label{eq:disc-poly}
 \mathcal Q(X)=\frac{(X-X_*)^2}{n-1}-\frac{(n-1)p^2}{4q^2}\mathfrak D,
 \qquad X_*=\frac pq\left(1-\frac{n-1}{2}(q-1)\right).
\end{equation}
The discriminant condition gives
\begin{equation}\label{eq:disc-range}
 \frac{2\kappa}{p}
 =q-2+\frac qp=\frac{n-1}{4}\big((q-1)^2-\mathfrak D\big)>0,
 \qquad 0<\beta:=1-\frac qp\le\frac1{n-1} .
\end{equation}
Thus $q>q_{\mathrm b}(p)$. To obtain an estimate valid throughout
$\mathfrak D\le0$, including all possible double roots at equality,
we first use a perturbed weight in a square identity and then return
to the exact power in Subsection~\ref{sec:discrigidity}.
\paragraph{A weighted square identity.}
Fix $M<0$ and let $u>0$ solve \eqref{eq:main} in a ball. For a smooth positive
function $g$ on $(0,\infty)$, take $\zeta'(u)=-g(u)$ and define
\[
 V=|\nabla\zeta|^2=g^2|\nabla u|^2,\quad
 B=\frac1{ug},\qquad a=-\frac{ug'}g.
\]
On $\{V>0\}$ set $X=u\Delta u/|\nabla u|^2$ and $Y=u^{p+1}/|\nabla u|^2$.
Then $X+Y=|M|u|\nabla u|^{q-2}$ and
\[
 \Delta\zeta=F(\zeta,V)
 =a BV-|M|g^{1-q}V^{q/2}+gu^p=BV(a-X).
\]
Since $\partial_\zeta=-Bu\partial_u$ at fixed $V$ and
$uB'/B=a-1$, we obtain
\begin{align*}
 F_V&=B\left(a-\tfrac q2(X+Y)\right),\\
 \frac{F_\zeta}{B^2V}
 &=-u a'(u)-a(a-1)+a(q-1)X+(aq-p)Y .
\end{align*}
Define
\[
 L=\tfrac12 Ba(q-1),\qquad
 \mathsf K=\nabla^2\zeta+L(\nabla\zeta\otimes\nabla\zeta-VI).
\]
We have
$\tr\mathsf K=BV(qa X_*/p-X)$ and
\[
 |\mathsf K|^2=|\nabla^2\zeta|^2+L\nabla\zeta\cdot\nabla V-2LVF+(n-1)L^2V^2 .
\]
In the Bochner identity the term $VF_\zeta$ contributes
$a(q-1)X$ after division by $B^2V^2$, and $2LVF$ contributes
$-2LX/B$ to the terms linear in $X$. These cancel, giving
\begin{equation}\label{eq:weighted-square}
 \begin{aligned}
 &\tfrac12\Delta V-(F_V-L)\nabla\zeta\cdot\nabla V\\
 &\quad=|\mathsf K|^2+B^2V^2
 \left[a(1-qa/p)-u a'(u)+(aq-p)Y
                     -\frac{n-1}{4}a^2\mathfrak D\right].
 \end{aligned}
\end{equation}
The completion of the square is pointwise, so no derivative of $L$
occurs.

\begin{proposition}[Local gradient estimate]\label{prop:disc-local}
Let $n\ge3$, $M<0$, $1<q<p$ and $\mathfrak D(p,q)\le0$.
Every positive classical solution of \eqref{eq:main} in $B_{2R}$
satisfies
\begin{equation}\label{eq:disc-local}
 |\nabla u|\le C\left(|M|^{-1/q}u^{p/q}
          +|M|^{1/(p-q)}R^{-p/(p-q)}\right)
 \quad\text{in }B_R ,
\end{equation}
where $C$ depends only on $n,p,q$.
\end{proposition}

\begin{proof}
The positive remainder degenerates at both ends of the range of $u$.
The key is to keep the same vanishing factor in the cutoff errors.

\emph{The weight.}
For $h>0$ take
\[
 g(u)=(u^\beta+h)^{-p/(q\beta)},\qquad
 t=\frac{u^\beta}{u^\beta+h},\qquad \sigma=t(1-t).
\]
Then $0<t<1$, $a=(p/q)t$ and $u a'(u)=(p\beta/q)\sigma$.
By $|\mathsf K|^2\ge(\tr\mathsf K)^2/n$ and
$(p/q)(1-\beta)=1$, the right-hand side of
\eqref{eq:weighted-square} is bounded below by
\[
 B^2V^2\left(\frac{(X-tX_*)^2}{n}+\sigma-p(1-t)Y\right).
\]
We use the trace of the full matrix since the derivative of $V$
in the gradient direction need not vanish at a cutoff maximum.

Let $\tau=2p\sqrt n$. Where $|M|V^{q/2}>1+\tau$ we have
\[
 |M|V^{q/2}=t^{p/\beta}|M|\frac{|\nabla u|^q}{u^p},
 \qquad X=Y\left(|M|\frac{|\nabla u|^q}{u^p}-1\right)>0 .
\]
Consequently, as $p/\beta>1$,
\begin{equation}\label{eq:disc-y}
 Y=\frac{Xt^{p/\beta}}{|M|V^{q/2}-t^{p/\beta}}
 \le \frac{tX}{\tau}.
\end{equation}
The factor $t$ controls the negative term even at small values of $u$.
By \eqref{eq:disc-poly} at zero,
\[
 X_*^2\le (n-1)\mathcal Q(0)=\frac pq\left(1-(n-2)\frac{p-q}{q}\right)
 =1-(n-3)\frac{p-q}{q}-(n-2)\left(\frac{p-q}{q}\right)^2<1.
\]
By \eqref{eq:disc-y}, $p(1-t)Y\le \sigma X/(2\sqrt n)$.
Young's inequality therefore gives
\begin{align*}
 \frac{(X-tX_*)^2}{n}+\sigma-p(1-t)Y
 &\ge \frac{(X-tX_*)^2}{2n}
       +\sigma\left(1-\frac{tX_*}{2\sqrt n}-\frac{\sigma}{8}\right)\\
 &\ge \frac{(X-tX_*)^2}{2n}+\frac{\sigma}{2}
 \ge \frac{\sigma}{2n}(1+X^2).
\end{align*}
Indeed, the parenthesis is at least $1-1/(2\sqrt n)-1/32>1/2$,
and $1+X^2\le3+2(X-tX_*)^2$.

\emph{The cutoff.}
Choose $0\le\chi\le1$ in $C_c^\infty(B_{2R})$, equal to one on
$B_R$, with $R|\nabla\chi|+R^2|\Delta\chi|\le C$. Suppose
$\max(\chi^4 V)>((1+\tau)/|M|)^{2/q}$. At a maximum point
$\chi>0$, $|M|V^{q/2}>1+\tau$ and $\chi\sqrt V\ge |M|^{-1/q}$.
The first and second derivative tests give
\[
 \nabla V=-4V\frac{\nabla\chi}{\chi},\qquad
 \Delta V\le-4V\frac{\Delta\chi}{\chi}
               +20V\frac{|\nabla\chi|^2}{\chi^2}.
\]
Since $|F_V-L|\le CB(1+X)$ by \eqref{eq:disc-y}, division of
\eqref{eq:weighted-square} by $B^2V^2$ gives
\[
 \frac{\sigma}{2n}(1+X^2)
 \le C\big((1+X)\omega+\omega^2\big),\qquad
 \omega=\frac1{R\chi B\sqrt V}\le\frac{|M|^{1/q}ug}{R}.
\]
The identity $u^\beta=ht/(1-t)$ gives
\[
 \frac{ug}{\sigma}
 =h^{-p/q}t^{1/\beta-1}(1-t)^{p/q-1}\le h^{-p/q}.
\]
Take $h=(K|M|^{1/q}/R)^{q/p}$ with $K=K(n,p,q)$ sufficiently large.
Then $\omega\le\sigma/K$. Since $0<\sigma\le1/4$, the right-hand
side is at most $C\sigma(1+X^2)/K$, a contradiction for large $K$.
Thus on $B_R$
\[
 |\nabla u|\le \left(\frac{1+\tau}{|M|}\right)^{1/q}
                     (u^\beta+h)^{p/(q\beta)}.
\]
Since $1/\beta=p/(p-q)$ and $(1/\beta-1)/q=1/(p-q)$, this proves
\eqref{eq:disc-local}.
\end{proof}
\subsection{Proof of the discriminant criterion}\label{sec:discrigidity}

Using the preceding local gradient estimate and the exact square
identity, we handle $\mathfrak D\le0$ in a single argument. Penalizing
both ends of the range of $z$ keeps the maximizing sequence at finite
positive heights. Only a double root at zero survives the first limit.
We then rescale at the first radius where the profiles depart from the
limiting distance function.

\begin{proof}[Proof of Theorem~\ref{thm:disc}]
Suppose a nonzero nonnegative solution exists. By
\eqref{eq:disc-range} we have $\kappa>0$. The dilation of Subsection~\ref{sec:previous} thus gives $M=-1$.
Positivity follows from Section~\ref{sec:prelim}. Define
\[
 z=\frac{q}{p-q}u^{1-p/q},\qquad W=|\nabla z|^2=\frac{|\nabla u|^2}{u^{2p/q}}.
\]
Applying Proposition~\ref{prop:disc-local} on expanding balls gives
$0<m:=\sup_{\Rn}W<\infty$, since no positive constant solves the
equation. We do not yet know that $m\le1$.

\emph{The exact square.}
In this proof $c$ is a fixed exponent. Set
\[
 2c=\frac{q-1}{\beta},\qquad H=\left(\frac{q}{p-q}\right)^{2c}.
\]
Then $2c-1=2\kappa/(p-q)>0$ and
\[
 E:=\frac{2c-1}{\beta}-(n-1)c^2=-\frac{n-1}{4\beta^2}\mathfrak D\ge0 .
\]
Since $u^{(p-q)/q}=q/[(p-q)z]$, the equation for $z$ is
\begin{equation}\label{eq:disc-z}
 \Delta z=\frac{W}{\beta z}+Hz^{-2c}(1-W^{q/2}).
\end{equation}
Define
\begin{align*}
 \mathsf T&=z\nabla^2 z+c(\nabla z\otimes\nabla z-WI),\\
 \mathcal L_z&=\Delta-\left[\frac{2(1/\beta-c)}{z}\nabla z
             -qHz^{-2c}|\nabla z|^{q-2}\nabla z\right]\cdot\nabla .
\end{align*}
Taking $g=u^{-p/q}$ in \eqref{eq:weighted-square} gives
$a=p/q$, $\zeta=z$, $B=q/[(p-q)z]$, $L=c/z$ and
$z\mathsf K=\mathsf T$. Thus
\begin{equation}\label{eq:disc-square}
 \frac{z^2}{2}\mathcal L_z W=|\mathsf T|^2+E W^2 .
\end{equation}
When applied to a translated or limiting profile, $\mathsf T$ and
$\mathcal L_z$ are evaluated with that profile. The identity also holds
at critical points. Indeed, $q>1$ gives
a continuous drift when the vector $|\nabla z|^{q-2}\nabla z$ is
set to zero there. Interior Schauder estimates applied twice to
\eqref{eq:disc-z} give $z\in C^{3,\theta}_{\loc}$ for some $\theta>0$,
since the derivative of $|\xi|^q$ is locally H\"older continuous.
Where $W=0$ we have $\nabla W=0$ and $\Delta W/2=|\nabla^2 z|^2$.

\emph{Selecting a maximizing sequence.}
We claim that there are points $x_j$ such that
\begin{equation}\label{eq:disc-select}
 W(x_j)\longrightarrow m,\qquad
 0<\liminf_{j\to\infty}z(x_j)\le\limsup_{j\to\infty}z(x_j)<\infty .
\end{equation}
By \eqref{eq:disc-z}, for any real $s$,
\begin{align}
 z^2\mathcal L_z(z^s)
   &=s z^s\big[(s-1-1/\beta+2c)W
              +Hz^{1-2c}(1+(q-1)W^{q/2})\big],
       \label{eq:disc-powers}\\
 \tr\mathsf T
   &=(1/\beta-(n-1)c)W+Hz^{1-2c}(1-W^{q/2}).
       \label{eq:disc-trace}
\end{align}
In particular, $1+(q-1)W^{q/2}\ge1$. Set $\psi(z)=\sqrt z+1/\sqrt z$. For $\rho>0$ choose a maximum
point $x_\rho$ of
\[
 W_\rho(x)=W(x)-\rho\psi(z(x))-\rho^{6+4c}\sqrt{1+|x|^2} .
\]
Such a point exists because $W_\rho(x)\to-\infty$ as $|x|\to\infty$.
Comparison with each fixed point gives $\max W_\rho\to m$ as
$\rho\downarrow0$. At $x_\rho$ all three terms in
\[
 (m-W)+\rho\psi(z)+\rho^{6+4c}\sqrt{1+|x_\rho|^2}
 =m-\max W_\rho\longrightarrow0
\]
are nonnegative. In particular $W\to m$, $\rho\sqrt z\to0$ and
$(\rho/m)^2\le z\le(m/\rho)^2$ for small $\rho$. Using $W\le m$ gives
\[
 \rho^{6+4c} z^2|\mathcal L_z\bigl(\sqrt{1+|x|^2}\bigr)|
 \le C\rho^{6+4c}(z^2+z+z^{2-2c})
 \le C\rho^{\min\{2+4c,10\}}=o(\rho).
\]
Here $C$ depends only on $m,n,p,q$. For $c\le1$ the upper bound on $z$ controls $z^{2-2c}$ by $C\rho^{-4+4c}$. For $c>1$ its lower bound controls this term by $C\rho^{4-4c}$. Multiplication by $\rho^{6+4c}$ gives the stated error in both cases.

Since
$\mathcal L_z W_\rho\le0$ at this maximum, \eqref{eq:disc-square} yields
\begin{equation}\label{eq:disc-penalty}
 0\le 2\big(|\mathsf T|^2+EW^2\big)
       \le\rho z^2\mathcal L_z\psi+o(\rho).
\end{equation}
If $z(x_\rho)\to0$ along a subsequence,
\eqref{eq:disc-powers} and $2c>1$ give
\[
 z^{2c-1/2}z^2\mathcal L_z\psi\longrightarrow
       -\tfrac H2\big(1+(q-1)m^{q/2}\big)<0 .
\]
This contradicts \eqref{eq:disc-penalty} after division by $\rho$.

Suppose instead that $z(x_\rho)\to\infty$ along a subsequence. The trace of the matrix in the square is decisive here. We have
$z^2\mathcal L_z\psi=O(\sqrt z)$, and the sign of its leading term
is not known. The convergence $\rho\sqrt{z(x_\rho)}\to0$ already
forces the right-hand side of \eqref{eq:disc-penalty} to tend to zero.
Thus $E=0$ and $\mathsf T\to0$. Since $m>0$ and $2c>1$,
\eqref{eq:disc-trace} gives $1/\beta=(n-1)c$. It follows that
$0=E=(n-1)c(c-1)$, whence $c=1$ and $\beta=1/(n-1)$. Using
\eqref{eq:disc-powers} once more gives
\[
 z^{-1/2}z^2\mathcal L_z\psi\longrightarrow
        \tfrac12\bigl(1/2-(n-2)\bigr)m<0 ,
\]
again contradicting \eqref{eq:disc-penalty}. This proves
\eqref{eq:disc-select}.

\emph{Rigidity of the first limit.}
The translates $z_j(x)=z(x_j+x)$ are $\sqrt m$-Lipschitz. By
\eqref{eq:disc-select} a subsequence converges locally uniformly in
$\Rn$ to $z_0\ge0$ with $z_0(0)>0$. Let $\Omega$ be the component of
$\{z_0>0\}$ containing the origin. On compact subsets of $\Omega$
the $z_j$ are uniformly bounded above and away from zero. Interior
$W^{2,r}$ and Schauder estimates in \eqref{eq:disc-z} yield convergence
in $C^2_{\loc}(\Omega)$ after extraction.
Thus $|\nabla z_0|^2\le m$ with equality at zero.
By \eqref{eq:disc-square} and the strong maximum principle with
locally bounded drift, $|\nabla z_0|^2\equiv m$ in $\Omega$.
Both terms on the right of \eqref{eq:disc-square} vanish. Hence
\begin{equation}\label{eq:disc-hessian}
 E=0,\qquad \nabla^2 z_0=\frac{c}{z_0}(mI-\nabla z_0\otimes\nabla z_0).
\end{equation}
The eigenvalues of this Hessian are zero in the gradient direction
and $cm/z_0$ in the other $n-1$ directions. Thus $\Delta z_0=(n-1)cm/z_0$.
A second application of the Bochner formula gives
\begin{equation}\label{eq:disc-rigidity}
 0=\tfrac12\Delta |\nabla z_0|^2
   =|\nabla^2 z_0|^2+\nabla z_0\cdot\nabla\Delta z_0
   =\frac{(n-1)m^2}{z_0^2}c(c-1).
\end{equation}
Since $c>1/2$, we have $c=1$. To see the role of the double root,
observe that $E=0$ implies
\[
 \frac{q X_*}{p}=1-(n-1)\beta c=\frac{1-c}{c}.
\]
Consequently \eqref{eq:disc-rigidity} excludes both signs of a nonzero
double root. The only possible exponents are
\[
 \beta=\frac1{n-1},\qquad q=\frac{n+1}{n-1},\qquad
 p=\frac{n+1}{n-2}.
\]
Comparing $\Delta z_0=(n-1)m/z_0$ with \eqref{eq:disc-z} gives
$Hz_0^{-2}(1-m^{q/2})=0$. Thus $m=1$, and the original function $z$
is now known to be $1$-Lipschitz.

\emph{The distance profile.}
By \eqref{eq:disc-hessian}, $\nabla^2(z_0^2/2)=I$ in $\Omega$.
Since $|\nabla z_0|=1$, integration gives $z_0=|x-x_*|$ there for
some $x_*$. By continuity $\partial\Omega\subset\{x_*\}$, so
connectedness of $\Rn\setminus\{x_*\}$ extends the formula to all of $\Rn$.

\emph{The first radius of departure.}
After translating the profiles once more, that is, replacing
$z_j(x)$ by $z_j(x_*+x)$, we have $z_j\to|x|$ locally uniformly and
in $C^2_{\loc}$ off the origin. Since $z_j(0)\to0$ and all $z_j$
are translates of $z$, we have $\inf_{\Rn}z=0$. Thus for each fixed
$j$, $\inf_{\Rn}z_j=0$, and every minimizing sequence for $z_j$
escapes to infinity by positivity on compact sets. Set
\[
 b_j(r)=\min_{|x|=r}z_j(x),\qquad
 R_j=\inf\{r\ge1:b_j(r)\le r/2\}.
\]
The preceding observation gives $R_j<\infty$. Each $b_j$ is
$1$-Lipschitz and $b_j(r)\to r$ uniformly on every fixed interval
$[1,L]$. Thus $R_j\to\infty$ and, for all large $j$, continuity at
the first contact gives
\[
 b_j(R_j)=R_j/2,\qquad z_j(x)\ge|x|/2\quad(1\le |x|\le R_j).
\]

\emph{The second limit.}
Let $S_j(y)=z_j(R_jy)/R_j$. Since $|\nabla S_j|\le1$ and
$S_j(0)\to0$, a subsequence converges uniformly on $\overline B_1$
to a function $S$. For each fixed $y\ne0$ with $|y|\le1$, we
eventually have $R_j|y|\ge1$. The first contact and uniform convergence
on the outer sphere therefore imply
\begin{equation}\label{eq:disc-contact}
 |y|/2\le S(y)\le|y|,\qquad S(0)=0,\qquad
 \min_{|y|=1}S(y)=1/2 .
\end{equation}
Here the upper bound follows from $S_j(y)\le S_j(0)+|y|$. Since
$H=(n-2)^2$, equation \eqref{eq:disc-z} becomes
\[
 \Delta S_j=\frac{n-1}{S_j}|\nabla S_j|^2+
      \frac{(n-2)^2}{R_j S_j^2}(1-|\nabla S_j|^q).
\]
On compact subsets of $B_1\setminus\{0\}$ the $S_j$ are uniformly
bounded away from zero for large $j$. The interior estimates used for
the first limit give $C^2_{\loc}$ convergence there and
$\Delta S=(n-1)|\nabla S|^2/S$.

The limit equation and \eqref{eq:disc-contact} alone do not force
$|\nabla S|$ to attain one in the punctured ball. Indeed, the function
$S_0(y)=(|y|^{2-n}+2^{n-2}-1)^{-1/(n-2)}$, extended by $S_0(0)=0$,
satisfies \eqref{eq:disc-contact} and solves the limit equation because
$S_0^{2-n}$ is harmonic away from zero. Yet direct differentiation
shows $|\nabla S_0|<1$ for $y\ne0$.

\emph{Transfer of the gradient maximum.}
The missing information comes from the first limit. For a fixed unit
vector $e$ we have $|\nabla z_j(e)|\to1$.
We apply the maximum principle to
$|\nabla z_j|^2$ using \eqref{eq:disc-square} separately on each
ball $B_{R_j/2}$. The drift is bounded on each closed ball, since
$z_j$ has a positive minimum there. No uniform bound in $j$ is needed.
For $R_j/2>1$ this gives
\begin{equation}\label{eq:disc-transfer}
 \begin{aligned}
 1\ge\max_{|y|=1/2}|\nabla S_j(y)|^2
 &=\max_{|x|=R_j/2}|\nabla z_j(x)|^2\\
 &=\max_{|x|\le R_j/2}|\nabla z_j(x)|^2
 \ge|\nabla z_j(e)|^2\longrightarrow1 .
 \end{aligned}
\end{equation}
Uniform convergence of the gradients on $1/3\le |y|\le2/3$ and \eqref{eq:disc-transfer} give
$\max_{|y|=1/2}V=1$ for $V=|\nabla S|^2\le1$. Since $S$ is locally
bounded away from zero in the punctured ball, $\Delta S=(n-1)V/S$ implies
smoothness there. Expanding the square on the right below gives
$|\nabla^2 S|^2+S^{-1}\nabla S\cdot\nabla V-(n-1)V^2/S^2$, so Bochner's formula yields
\[
 \tfrac12\Delta V-\frac{n-2}{S}\nabla S\cdot\nabla V
   =S^{-2}|\nabla^2(S^2/2)-VI|^2\ge0 .
\]
The strong maximum principle on the connected punctured ball yields
$V\equiv1$ and hence $\nabla^2(S^2/2)=I$. As for the first limit,
$S(y)=|y-y_*|$ for some $y_*$. Continuity at zero gives $y_*=0$,
contrary to the boundary minimum in \eqref{eq:disc-contact}.
This excludes the zero double root as well and completes the
proof for $\mathfrak D\le0$.
\end{proof}

\begin{remark}[Comparison with the radial criterion of Serrin and Zou]\label{rem:disccomparison}
The criterion \eqref{eq:SZ} is equivalent to the polynomial test
of Serrin and Zou \cite[(7.1)]{SZ} at $t=q$.
On $\mathfrak D=0$ with $1<q<p$, set $\tau=(n-1)(q-1)/2$. Then
\[
 p=\frac{n-1+2\tau}{n-1-2\tau+\tau^2},\qquad
 0<\tau<2,\qquad X_*=\frac pq(1-\tau).
\]
For $n=4$, the pairs $(24/11,3/2)$, $(5/2,5/3)$ and $(8/3,2)$
give positive, zero and negative double roots, respectively.
We have $q>q_{\mathrm b}(p)$ by \eqref{eq:disc-range} and $p<P$ since
\[
 (n-2)(n-1-2\tau+\tau^2)(P-p)=(n-2)(2-\tau)^2+4(\tau-1)^2>0.
\]
For $p>n/(n-2)$, substitution in \eqref{eq:SZ} gives
\[
 (n-1)(p-q)^2-2(n-2)(P-p)q\kappa(p,q)
 =\frac{p^2\tau^3(4-3\tau)}{(n-1)^2}.
\]
Thus \eqref{eq:SZ} fails for $0<\tau<4/3$, while
Theorem~\ref{thm:disc} excludes all positive solutions.
At $\tau=1$ the difference remains positive if $p$ is decreased
slightly at fixed $q$, so the improvement extends into $\mathfrak D<0$.
For $4/3\le\tau<2$, \eqref{eq:SZ} excludes positive radial solutions.
Theorem~\ref{thm:disc} requires no symmetry or decay assumptions.
In particular, we do not assume the asymptotic expansions of the
solution and its first derivatives at infinity required by the
symmetry theorem of Gidas, Ni and Nirenberg \cite[Theorem~4]{GNN}.
\end{remark}

\begin{remark}[The quadratic gradient term]\label{rem:quadratic}
For $q=2$ and $M\ne0$, the substitution $w=(e^{Mu}-1)/M$
\cite[(1.9)--(1.11)]{ZJ26} gives $-\Delta w=g(w)=e^{Mu}u^p$.
For $M<0$, extend $g$ by zero for $w\ge1/|M|$.
The function $g$ is locally bounded on $(0,\infty)$. By
Li and Zhang \cite[Theorem~1.3]{LiZhang}, nonexistence follows if $g(w)/w^P$ is nonincreasing on $(0,\infty)$
and strictly decreasing on the range of $w$. With $z=|M|u$,
\[
 \frac{wg'(w)}{g(w)}=\begin{cases}
 (1-e^{-z})(1+p/z),& M>0,\\
 (e^z-1)(p/z-1),& M<0.
 \end{cases}
\]
This ratio is less than $P$ for $M>0$, $1<p\le P$, $P\ge2$,
and for $M<0$, $1<p\le\min\{2,P\}$.
For $M<0$, $n=4$ and $1<p\le27/10$, the same conclusion follows
from the exponential series, since
\[
 \frac{20}{z}\big[3z+(z-p)(e^z-1)\big]
 \ge 6-7z+z^2+z^3\ge 3(z-4/3)^2+2/3>0.
\]
Thus for $8/3<p\le27/10$ there is no positive solution even though
$\mathfrak D(p,2)=1-8/(3p)>0$. The condition $\mathfrak D\le0$
in Theorem~\ref{thm:disc} is therefore not necessary for nonexistence.
\end{remark}

\section{The solvability boundary near the double critical point}\label{sec:rad}
We construct the family in \eqref{neg-eq:branch} and prove sufficiency
in \eqref{eq:iff}. For necessity, we match a general solution, after
translation and dilation, to a radial profile with the same gradient
coefficient, value and gradient at the origin. Subsections~\ref{sec:sphere} and~\ref{sec:rigidity} compare their reaction exponents.
\subsection{Construction of the radial branch}
Since $\kappa>0$ near $(P,P)$, the dilation in
Subsection~\ref{sec:previous} allows us to take $|M|=1$ for necessity.
Suppose $D(\mu,\eps)=\delta$ and $\mu M<0$. For a profile
$w=w_{\mu,\eps}$ solving \eqref{neg-eq:branch} and any center
$x_0\in\Rn$, the corresponding solution of \eqref{eq:main} is
\begin{equation}\label{eq:recover}
 \begin{aligned}
 u(x)&=\frac{A}{w(0)}\,w\left(
 \left(\frac{A}{w(0)}\right)^{(p-1)/2}
 \frac{|x-x_0|}{\sqrt{n(n-2)}}\right),\\
 A&=u(x_0)=w(0)\left(\frac{|\mu|[n(n-2)]^{(q-2)/2}}{|M|}\right)^{1/\kappa}.
 \end{aligned}
\end{equation}
Indeed, substitution gives
$M(A/w(0))^\kappa=-\mu[n(n-2)]^{(q-2)/2}$.
The factor $w(0)$ appears because \eqref{neg-eq:branch} normalizes
$w$ at $r=1$.

Up to normalization, $U_0$ is a Sobolev extremal \cite{Aubin76,Talenti76}.
In the energy space, translations and dilations generate the kernel
of the linearized equation \cite[Appendix]{BE91}. For the extension
to the critical $m$-Laplace equation, see \cite{PV21}.

The bubble satisfies $U_0'(1)+\frac{n-2}{2}U_0(1)=0$.
Imposing this condition on $w$ removes the
dilation mode from the kernel of the linearized problem, while varying
$D$ supplies the missing direction in the range. Taking $-\Delta w$ as the unknown
also gives simultaneous control of $w/U_0$ and $w_r/U_0'$.

\begin{proposition}\label{prop:IFT}
For $(\mu,\eps)$ near $(0,0)$, equation \eqref{neg-eq:branch}
has a unique solution near $(n(n-2) U_0^P,0)$ in the variables
$(-\Delta w,D)\in Y_1\times\R$, with $Y_1$ as defined in Section~\ref{sec:prelim}.
The solution depends smoothly on both parameters. The profile $w$
has fast decay and $w_r<0$ for $r>0$. Extending $w_r/U_0'$ continuously
to zero, we have
\begin{gather}
 D(0,\eps)=0,\qquad w_{0,\eps}=U_0,\qquad D_\mu(0,0)=0,\label{eq:vanish}\\
 |D|+\|w/U_0-1\|_\infty+\|w_r/U_0'-1\|_\infty\le C|\mu|.\label{eq:quot}
\end{gather}
\end{proposition}

\begin{proof}
For $g=-\Delta w\in Y_1$, the radial flux formula gives a finite
limit of $w$ at infinity, which must vanish by \eqref{neg-eq:branch}.
Lemma~\ref{lem:newton} then gives $w=\N g$. Its estimates and the
flux formula show that $w/U_0$ and $w_r/U_0'$ are bounded linear
functions of $g$ in the supremum norm, with
$w_r/U_0'=g(0)/[n(n-2)]$ at zero.

For $g$ near $n(n-2)U_0^P$ both quotients lie in $[1/2,3/2]$. The map
\[
 (g,D,\mu,\eps)\mapsto
 \left(g-n(n-2)\,w^{P-D}+\mu|w_r|^{P-\eps},\,w_r(1)+{\frac{n-2}{2}}w(1)\right)
\]
is smooth into $Y_1\times\R$. Factoring out $U_0^{P-D}$ and
$|U_0'|^{P-\eps}$ leaves powers of the positive quotients.
Both $(n-2)(P-D)$ and $(n-1)(P-\eps)$ exceed $n+1$ by a fixed margin,
absorbing all fixed powers of $\log r$ at infinity. At zero,
$|U_0'|^{P-\eps}(\log|U_0'|)^j$ extends continuously by zero for every
$j$, so all parameter derivatives exist even for $1<q<2$.

It remains to check invertibility.
At $(n(n-2)U_0^P,0,0,0)$ the derivative in $(g,D)$ is a compact
perturbation of the identity on $Y_1\times\R$, since
$\N:Y_1\to X$ is compact and $U_0^{P-1}X\subset Y_1$ continuously.
A kernel element $(h,\zeta)$ gives $\phi=\N h$ satisfying
\[
 (-\Delta-n(n-2)P U_0^{P-1})\phi=-n(n-2)\,\zeta U_0^P\log U_0,\qquad
 \phi_r(1)+{\frac{n-2}{2}}\phi(1)=0.
\]
The dilation mode of $U_0$ is
\[
 Z_0(r)=\frac{n-2}{2}U_0(r)+rU_0'(r)
       =Z\bigl(\sqrt{n(n-2)}\,r\bigr).
\]
It satisfies $(-\Delta-n(n-2)P U_0^{P-1})Z_0=0$.
Integration by parts is justified by \eqref{eq:mass} and regularity at zero. Since
\begin{equation}\label{eq:projection0}
 \int_{\Rn} {Z_0} U_0^P\log U_0\dx
 =\frac{n}{(P+1)^2}\int_{\Rn} U_0^{P+1}\dx>0,
\end{equation}
we have $\zeta=0$. The identity follows by integrating $r U_0' U_0^P\log U_0$ and using ${\frac{n-2}{2}}=n/(P+1)$. Since $\phi\in X$ is radial and belongs to the energy space, the
nondegeneracy of the critical bubble \cite[Appendix]{BE91} gives
$\phi\in\operatorname{span}\{Z_0\}$. The condition at $r=1$ forces
$\phi=0$ because $Z_0'(1)+\frac{n-2}{2}Z_0(1)\ne0$; hence $h=0$. The Fredholm alternative and the implicit function theorem give the branch and \eqref{eq:quot}. Positivity, strict decrease and fast decay follow from the quotient bounds and \eqref{eq:mass}.

At $\mu=0$ the solution is $(U_0,0)$ for all $\eps$. Differentiating in $\mu$ at the origin and testing again with ${Z_0}$ gives $D_\mu(0,0)=0$ because $\int_{\Rn}{Z_0}|U_0'|^P\dx=0$. Indeed ${Z_0}(1/r)=-r^{n-2}{Z_0}(r)$ and $|U_0'(1/r)|=r^{n-2}|U_0'(r)|$, while $(n-2)(P+1)=2n$.
\end{proof}
\subsection{The radial fold and existence of solutions}\label{sec:fold}

Since $D(0,\eps)=0$ and $D_\mu(0,0)=0$, two derivatives determine
the quadratic part of $D$. The sign of $D_{\mu\mu}$ gives strict
concavity, and $-D_{\mu\eps}/D_{\mu\mu}$ gives the leading
displacement of the maximum. We compute both by testing the
equation on the sphere against the dilation mode. Use stereographic coordinates $z\in\Rn$, $r=|z|$ and $\zeta=(y,t)\in\Sph\subset\Rn\times\R$ given by
\[
 y=\frac{2z}{1+r^2},\qquad t=\frac{1-r^2}{1+r^2},\qquad
 \chi=1-t^2,\quad U_0=\left(\frac{1+t}{2}\right)^{(n-2)/2}.
\]
Let $c_0=n(n-2)/4$, $\A=-\Delta_{\Sph}+c_0$, $\LS=\A-c_0P=-\Delta_{\Sph}-n$, and set
$\T V=U_0^{-1}\nabla_z(U_0 V)=\nabla_z V-{\frac{n-2}{2}}yV$. The identity
$-\Delta_z(U_0 V)=4U_0^P\A V$ gives, for $V=w_{\mu,\eps}/U_0$,
\begin{equation}\label{eq:V}
 \A V=c_0 U_0^{-D}V^{P-D}-\frac\mu4 U_0^{-\eps}|\T V|^{P-\eps}.
\end{equation}
The equation holds in distributions across $(0,-1)$. The function $V$ is bounded, the right-hand side is integrable, and moving the operator onto a test function cut off on a cap of radius $\eta$ costs $O(\eta^{n-2})$. We may also differentiate the distributional identity with respect to the parameters. The quotient bounds in Proposition~\ref{prop:IFT} give
$|\T V|=\frac{n-2}{2}\sqrt\chi\, (w_r/U_0')$, with $w_r/U_0'$ uniformly positive. The fixed powers of $\chi$ and $U_0$ with any fixed number of logarithmic factors remain integrable for small parameters.

The axial density is proportional to $\chi^{(n-2)/2}$. Write
\[
 H_\eps=U_0^{-\eps}\left(\frac{n-2}{2}\sqrt\chi\right)^{P-\eps}.
\]
\begin{proposition}\label{prop:variations}
At $(\mu,\eps)=(0,0)$ one has
\begin{equation}\label{eq:variation}
 D_{\mu\eps}=\frac{\fint_{\Sph} H_0\dvol}{(n-2)(n+P)}>0,\qquad
 D_{\mu\mu}=-\frac{2P^2\fint_{\Sph} H_0^2\dvol}{(n-2)^3(n+P)^2}<0.
\end{equation}
\end{proposition}
\begin{proof}
We first compute $D_{\mu\eps}(0,0)$.
Since $\LS t=0$ and $\fint_{\Sph} t(-\log U_0)\dvol=-\frac{n-2}{2n}$ by integration by parts against $(\chi^{n/2})^\prime=-nt\chi^{(n-2)/2}$, differentiating \eqref{eq:V} at $\mu=0$ and projecting onto $t$ yields
\[
 D_\mu(0,\eps)=-\frac{2}{(n-2)^2}\fint_{\Sph}tH_\eps\dvol .
\]
Under the probability measure proportional to $H_\eps\dvol$, $(1+t)/2$ has a beta distribution with parameters $(n+P-(n-1)\eps)/2$ and $(n+P-\eps)/2$. Its first moment gives the exact identity
\begin{equation}\label{eq:exact-mixed}
 D_\mu(0,\eps)=\frac{\eps\fint_{\Sph} H_\eps\dvol}{(n-2)(n+P-n\eps/2)} .
\end{equation}
Differentiating at $\eps=0$ gives the first identity in \eqref{eq:variation}.

To compute $D_{\mu\mu}(0,0)$, we need the first variation of $V$.
Let $\phi=\partial_\mu V|_{(0,0)}$. Then $\LS\phi=-H_0/4$, and the scale condition at $r=1$ gives $\phi'(0)=0$, where the prime denotes the $t$ derivative. The zonal equation is
\[
 \chi\phi''+n(\phi-t\phi')=H_0/4 .
\]
The solution is even by uniqueness at the equator. Differentiating
the equation gives $(\chi^{(n+2)/2}\phi'')'=\chi^{n/2}H_0'/4$.
Since $H_0$ is proportional to $\chi^{P/2}$, integration yields
\[
 \chi\phi''=\frac{P H_0}{4(n+P)} .
\]
Indeed, any nonzero integration constant would add a multiple of
$\chi^{-(n+2)/2}$ to $\phi''$, contradicting boundedness of $\phi$
at the poles. Thus $\phi'$ is bounded, even when $\phi''$ is
singular, and the boundary term $\chi^{n/2}H_0\phi'$ vanishes.

As $\T\phi=-y[(1+t)\phi'+{\frac{n-2}{2}}\phi]$, the derivative of $|\T V|^P$ is
$P H_0\bigl(\phi+2(1+t)\phi'/(n-2)\bigr)$ at the origin of parameter space. In the second derivative of \eqref{eq:V}, the reaction term quadratic in $\phi$ is even. The factor $\mu$ in the gradient term produces twice its first variation. The resulting identity is
\[
 \LS(\partial_{\mu\mu}V|_{(0,0)})=c_0 P(P-1)\phi^2-c_0 D_{\mu\mu}\log U_0
      -\frac P2 H_0\left(\phi+\frac{2(1+t)}{n-2}\phi'\right).
\]
Of the three gradient terms after multiplication by $t$, $tH_0\phi$ and $t^2H_0\phi'$ are odd and $tH_0\phi'$ is even. Hence
\[
 0=-\frac{(n-2)c_0}{2n}D_{\mu\mu}-\frac{P}{n-2}\fint_{\Sph} tH_0\phi'\dvol .
\]
Using $(\chi^{n/2}H_0)'=-(n+P)t\chi^{(n-2)/2} H_0$ and the boundedness of $\phi'$,
\[
 \fint_{\Sph} tH_0\phi'\dvol=\frac{1}{n+P}\fint_{\Sph} \chi H_0\phi''\dvol=\frac{P}{4(n+P)^2}\fint_{\Sph} H_0^2\dvol.
\]
This proves the second formula.
\end{proof}

Set $\lambda_*=-D_{\mu\eps}(0,0)/D_{\mu\mu}(0,0)>0$.
By \eqref{eq:vanish} and Proposition~\ref{prop:variations}, completing
the square in the Taylor expansion at $(0,0)$ gives
\begin{equation}\label{eq:normal}
 D(\mu,\eps)=\Gamma_n\left[\eps^2-\left(\mu/\lambda_*-\eps\right)^2\right]+
 O_n((|\mu|+|\eps|)^3),\qquad \Gamma_n=-\frac12 D_{\mu\mu}(0,0)\lambda_*^2 .
\end{equation}
In particular, $\Gamma_n>0$. We evaluate it explicitly in
Section~\ref{sec:third}. For $\eps=-h$ and $\eps=h$, the quadratic
part of \eqref{eq:normal} gives the dashed parabolas in
Figure~\ref{fig:fold}, with vertices $(-\lambda_*h,\Gamma_n h^2)$
and $(\lambda_*h,\Gamma_n h^2)$, respectively.

\begin{proposition}[Structure of the radial fold]\label{prop:fold}
Fix $\mu_0>0$ sufficiently small. For all sufficiently small $|\eps|$
depending on $\mu_0$, the function
$D(\cdot,\eps)$ is strictly concave on $[-\mu_0,\mu_0]$.
Its unique maximizer $\mu_*(\eps)$ is interior and depends smoothly
on $\eps$, with
\begin{equation}\label{eq:peak}
 \mu_*(\eps)=\lambda_*\eps+O_n(\eps^2),\qquad
 \F(-\eps)=D(\lambda_*\eps,\eps)+O_n(\eps^4)=\Gamma_n\eps^2+O_n(|\eps|^3).
\end{equation}
For $\eps\ne0$ and $\delta\ge0$, the equation $D(\mu,\eps)=\delta$
has two distinct roots in this interval if $\delta<\F(-\eps)$,
a double root if $\delta=\F(-\eps)$, and no roots if $\delta>\F(-\eps)$.
At $\delta=0$ one of the two roots is zero.
Every nonzero root has the sign of $\eps$ and satisfies
$|\mu|=O_n(|\eps|)$. For $\eps=0$ the only root with $\delta\ge0$
is $\mu=0$ at $\delta=0$.
\end{proposition}

\begin{proof}
By continuity, we may choose $\mu_0$ and the range of $\eps$ so that
$D_{\mu\mu}\le-\Gamma_n/\lambda_*^2<0$ throughout the rectangle.
The implicit function theorem applied to $D_\mu=0$ at $(0,0)$ gives
the maximizer and $\mu_*'(0)=\lambda_*$. Thus
$\mu_*(\eps)-\lambda_*\eps=O_n(\eps^2)$.
Taylor expansion at the maximizer gives the $O_n(\eps^4)$ error
in \eqref{eq:peak}, and \eqref{eq:normal} gives the last equality.

Since $D(0,\eps)=0$ and $D_\mu(0,0)=0$, strict concavity gives
$D(\mu,0)<0$ for $\mu\ne0$. Hence $D(\pm\mu_0,\eps)<0$ for small
$|\eps|$. When $\eps\ne0$, the maximizer has the sign of $\eps$
and $D$ is negative on the opposite open half-interval.
The root count follows from strict monotonicity on either side of
the maximum. Finally, whenever $D(\mu,\eps)\ge0$, we have
\[
 0\le D(\mu,\eps)\le D_\mu(0,\eps)\mu
       -\frac{\Gamma_n}{2\lambda_*^2}\mu^2 .
\]
Since $D_\mu(0,\eps)=O_n(|\eps|)$, this gives the asserted bound.
\end{proof}

For $\eps=P-q$, the nonzero roots in Proposition~\ref{prop:fold}
satisfy $\mu M<0$ precisely when $M(q-P)>0$.
Each such root gives a solution by \eqref{eq:recover}.
To distinguish solutions at fixed $p,q,M$, consider the function
\begin{equation}\label{eq:aux}
 \frac1\kappa\log\!\left(\frac{|\mu|[n(n-2)]^{(q-2)/2}}{|M|}\right)+\log w_{\mu,\eps}(0)
\end{equation}
on the half-interval $\mu M<0$. Its derivative with respect to
$|\mu|$ is $1/(\kappa|\mu|)+O(1)>0$ for small $|\mu|$.
At a root, \eqref{eq:aux} equals the logarithm of the central
value by \eqref{eq:recover}. Thus distinct admissible roots yield
distinct central values. This proves sufficiency in \eqref{eq:iff}
and the multiplicity assertion of Theorem~\ref{th:main} for
$0<\delta<\F(q-P)$.
\subsection{Normalization and matching of general solutions}\label{sec:heights}

We first show that suitably normalized positive solutions converge
to the critical bubble. In order to treat the full source strip in
Theorem~\ref{th:main}, we allow $p$ to approach any limit in
$[n/(n-2),P]$ when $M>0$ and $q\to P^+$.

\begin{lemma}[Convergence to the critical bubble]\label{lem:critical-compactness}
Consider a sequence of positive classical solutions $u$ of
\eqref{eq:main} with $M\in\{-1,1\}$, satisfying either
\begin{enumerate}
\item[(i)] $M=1$, $q\to P^+$ and $p\to p_*\in[n/(n-2),P]$
with $n/(n-2)<p\le P$;
\item[(ii)] $M=-1$, $p\to P^-$ and $q\to P$.
\end{enumerate}
Then $\|u\|_\infty\to0$ and $p\to P$. Choose points $x_0$ with
$u(x_0)/\|u\|_\infty\to1$ and define
\[
 \widetilde v(y)=\frac{u(x_0+\|u\|_\infty^{-(p-1)/2}y)}{\|u\|_\infty},
 \qquad \nu=M\|u\|_\infty^\kappa.
\]
The normalized profiles satisfy $0<\widetilde v\le1$,
$\widetilde v(0)\to1$, $\nu\to0$ and
\begin{equation}\label{eq:ren}
 -\Delta\widetilde v=\widetilde v^p+\nu|\nabla\widetilde v|^q.
\end{equation}
Moreover, uniformly along the sequence,
\begin{equation}\label{eq:smallgrad}
 |\nabla\widetilde v|\le C\widetilde v,\qquad
 |\nabla\widetilde v|^q\le C\widetilde v^p,
\end{equation}
and, after extraction, $\widetilde v\to U$ in $C^2_{\loc}(\Rn)$.
\end{lemma}

\begin{proof}
\emph{Step 1. Vanishing of the solution height.}
For absorption, Proposition~\ref{prop:bounds} gives uniform bounds
near $(P,P)$. For a source, Lemma~\ref{lem:global} is uniform on
$n/(n-2)\le p\le P$, $P\le q\le P+1$, since
$q-q_{\mathrm b}(p)\ge P-q_{\mathrm b}(P)>0$.

If $\|u\|_\infty$ does not tend to zero, pass to a subsequence with $\|u\|_\infty$ bounded
away from zero and translate a point where $u\ge\|u\|_\infty/2$ to the origin.
The bounds for the corresponding sign give local $C^2$ compactness
by interior $W^{2,r}$ and Schauder estimates. The limit is nonzero,
bounded and superharmonic, hence strictly positive. For a source
this contradicts Theorem~\ref{thm:L}(i) at $(p_*,P)$.
For absorption it contradicts Lemma~\ref{lem:limit} at $(P,P)$.
Thus $\|u\|_\infty\to0$. Since $\kappa$ is bounded away from zero in both
cases, $\nu\to0$. The normalization gives \eqref{eq:ren},
$0<\widetilde v\le1$ and $\widetilde v(0)\to1$.

\emph{Step 2. Uniform gradient estimates.}
We establish \eqref{eq:smallgrad} separately for the two signs of $M$.

For $M=1$ we have $\nu>0$. Define $\mathcal Z=|\nabla\widetilde v|^2+(P+1)\widetilde v^2$
and $\mathcal D=\Delta+q\nu|\nabla\widetilde v|^{q-2}\nabla\widetilde v\cdot\nabla$,
with the drift set to zero at critical points. Since $q>1$, local
Schauder estimates give $\widetilde v\in C^{3,\alpha}_{\loc}$ for some
$\alpha>0$. Bochner's formula applied to \eqref{eq:ren} yields
\begin{align*}
 \mathcal D\mathcal Z
 &\ge 2(P+1-p\widetilde v^{p-1})|\nabla\widetilde v|^2
      -2(P+1)\widetilde v^{p+1}\\
 &\ge 2\mathcal Z-4(P+1),
\end{align*}
since $p\le P$ and $0<\widetilde v\le1$. For each fixed solution,
$\mathcal Z$ and the drift are bounded by the estimates before dilation.
Apply the maximum principle to $\mathcal Z-\xi(1+|y|^2)^{1/2}$ and
let $\xi\downarrow0$ before varying the solution. This gives
$\sup\mathcal Z\le2(P+1)$ uniformly.

The drift $\nu|\nabla\widetilde v|^{q-2}\nabla\widetilde v$ and
potential $\widetilde v^{p-1}$ in \eqref{eq:ren} are now uniformly
bounded. Lemma~\ref{lem:unit} gives the first bound in
\eqref{eq:smallgrad}. The second follows from $q\ge p$ and $\widetilde v\le1$.

For the absorption case, Proposition~\ref{prop:bounds} gives
$0\le-\Delta\widetilde v/\widetilde v\le\widetilde v^{p-1}\le1$.
Lemma~\ref{lem:unit} again gives $|\nabla\widetilde v|\le C\widetilde v$.
Here $q$ can be smaller than $p$. To gain the extra power we use
superharmonicity and the first estimate in \eqref{eq:start},
\[
 {\widetilde v}(y)\le C(1+|x-y|)^{n-2} {\widetilde v}(x).
\]
Fix $x$ and take $R={\widetilde v}(x)^{-1/(4(n-2))}\ge1$. The last estimate gives
\[
 \sup_{B_{2R}(x)}{\widetilde v}\le C {\widetilde v}(x)^{3/4},\qquad
 R^2\sup_{B_{2R}(x)}\frac{-\Delta\widetilde v}{\widetilde v}
 \le C {\widetilde v}(x)^{3(p-1)/4-1/(2(n-2))}.
\]
The exponent on the right is positive near $(P,P)$.
Applying Lemma~\ref{lem:unit} to $\widetilde v(x+R\,\cdot)$ gives
\[
 |\nabla\widetilde v(x)|\le C R^{-1}\widetilde v(x)
 =C\widetilde v(x)^{1+1/(4(n-2))}.
\]
This proves \eqref{eq:smallgrad} even for $q<p$, since
$(1+1/(4(n-2)))q>p$ near $(P,P)$.

\emph{Step 3. Convergence to the critical bubble.}
By \eqref{eq:smallgrad} the right side of \eqref{eq:ren} is uniformly bounded. Interior $W^{2,r}$ estimates with $r>n$ and then Schauder estimates yield convergence along a subsequence in $C^2_{\loc}$ to $\widetilde v_*$, with
\[
 -\Delta \widetilde v_*=\widetilde v_*^{p_*},\qquad \widetilde v_*(0)=\sup \widetilde v_*=1 ,
\]
where $p_*=P$ for absorption. The limit is positive. The subcritical Liouville theorem \cite{GS} rules out $p_*<P$. Thus $p\to P$, and the classification in \cite[Corollary~8.2]{CGS}
gives $\widetilde v_*(y)=U(|y|)$.
\end{proof}

We now use Lemma~\ref{lem:critical-compactness} to match the
normalized solution with the radial profile constructed in
Proposition~\ref{prop:IFT}. Local convergence to the bubble
provides a nearby local maximum. We translate it to the origin
and dilate to match the central value of the radial profile for
the resulting coefficient. In Subsection~\ref{sec:rigidity} these
$n+1$ matching conditions will eliminate the first spherical harmonics.

\begin{proposition}\label{prop:match}
Suppose $p_j\to P^-$ and $q_j\to P$, and let $u_j$ be positive solutions of \eqref{eq:main} with $M_j\ne0$. After extraction, translations and dilations give functions $v_j$ and numbers $\mu_j\to0$ with $\mu_j M_j<0$ such that, omitting the index,
\begin{align}
 &v\to U_0\quad\text{in }C^2_{\loc}(\Rn),\qquad
 -\Delta v=n(n-2)\,v^p-\mu|\nabla v|^q\ge c v^p,\label{eq:matched}\\
 &0<v\le C,\qquad |\nabla v|\le Cv,\qquad |\nabla v|^q\le C v^p,\label{eq:globalV}\\
 &v(0)=w_{\mu,\eps}(0),\qquad \nabla v(0)=0.\label{eq:matching}
\end{align}
The constants are independent of the sequence index along this subsequence.
\end{proposition}

\begin{proof}
Pass to a subsequence on which $M_j$ has constant sign and
normalize by dilation to $M=1$ or $M=-1$. If $M=1$, then $q>P$ by
Theorem~\ref{thm:L}(i), and $p>n/(n-2)$ by Proposition~\ref{prop:super}.
Apply Lemma~\ref{lem:critical-compactness} and suppress the sequence
index. Set $v_0(z)=\widetilde v(\sqrt{n(n-2)}\,z)$ and
$\widetilde\mu=-\nu[n(n-2)]^{(2-q)/2}$. Then
\[
 v_0\to U_0\quad\text{in }C^2_{\loc},\qquad
 -\Delta v_0=n(n-2)\,v_0^p-\widetilde\mu|\nabla v_0|^q .
\]
The strict local maximum of $U_0$ at zero, with $\nabla^2 U_0(0)=-(n-2)I$,
gives local maxima of $v_0$ at points $z_0\to0$. For $\lambda$ near one the function
\[
 \lambda v_0(z_0)-w_{\widetilde\mu \lambda^{-\kappa},\eps}(0)
\]
converges in $C^1$ to $\lambda-1$ by Proposition~\ref{prop:IFT}. Choose its unique root near one and set
\[
 v(z)=\lambda v_0(z_0+\lambda^{(p-1)/2}z),\qquad \mu=\widetilde\mu \lambda^{-\kappa}.
\]
This gives \eqref{eq:matching}. The two changes of variables multiply $|\nabla\widetilde v|^q/\widetilde v^p$ by $[n(n-2)]^{q/2} \lambda^\kappa$, so \eqref{eq:smallgrad} gives \eqref{eq:globalV}. In particular
\[
 (n(n-2)-C|\mu|)v^p\le-\Delta v\le(n(n-2)+C|\mu|)v^p .
\]
As $\lambda\to1$ and $z_0\to0$, this proves \eqref{eq:matched}. Only a
local maximum of the rescaled profile is used to impose the gradient
condition. The original solution need not attain its supremum.
\end{proof}
\subsection{Comparison on the sphere}\label{sec:sphere}
Work along the subsequence of Proposition~\ref{prop:match} and
suppress the index. Unless indicated otherwise, constants depend
only on $n$ and the uniform bounds in that proposition. In particular
they are independent of the index and the cap radius. Write
\[
 w=w_{\mu,\eps},\quad D=D(\mu,\eps),\quad e=\delta-D.
\]
We will show that $e\le0$, with equality only for $v=w$. Local convergence
to the bubble leaves $v/U_0$ uncontrolled at infinity, so mass may
concentrate at one pole. After extending both equations across the pole,
we measure the difference by $|e|$ and the mass of the convexity remainder.
The matching conditions eliminate the first harmonics in the limit.
Projection onto the axial harmonic then determines the sign of $e$.
\paragraph{Extension across the pole.}

Use the coordinates of Subsection~\ref{sec:fold} and the operators $\A,\LS,\T$ of \eqref{eq:V} and its derivation. The poles are
$O=(0,1)$ and $N=(0,-1)$. Let $\rho=|\zeta-N|$, so
$1+t=\rho^2/2$ and $U_0=(\rho/2)^{n-2}$. The stereographic formulas give
$\dvol=(\rho^2/2)^n\dd z$ and $|\nabla_z H|=(\rho^2/2)|\grad H|$ for
functions pulled back from the sphere. On $\Sph\setminus\{N\}$ set
\[
 W=v/U_0,\qquad V=w/U_0,\qquad H=W-V .
\]
The matching conditions \eqref{eq:matching} give
\begin{equation}\label{eq:jet}
 H(O)=0,\qquad \grad H(O)=0 .
\end{equation}
We have $|\T H|\le(\rho^2/2)|\grad H|+{\frac{n-2}{2}}|y|\,|H|$. By the same calculation as in \eqref{eq:V}, away from $N$,
\begin{equation}\label{eq:spherical}
 \A W=c_0 U_0^{-\delta}W^p-\tfrac\mu4 U_0^{-\eps}|\T W|^q=:F,
 \qquad c U_0^{-\delta}W^p\le F\le C U_0^{-\delta}W^p .
\end{equation}
Indeed, \eqref{eq:globalV} gives
\begin{equation}\label{eq:Tbounds}
 |\T W|\le CW,\qquad
 U_0^{-\eps}|\T W|^q=U_0^{-P}|\nabla v|^q\le C U_0^{-\delta}W^p .
\end{equation}
The equation for $V$ has the same form with $(\delta,p)$ replaced by $(D,P-D)$. We have $1/2\le V\le2$ and $|\T V|\le C|U_0'|/U_0\le C\rho$ by \eqref{eq:quot}.

The Euclidean extension theorem of Br\'ezis and Lions
\cite[Theorem~1]{BL81} allows a nonnegative Dirac mass at an isolated
singularity. Here the cap estimate below excludes such a mass at $N$.
\begin{lemma}\label{lem:cap}
The equations \eqref{eq:spherical} and \eqref{eq:V} hold distributionally on the whole sphere with integrable right-hand sides. Uniformly for small $h>0$,
\begin{equation}\label{eq:cap}
 \int_{\rho<h} W\dvol\le C h^{(n+2)/2},\qquad
 \int_{\rho<h} U_0^{-\delta}W^p\dvol\le C h^{(n-2)/2} .
\end{equation}
\end{lemma}

\begin{proof}
Let $\bar v(r)$ be the average of $v$ over $\partial B_r(0)$. By \eqref{eq:matched} and Jensen's inequality,
$-(r^{n-1}\bar v')'\ge c r^{n-1}\bar v^p$.
The flux vanishes at zero, so $\bar v$ decreases and
$-\bar v'\ge (c/n)r\bar v^p$. Integrating gives
$\bar v(r)\le Cr^{-2/(p-1)}\le Cr^{-(n-2)/2}$ for $r\ge1$,
uniformly as $p\uparrow P$. Near $N$, $r\asymp\rho^{-1}$,
$U_0=(\rho/2)^{n-2}$ and the chordal polar area element is
comparable to $\rho^{n-1}\dd\rho$ times the angular area element.
Consequently,
\[
 \int_{\rho<h}W\dvol\le C\int_0^h\rho^{n/2}\dd\rho
 \le Ch^{(n+2)/2}.
\]
Choose $0\le\chi_h\le1$ equal to zero on $\rho<h$ and to one on $\rho>2h$, with derivatives of orders one and two bounded by $C/h$ and $C/h^2$. For a smooth $\phi$ on $\Sph$, testing \eqref{eq:spherical} off $N$ with $\chi_h\phi$ gives
\[
 \int\chi_h\phi F\dvol=\int W\chi_h\A\phi\dvol+
 O_\phi\left((h^{-1}+h^{-2})\int_{\rho<2h}W\dvol\right).
\]
The error is $O_\phi(h^{(n-2)/2})$. First take $\phi=1$. Since $F\ge0$,
Fatou's lemma gives $F\in L^1$. We may now use dominated convergence
for arbitrary $\phi$. Thus $\A W=F$ on the whole sphere, with no
distribution supported at $N$. Testing this identity with $1-\chi_h$ gives
\[
 c\int_{\rho<h} U_0^{-\delta}W^p\dvol
 \le \int (1-\chi_h)F\dvol
 \le C(1+h^{-2})\int_{\rho<2h} W\dvol\le Ch^{(n-2)/2} .
\]
The distributional assertion for $V$ was already established in
Subsection~\ref{sec:fold}.
\end{proof}
\paragraph{Estimates for the nonlinear remainder.}
All norms and integrals below refer to the round sphere unless otherwise indicated. We use $\|\,\cdot\,\|_r$ for the $L^r(\Sph)$ norm and integrate with respect to area measure, without division by $|\Sph|$. Let
\begin{align}
 B&=U_0^{-\delta}\bigl(W^p-V^p-pV^{p-1}H\bigr)\ge0,
 &m&=\int_{\Sph}B\dvol,\qquad \Err=|e|+m .\label{neg-eq:mass}
\end{align}
The quantity $\Err$ in \eqref{neg-eq:mass} tends to zero.
Indeed, $e\to0$ and $W,V\to1$ locally uniformly off $N$. On a cap
use $B\le U_0^{-\delta}(W^p+(p-1)V^p)$. Lemma~\ref{lem:cap} and the
uniform bound on $V$ make this integral uniformly small.

Subtract at fixed $p$ and then vary the exponent at $V$. Set
\[
 g=-V^P\log(U_0 V)\int_0^1 (U_0V)^{-D-\tau e}\dd\tau.
\]
We obtain the distributional identity
\begin{align}
 \LS H&=c_0 e g+c_0 B+\Res,\label{eq:difference}\\
 \Res&=c_0(p U_0^{-\delta}V^{p-1}-P)H-\tfrac\mu4 U_0^{-\eps}
       \bigl(|\T W|^q-|\T V|^q\bigr).\label{eq:res}
\end{align}
By \eqref{eq:quot}, $|D|+\|V-1\|_\infty\le C|\mu|$. Taking $(n-2)\max(\delta,|D|,|\eps|)<1/2$, the mean value theorem gives
\begin{equation}\label{eq:g}
 \|g+\log U_0\|_1+\|p U_0^{-\delta}V^{p-1}-P\|_n\le C(\delta+|\mu|).
\end{equation}
Indeed the pointwise errors are bounded by $C(\delta+|\mu|)\rho^{-1/2}(1+|\log\rho|^2)$, whose spatial factor belongs to $L^n$. This includes the possibility $D<0$.

To estimate the gradient term in \eqref{eq:res}, we use the Green
operator of $\A$.
Equip $W^{1,1}(\Sph)$ with the equivalent norm
\[
 \|K\|_{W^{1,1}}=\|K\|_{n/(n-1)}+\|\grad K\|_1 .
\]

\begin{lemma}\label{lem:green}
The inverse of $\A$ is compact from $L^1$ to $W^{1,1}(\Sph)$ and bounded from $L^1$ to $W^{1,r}$ for $1<r<n/(n-1)$. In particular $H\in W^{1,1}(\Sph)$, and
\begin{equation}\label{eq:Rest}
 \|\Res\|_1\le C(\delta+|\mu|)(\|H\|_{W^{1,1}}+m).
\end{equation}
\end{lemma}

\begin{proof}
The Green kernel of $\A$ is
$|\zeta-\xi|^{2-n}/((n-2)|\Sn|)$, whose gradient is uniformly
bounded in $L^r$ for $1\le r<n/(n-1)$. Minkowski's inequality gives
the asserted boundedness. Cutting off the diagonal at distance $h$
changes the operator by $O(h)$ in $L^1\to W^{1,1}$ norm (the kernel
and gradient have local $L^1$ norms $O(h^2)$ and $O(h)$).
Compactness follows by smooth approximation, and Lemma~\ref{lem:cap}
gives $H\in W^{1,1}(\Sph)$.

By \eqref{eq:g} and H\"older's inequality,
$\|(p U_0^{-\delta}V^{p-1}-P)H\|_1\le
C(\delta+|\mu|)\|H\|_{n/(n-1)}$.
Fix a compact range of $p,q$ in $(1,\infty)$ about $P$ with $(n-2)|\eps|<1/2$. Choose $K>2$ so that $p(2/K)^{p-1}\le1/2$ throughout this range.
On $\{W\le K\}$ both $\T W$ and $\T V$ are bounded. The mean value inequality and the stereographic bounds give
\[
 U_0^{-\eps}\big||\T W|^q-|\T V|^q\big|
 \le C\rho^{-(n-2)|\eps|}(\rho^2|\grad H|+\rho|H|)
 \le C(|\grad H|+|H|).
\]
On $\{W>K\}$ expand the convexity remainder to obtain
\[
 B=U_0^{-\delta}W^p\left[1-p(V/W)^{p-1}+(p-1)(V/W)^p\right]
 \ge \tfrac12 U_0^{-\delta}W^p .
\]
By \eqref{eq:Tbounds}, $U_0^{-\eps}|\T W|^q\le CB$ on this set. Also $U_0^{-\eps}|\T V|^q\le C\rho^{q-(n-2)|\eps|}\le C\le CB$ there, since $\delta>0$ and $U_0\le1$. Integrating over the two sets and retaining the factor $|\mu|/4$ in \eqref{eq:res} proves \eqref{eq:Rest}. The essential bound on $\{W>K\}$ is $|\nabla v|^q\le Cv^p$ in \eqref{eq:globalV}, avoiding any loss of $v^{q-p}$.
\end{proof}
\subsection{Necessity and rigidity at the fold}\label{sec:rigidity}

Bianchi and Egnell \cite{BE91} showed that the Sobolev deficit controls
the squared distance to the manifold of extremals in the energy norm.
Here the kernel of $\LS$ consists of the first spherical harmonics.
To eliminate them we must pass the matching conditions \eqref{eq:jet}
to the normalized limit. The Green operator gives compactness in
$W^{1,1}(\Sph)$, but evaluation of the gradient at $O$ requires a separate
local estimate.

\begin{proposition}\label{prop:H}
For the matched subsequence of Proposition~\ref{prop:match} and all sufficiently large indices,
\begin{equation}\label{eq:Hcontrol}
 \|H\|_{W^{1,1}}\le C\Err,\qquad \|\Res\|_1\le C(|\mu|+\delta)\Err .
\end{equation}
\end{proposition}
\begin{proof}
If $\Err=0$, then $m=0$ and strict convexity of $s\mapsto s^p$ on $[0,\infty)$ gives $H=0$ almost everywhere, hence everywhere off $N$ by continuity.

If $\Err>0$, failure of the first bound would yield a subsequence with $T_j=\|H\|_{W^{1,1}}>0$ and $\Err/T_j\to0$. Write $K_j=H/T_j$. By \eqref{eq:difference}, \eqref{eq:g} and \eqref{eq:Rest},
\[
 \|\LS K_j\|_1\to0,\qquad \A K_j=\LS K_j+c_0 P K_j .
\]
Since $\|K_j\|_{W^{1,1}}=1$, the right-hand side is bounded in $L^1$.
Applying $\A^{-1}$ and using Lemma~\ref{lem:green}, we obtain
$K_j\to K$ strongly in $W^{1,1}(\Sph)$ along a subsequence, with
$\|K\|_{W^{1,1}}=1$ and $\LS K=0$. Hence $K=b\cdot y+ct$.
The lemma also bounds $K_j$ in $W^{1,r}$ for every $1<r<n/(n-1)$.

To pass \eqref{eq:jet} to the limit we need local $C^1$ convergence at $O$.
On a fixed ball about $O$ disjoint from $N$, subtract the two
equations before Taylor expansion and divide by $T_j$.
The mean value theorem, $W,V\to1$ in $C^1$ there and boundedness of $g$
give
\[
 |\LS K_j|\le o(1)(|K_j|+|\grad K_j|)+C|e|/T_j .
\]
Here the gradient contribution has a factor $|\mu|$, and $|e|/T_j\to0$.
Interior $W^{2,r}$ estimates and Sobolev embedding, iterated on
smaller balls until $r>n$, give subsequential $C^1$ convergence to $K$.
Thus \eqref{eq:jet} implies $K(O)=0$ and $\grad K(O)=0$, which
forces $c=0$ and $b=0$, contradicting $\|K\|_{W^{1,1}}=1$.
The second estimate follows from \eqref{eq:Rest}.
\end{proof}

By Proposition~\ref{prop:H}, $\|\Res\|_1=o(\Err)$ whenever $\Err>0$.
Since $t=-1+\rho^2/2$, the projection of $B$ onto $t$ is $-m$
plus half its second moment about $N$. We estimate this moment next.

\begin{proposition}[Quantitative rigidity at the fold]\label{prop:compare}
Let $c_*=\frac{n-2}{2n}|\Sph|$. For the matched subsequence of Proposition~\ref{prop:match} and all sufficiently large indices,
\begin{align}
 \int_{\Sph}\rho^2 B\dvol&\le C\Err^{1+2/n},\label{eq:moment}\\
 |c_*e+m|&\le C\bigl(|\mu|+\delta+\Err^{2/n}\bigr)\Err .\label{eq:relative}
\end{align}
Consequently $\delta\le D(\mu,\eps)$, with equality only if
$v=w_{\mu,\eps}$ on $\Rn$. Moreover, along the same subsequence,
\begin{equation}\label{eq:fold-control}
 |\mu-\mu_*(\eps)|^2+\Err+\|H\|_{W^{1,1}}
 \le C\bigl(\F(-\eps)-\delta\bigr).
\end{equation}
\end{proposition}

\begin{proof}
\emph{Step 1. Estimate of the second moment.}
We use the Green kernel to improve the $L^{n/(n-1)}$ estimate.
Since $\A H=\LS H+c_0PH$, equations \eqref{eq:difference},
\eqref{eq:g} and \eqref{eq:Hcontrol} give $\|\A H\|_1\le C\Err$.
Set $r_1=(n+1)/(n-1)\in(1,2]$. The Green kernel of Lemma~\ref{lem:green}
is uniformly in $L^{r_1}$ in its first variable, since
$(n-2)r_1<n$. Minkowski's inequality yields
\[
 \|H\|_{r_1}\le C\|\A H\|_1\le C\Err.
\]

Since $P>r_1$, the exponents $p$ eventually lie in a compact subinterval of $(r_1,\infty)$. For $u,v\ge0$ we have uniformly
\[
 0\le u^p-v^p-pv^{p-1}(u-v)
 \le C(u+v)^{p-r_1}|u-v|^{r_1}.
\]
This standard Taylor bound follows by homogeneity and Taylor's
formula near the diagonal of $u+v=1$, together with boundedness away
from the diagonal; in particular, it also holds for $p<2$.

Now $W+V\le C\rho^{2-n}$ by \eqref{eq:globalV}, $U_0=(\rho/2)^{n-2}$ and $V\le2$. Since $\delta+p=P$, we obtain
\[
 \rho^{2n/(n-1)}B\le C|H|^{r_1},\qquad
 (n-2)(P-r_1)=\frac{2n}{n-1}.
\]
Factor $\rho^2 B=B^{1/n}(\rho^{2n/(n-1)}B)^{(n-1)/n}$ and apply H\"older's inequality to get
\[
 \int\rho^2 B\dvol
 \le m^{1/n}\left(\int\rho^{2n/(n-1)}B\dvol\right)^{(n-1)/n}
 \le Cm^{1/n}\|H\|_{r_1}^{r_1(n-1)/n}
 \le C\Err^{1+2/n}.
\]
The last step uses $r_1(n-1)/n=(n+1)/n$ and $m\le\Err$.
Thus \eqref{eq:moment} also holds when $m=0$.

\emph{Step 2. The bound $\delta\le D(\mu,\eps)$ and the equality case.}
Test \eqref{eq:difference} against $t$, using $\LS t=0$,
$t=-1+\rho^2/2$ and $\int t(-\log U_0)\dvol=-c_*$ from the
proof of Proposition~\ref{prop:variations}. Dividing by $c_0$ gives
\[
 c_*e+m
 = e\int t(g+\log U_0)\dvol
   +\tfrac12\int \rho^2B\dvol+c_0^{-1}\int t\Res\dvol .
\]
The three terms satisfy \eqref{eq:relative} by \eqref{eq:g},
\eqref{eq:moment} and \eqref{eq:Hcontrol}, respectively.

By \eqref{eq:cap} and convergence off $N$, $\Err\to0$ independently
of \eqref{eq:relative}. Set
$\alpha=C(|\mu|+\delta+\Err^{2/n})$ with the constant in
\eqref{eq:relative}. Eventually $\alpha<\min\{c_*,1\}$. If $e\ge0$,
then $c_*e+m\ge\min\{c_*,1\}\Err$, forcing $\Err=0$ and hence
$H=0$ by \eqref{eq:Hcontrol}. Thus $e=\delta-D\le0$ with the stated
rigidity at equality. Rearranging \eqref{eq:relative} gives
\[
 \frac{1-\alpha}{c_*+\alpha}\,m
 \le D(\mu,\eps)-\delta
 \le\frac{1+\alpha}{c_*-\alpha}\,m .
\]
This estimate also covers $m=0$.

\emph{Step 3. Distance to the fold.}
Taylor's formula at $\mu_*(\eps)$, together with
$D_{\mu\mu}(0,0)=-2\Gamma_n/\lambda_*^2$ and $\alpha\to0$, yields
\[
 \F(-\eps)-\delta
 =\left(\frac{\Gamma_n}{\lambda_*^2}+o(1)\right)|\mu-\mu_*(\eps)|^2
 +\left(\frac1{c_*}+o(1)\right)m .
\]
Both leading coefficients are positive. Since
$|e|=D(\mu,\eps)-\delta\le\F(-\eps)-\delta$, the definition of
$\Err$ and \eqref{eq:Hcontrol} give \eqref{eq:fold-control}.
\end{proof}

\begin{proof}[Completion of the proof of Theorem~\ref{th:main}]
Proposition~\ref{prop:fold} and the scaling \eqref{eq:recover} give sufficiency in \eqref{eq:iff}.
If necessity or rigidity failed in every neighborhood, we could
choose counterexamples with $(p,q)\to(P,P)$, $p<P$ and possibly
varying $M\ne0$. Along the subsequence of Proposition~\ref{prop:match},
Proposition~\ref{prop:compare} gives
\[
 0<\delta\le D(\mu,\eps)\le\F(-\eps)=\F(q-P)
\]
for all large indices. By Proposition~\ref{prop:fold}, $\mu\eps>0$.
Together with $\mu M<0$ and $\eps=P-q$, this gives $M(q-P)>0$.

At the boundary, the right-hand side of \eqref{eq:fold-control}
vanishes. Thus $\mu=\mu_*(\eps)$ and $H=0$, so $v=w_{\mu,\eps}$.
Formula \eqref{eq:recover} fixes both scale factors, leaving only
translation. This excludes both types of counterexample.

For $M>0$, a sequence with $q\to P^+$ and $1<p\le P$ staying outside
this fixed $p$-neighborhood would have a subsequence with
$p\to p_*\in[n/(n-2),P)$ by Proposition~\ref{prop:super}.
After reducing $M$ to $1$ by dilation, Lemma~\ref{lem:critical-compactness}
excludes this limit.
Since $\F(s)=O_n(s^2)$, shrinking $\eta_n$ also keeps the predicted
existence interval inside that neighborhood. At $p=P$ we use the
nonzero root given by Proposition~\ref{prop:fold}. This proves the full strip
assertion without a multiplicity claim at $p=P$.
\end{proof}

\section{Cubic asymmetry of the solvability boundary}\label{sec:third}

We now prove Theorem~\ref{th:cubic} and compute both coefficients
in \eqref{neg-eq:expansion}. By \eqref{eq:peak}, the value of $D$
along $\mu=\lambda_*\eps$ differs from $\F(-\eps)$ by $O_n(\eps^4)$.
It therefore suffices to compute the expansion along this line
through cubic order.
\subsection{The quadratic coefficient and projection identities}

For $z>0$, set
\[
 \Bs(z)=\int_{\R}(\sech\theta)^z\dd\theta
 =\B(1/2,z/2),\qquad \Phi(z)=-(\log\Bs)'(z),
\]
where $\B$ is the beta function. Write
\[
 S=n+P,\qquad R=n+2P,\qquad
 X_n=\frac{\Bs(S)^2}{\Bs(n)\Bs(R)},\qquad
 Y_n=\frac{\Bs(S)\Bs(n+3P)}{\Bs(R)^2}.
\]
In the notation of Proposition~\ref{prop:variations}, the substitution
$t=\tanh\theta$ in the spherical averages gives
\[
 \fint_{\Sph} H_0^j\dvol=\left(\frac{n-2}{2}\right)^{jP}
 \frac{\Bs(n+jP)}{\Bs(n)},\qquad j=1,2.
\]
Combining \eqref{eq:variation} and \eqref{eq:normal}, we obtain
\[
 \Gamma_n=-\frac{D_{\mu\eps}(0,0)^2}{2D_{\mu\mu}(0,0)}
 =\frac{(n-2)\left(\fint_{\Sph}H_0\dvol\right)^2}{4P^2\fint_{\Sph} H_0^2\dvol}
 =\frac{(n-2)X_n}{4P^2}>0.
\]
\paragraph{The logarithmic change of variables.}

To compute the cubic term, set $w=w_{\mu,\eps}$,
$\delta=D(\mu,\eps)$ and $p=P-\delta$ along the radial family.
Here $\delta$ may have either sign. From now on, $t=\log r$
denotes the logarithmic radius. Define
\[
 x=-1-\frac{2w_t}{(n-2)w},\qquad \theta=\operatorname{arctanh}x .
\]
For $w=U_0$, we have $\theta=t$ and $x=\tanh t=(r^2-1)/(r^2+1)$,
the negative of the last coordinate in Subsection~\ref{sec:fold}.
For every profile, the condition at $r=1$ in \eqref{neg-eq:branch}
gives $\theta(0)=0$.

\begin{lemma}\label{lem:coord}
For all sufficiently small parameters, $\theta$ is an increasing diffeomorphism of $\R$ onto $\R$, with derivative bounded above and below by positive constants. The inverse $t=t(\theta)$ and its parameter derivatives of each fixed order grow at most polynomially in $|\theta|$. The same holds after any fixed number of $\theta$ derivatives.
\end{lemma}

\begin{proof}
Let $g=-\Delta w$. The inequalities $(n-2)p-n>1$ and
$(n-1)q-(n-2)p>1$ hold with uniform margins. By \eqref{eq:mass},
\begin{align*}
 r^{(n-2)p}g&=n(n-2)(r^{n-2}w)^p
       -\mu r^{(n-2)p-(n-1)q}(-r^{n-1}w_r)^q\\
 &=n(n-2)\left(\frac{m_g}{n-2}\right)^p+O(r^{-1}).
\end{align*}
To retain the leading term after cancellation at infinity we use
$(n-2) w+rw_r=\int_r^\infty s g(s)\dd s$. The radial flux gives the expansion at zero. Together these yield
\begin{align}
 1-x&=\frac{2n(m_g/(n-2))^{p-1}}{(n-2)p-2}r^{n-(n-2)p}(1+O(r^{-1})),
 && r\to\infty,\label{neg-eq:tail}\\
 1+x&=\frac{2g(0)}{n(n-2)w(0)}r^2(1+O(r)),
 && r\downarrow0.\label{eq:origin}
\end{align}
The leading coefficients in \eqref{neg-eq:tail} and \eqref{eq:origin} are bounded away from zero uniformly for small parameters, since $m_g\to n-2$, $w(0)\to1$ and $g(0)=n(n-2)\,w(0)^p$.

At infinity the source norm controls parameter derivatives of
$r^{n-2}w-m_g/(n-2)$ and $-r^{n-1}w_r-m_g$ by $O(r^{-1})$ for
$r\ge1$. The identities
\[
 (r^{n-2}w)_t=(n-2)r^{n-2}w+r^{n-1}w_r,\qquad
 (-r^{n-1}w_r)_t=r^ng,
\]
together with the displayed formula for $r^{(n-2)p}g$, propagate
these bounds to mixed derivatives by induction. The strict margins in the exponents absorb the powers of $\log r$ produced by parameter differentiation. In the tail integral substitute $s=rz$ and extract the power $r^{2-(n-2)p}$ before differentiating. The resulting integrands are dominated by multiples of $z^{1-(n-2)p}(1+\log z)^j$ for $z\ge1$.

At zero, $w-w(0)=O(r^2)$ and the flux formula gives
$-w_r/r=g(0)/n+O(r)$, also after parameter differentiation.
The identities $(-w_r/r)_t=g+n w_r/r$ and $w_t=rw_r$
give the mixed bounds by induction, since $-w_r/r$ stays
bounded away from zero.

Consequently, $\theta-t$ and $\theta-((n-2)p-n)t/2$ tend to finite,
parameter-dependent limits as $t\to-\infty$ and $t\to+\infty$,
respectively, with exponentially small errors and the mixed derivative
bounds just proved. In particular, $\theta_t$ tends to $1$ and
$((n-2)p-n)/2$ at the respective ends. On a fixed intervening interval
$x$ is close to $\tanh t$ in $C^1$. Thus $|x|<1$ and
$0<c\le\theta_t\le C$ on the entire line, and
$|t|\le C(1+|\theta|)$. Implicit differentiation at fixed $\theta$
shows that the first parameter derivatives of the inverse grow at
most linearly. Repeated differentiation gives the polynomial bounds,
since the only denominators are powers of $\theta_t$.
\end{proof}

Primes now denote differentiation in $\theta$. In spherical averages
we use $x=\tanh\theta$ as the last coordinate. Reflection preserves
area, so the normalized density is $(\sech\theta)^n/\Bs(n)$.
Set
\[
 Q=t'-1,\quad b=\log\frac{4r^2w^{p-1}}{1-x^2},\quad
 W=\frac{\mu |w_r|^q}{n(n-2)\,w^p},\quad {\mathcal C}=b+\frac{2Q}{n}.
\]

From $-r^2\Delta w/w={\frac{n-2}{2}} x_t+{\left(\frac{n-2}{2}\right)}^2(1-x^2)$ we have $(1+Q)^{-1}=\frac n2 e^b(1-W)-{\frac{n-2}{2}}$. Here $1+Q=t^\prime>0$ and $1-W>0$ for small parameters. In particular
\begin{equation}\label{eq:C}
 {\mathcal C}=-\log(1-W)+\log(1+\frac{n-2}{n}Q)-\log(1+Q)+2Q/n .
\end{equation}
The last three terms start with $c_2Q^2$, where $c_2=2(n-1)/n^2$. Differentiating $b$ and using $W=\mu {\left(\frac{n-2}{2}\right)}^q(1+x)^q r^{-q}w^{q-p}/(n(n-2))$ gives
\begin{align}
 b'&=-2xQ+{\frac{n-2}{2}}\delta(1+x)(1+Q),\label{eq:bprime}\\
 W'&=W\bigl[-qx-qQ+{\frac{n-2}{2}}(\eps-\delta)(1+x)(1+Q)\bigr].\label{eq:Wprime}
\end{align}

\begin{lemma}[Projection identities]\label{lem:projection}
For $(\mu,\eps)$ sufficiently close to $(0,0)$, we have
\begin{align}
 {\frac{n-2}{2}}\delta\fint_{\Sph} (1+x)(1+Q)\dvol&=n\fint_{\Sph} x{\mathcal C}\dvol,\label{eq:first}\\
 (n+q)\fint_{\Sph} xW\dvol&=-q\fint_{\Sph} WQ\dvol+{\frac{n-2}{2}}(\eps-\delta)\fint_{\Sph} (1+x)(1+Q)W\dvol.\label{neg-eq:second}
\end{align}
Both identities may be differentiated under the integral sign
through order four in $(\mu,\eps)$.
\end{lemma}

\begin{proof}
Extend $W/\mu$ to $\mu=0$ by $|w_r|^q/(n(n-2)w^p)$.
By Lemma~\ref{lem:coord}, $Q$ tends to zero at $-\infty$ and to
$2/((n-2)p-n)-1$ at $+\infty$, with exponentially small errors.
The factors $r^q$ at zero and $r^{(n-2)p-(n-1)q}$ at infinity
give exponential decay of $W/\mu$. This decay absorbs the
polynomial factors from differentiating the inverse map.
Thus at fixed $\theta$ the parameter derivatives through order four
are uniformly bounded for $Q$ and are $O(e^{-c|\theta|})$ for
$W/\mu$, for some $c>0$. The bounds persist after one
$\theta$ derivative.

In particular, $Q\to0$ uniformly as $(\mu,\eps)\to(0,0)$.
By \eqref{eq:C} the bounds also justify differentiation of the
averages involving $\mathcal C$. Integration by parts gives
$\fint_{\Sph} F'\dvol=n\fint_{\Sph}xF\dvol$ for $F=b,W$.
Applying this to \eqref{eq:bprime} and using
$\mathcal C=b+2Q/n$ yields \eqref{eq:first}.
Applying it to \eqref{eq:Wprime} gives \eqref{neg-eq:second}.
\end{proof}
\subsection{The cubic coefficient and its positivity}
We first establish the inequalities that will determine the sign
of the cubic coefficient.

\begin{lemma}[Inequalities for the beta function]\label{lem:beta}
For every $n\ge3$,
\[
 X_n+Y_n<2,\qquad Y_n>1,\qquad \Phi(S)>\Phi(R).
\]
\end{lemma}

\begin{proof}
To compare the two beta ratios, define $K(z)=\Bs(z+P)/\Bs(z)$ for
$z>0$. Since $\Bs(z)=\B(1/2,z/2)$, the beta--gamma identity
and the classical integral representation of the digamma
function give
\[
 \Phi(z)=\int_0^\infty\frac{e^{-zt}}{1+e^{-t}}\dd t .
\]
It follows that $(\log K)'(z)=\int_0^\infty e^{-zt}g(t)\dd t$, where $g(t)=(1-e^{-Pt})/(1+e^{-t})$ increases strictly from zero to one. In particular $K'>0$. By convolution,
\[
 \frac{K''(z)}{K(z)}
 =\int_0^\infty e^{-zt}\int_0^t\bigl(g(u)g(t-u)-g(t)\bigr)\dd u\dd t<0 .
\]
The exponential weight justifies differentiation and the changes
of integration order. Since $X_n=K(n)/K(S)$, $Y_n=K(R)/K(S)$ and
$2S=n+R$, strict concavity gives $X_n+Y_n<2$, and monotonicity
gives $Y_n>1$. The integral formula for $\Phi$ and $S<R$ give the
last inequality.
\end{proof}

\begin{proof}[Proof of Theorem~\ref{th:cubic}]
By Proposition~\ref{prop:fold}, it suffices to expand the identities
of Lemma~\ref{lem:projection} along $\mu=\lambda_*\eps$.
The first identity determines $\delta=D(\lambda_*\eps,\eps)$,
and the second supplies the moments of $W$ needed to compute it.

\emph{Step 1. Two moments of the second-order correction $Q_2$.}
At $\eps=0$, we have
$|\partial_r U_0|/U_0=\frac{n-2}{2}\sech\theta$. Hence by \eqref{eq:variation}
the coefficient of $\eps$ in $W$ and its moments are
\[
 W_1=\frac{\lambda_*}{n(n-2)}\left(\frac{n-2}{2}\sech\theta\right)^P
   =\frac{(n-2)S\Bs(S)}{2nP^2\Bs(R)}(\sech\theta)^P,
 \qquad m_j=\fint_{\Sph}W_1^j\dvol .
\]
Uniformly in $\theta$ we have
\[
 \begin{aligned}
 Q&=\eps Q_1+\eps^2 Q_2+O(\eps^3),\\
 W&=\eps W_1+\eps^2 W_2+\eps^3 W_3+O(\eps^4 e^{-c|\theta|}).
 \end{aligned}
\]
The remainder bounds persist after one $\theta$ derivative.
Write $W_2=W_1\ell$. We integrate the expansion of
$W$ against $(\sech\theta)^n$ directly, so no uniform relative estimate after
division by $\eps W_1$ is required. In \eqref{eq:C} the linear term
in $Q$ cancels. The expansion of $Q$ through order two therefore
suffices to determine $\mathcal C$ through order three with a
uniform $O(\eps^4)$ remainder.

By smoothness and \eqref{eq:vanish}, $\delta=O(\eps^2)$. The first variation of \eqref{eq:C} and \eqref{eq:bprime} gives
\[
 Q_1'-nxQ_1=\frac n2 W_1',\qquad Q_1=\gamma W_1,\qquad \gamma=\frac{nP}{2S}.
\]
The uniform bounds in the proof of Lemma~\ref{lem:projection}
exclude the homogeneous mode $\cosh^n\theta$.
At order two, \eqref{neg-eq:second} gives
\[
 J_1:=\fint_{\Sph} xW_2\dvol=\frac{(n-2)m_1/2-P\gamma m_2}{S}.
\]
The formula for $W_1$ gives
$m_2/m_1=(n-2)/(4P\gamma)$. Since the remaining second-order
terms in $\mathcal C$ are even, \eqref{eq:first} and \eqref{eq:peak}
give the following identities.
\begin{equation}\label{eq:stationary}
 {\frac{n-2}{2}} m_1=2P\gamma m_2,\qquad S J_1=\frac{n-2}{4}m_1,\qquad n J_1={\frac{n-2}{2}}\Gamma_n .
\end{equation}

To compute the cubic term, we need two further moments of $Q_2$.
Equating the coefficients of $\eps^2$ in \eqref{eq:Wprime} and using $W_2=W_1\ell$, $W_1'=-Px W_1$ and $Q_1=\gamma W_1$, we obtain ${\ell}'={\frac{n-2}{2}}+\frac n2x-P\gamma W_1$. Write ${\ell}=E+J$ as a sum of even and odd parts, respectively. Then
\[
 E={\ell}(0)+\frac n2\log\cosh\theta,\qquad J={\frac{n-2}{2}}\theta-P\gamma I,\qquad
 I(\theta)=\int_0^\theta W_1(u)\dd u .
\]
For $j=1,2$, set
\begin{equation}\label{eq:mom}
 E_j=\fint_{\Sph} W_1^j E\dvol=m_j\bigl({\ell}(0)+\frac n2\Phi(n+jP)\bigr),\qquad
 J_j=\fint_{\Sph} x W_1^j J\dvol=\frac{(n-2)m_j/2-P\gamma m_{j+1}}{n+jP}.
\end{equation}
The last identity follows by differentiating $(\sech\theta)^n W_1^j$ in the integral, and for $j=1$ this recovers the moment in \eqref{eq:stationary}.

By \eqref{eq:C},
\[
 \mathcal C=\eps W_1+\eps^2\mathcal C_2+O(\eps^3),\qquad
 \mathcal C_2=W_2+(\tfrac12+c_2\gamma^2)W_1^2.
\]
The coefficient $Q_2$ satisfies
\[
 Q_2'-nxQ_2=\frac n2\bigl(\mathcal C_2'-{\frac{n-2}{2}}\Gamma_n(1+x)\bigr).
\]
For any smooth $\psi$ with $\psi,\psi'$ of at most polynomial growth, integration by parts gives
\begin{equation}\label{eq:adj}
 \fint_{\Sph} \psi'Q_2\dvol=\frac n2\fint_{\Sph} \bigl[(\psi'-nx\psi)\mathcal C_2+{\frac{n-2}{2}}\Gamma_n\psi(1+x)\bigr]\dvol .
\end{equation}
This computes the two required moments without solving for $Q_2$. Taking $\psi=-W_1/P$ yields
\begin{equation}\label{eq:Mo}
 I_o:=\fint_{\Sph} x W_1 Q_2\dvol=\frac{n}{2P}\bigl(S J_2-{\frac{n-2}{2}}\Gamma_n m_1\bigr).
\end{equation}
For $\psi=I$ use
\[
 \fint_{\Sph} xI W_1^j\dvol=\frac{m_{j+1}}{n+jP}\quad(j=0,1,2),\qquad
 S\fint_{\Sph} xI W_1 E\dvol=E_2+\frac{nm_2}{2S} .
\]
These follow by the same integration by parts using $I'=W_1$ and $E'=\frac n2x$. Only the even part of $\mathcal C_2$ contributes in \eqref{eq:adj}, and we obtain
\begin{equation}\label{eq:Me}
 I_e:=\fint_{\Sph} W_1 Q_2\dvol
 =\gamma E_2-\frac{n^3}{4S^2}m_2+
 \frac{nP}{R}\left(\frac12+c_2\gamma^2\right)m_3
 +\frac{(n-2)\Gamma_n}{4}m_1 .
\end{equation}

\emph{Step 2. Cubic projection and elimination of $\ell(0)$.}
At third order the left side of \eqref{neg-eq:second} contributes
$S\fint_{\Sph} xW_3\dvol-J_1$. On the right we use
\begin{align*}
 \fint_{\Sph}(W_1 Q_2+W_2Q_1)\dvol&=I_e+\gamma E_2,\\
 \fint_{\Sph}(1+x)(W_2+W_1 Q_1)\dvol&=E_1+J_1+\gamma m_2.
\end{align*}
Since $q=P-\eps$, this gives
\begin{equation}\label{eq:U3}
 S \fint_{\Sph} xW_3\dvol=\frac n2 J_1-{\frac{n-2}{2}}\Gamma_n m_1+\frac n2\gamma m_2+{\frac{n-2}{2}} E_1-P I_e-P\gamma E_2.
\end{equation}
At order three in $\fint_{\Sph} x{\mathcal C}\dvol$, the terms $W^2/2$ and
$c_2Q^2$ contribute $J_2$ and $2c_2\gamma I_o$, respectively.
The leading cubic powers of $W,Q$ are even and vanish after
multiplication by $x$ and integration. On the left of
\eqref{eq:first}, the factor multiplying ${\frac{n-2}{2}}\delta$ has linear
coefficient $\gamma m_1$.

Write $\Lambda_n$ for the coefficient of $\eps^3$ in $D$ along
this line. By \eqref{eq:peak} it is also the coefficient of $\eps^3$
in $\F(-\eps)$, so the coefficient of $s^3$ in $\F(s)$ is
$-\Lambda_n$. Comparing coefficients and using $nJ_1={\frac{n-2}{2}}\Gamma_n$ gives
\begin{equation}\label{neg-eq:ratio}
 \frac{\Lambda_n}{\Gamma_n}
 =\frac{\fint_{\Sph} xW_3\dvol+J_2+2c_2\gamma I_o}{J_1}-\gamma m_1 .
\end{equation}

After substituting \eqref{eq:Me} into \eqref{eq:U3}, the only
terms involving $\ell(0)$ occur in the combination
$\tfrac{n-2}{2}E_1-2P\gamma E_2$. The coefficient of $\ell(0)$
vanishes by \eqref{eq:stationary}. Using \eqref{eq:mom} and the
definitions of $c_2$ and $\gamma$, we obtain
\[
 {\frac{n-2}{2}} E_1-2P\gamma E_2=\frac{n(n-2)}4m_1\bigl(\Phi(S)-\Phi(R)\bigr),\qquad
 \frac{nc_2\gamma}{P}=\frac{n-1}{S}.
\]

\emph{Step 3. Explicit formula and positivity in every dimension.}
Substituting \eqref{eq:Mo}, \eqref{eq:Me} and \eqref{eq:U3} into
\eqref{neg-eq:ratio} and collecting the terms in $J_2$, we obtain
\begin{align*}
 \frac{\Lambda_n}{\Gamma_n}
 &=n\bigl(\Phi(S)-\Phi(R)\bigr)+\frac{n}{2S}-n m_1\\
 &\quad+\frac{4}{(n-2)m_1}
 \left[\left(\frac{n\gamma}{2}+\frac{Pn^3}{4S^2}\right)m_2
 -\frac{nP^2}{R}\left(\tfrac12+c_2\gamma^2\right)m_3+nS J_2\right].
\end{align*}
Now $m_1=\frac{(n-2)S X_n}{2nP^2}$ and $m_3/m_2=\frac{(n-2)Y_n}{4P\gamma}$. Using \eqref{eq:stationary} and $(n+1)S^2+(n-1)P^2=n(SR-2)$, we find
\[
 \frac{\Lambda_n}{\Gamma_n}
 =n\bigl(\Phi(S)-\Phi(R)\bigr)+\frac nP+\frac{n-2}{2P^2}
 \left[\frac{2S^2}{R}-S X_n-\left(S-\frac2R\right)Y_n\right].
\]
Collecting the terms involving $1-X_n$ and $Y_n-1$, we obtain
\begin{align}\label{eq:lambda}
 \frac{\Lambda_n}{\Gamma_n}
 &=\frac{4n(n-2)}{(n+2)^2}+n\bigl(\Phi(S)-\Phi(R)\bigr) \notag\\
 &\quad+\frac{n-2}{2P^2}\left[S(1-X_n)-\left(S-\frac2R\right)(Y_n-1)\right]
 >\frac{4n(n-2)}{(n+2)^2}.
\end{align}
Indeed, Lemma~\ref{lem:beta} gives $\Phi(S)>\Phi(R)$ and
\[
 S(1-X_n)-(S-2/R)(Y_n-1)=S(2-X_n-Y_n)+2(Y_n-1)/R>0.
\]
This proves the strict inequality in \eqref{eq:lambda}.
Since $\Gamma_n>0$, it follows that $\Lambda_n>0$.
The smoothness of the radial family and \eqref{eq:peak} give the
fourth-order remainder in \eqref{neg-eq:expansion}.
\end{proof}

For small $h>0$, the expansion gives
$\F(\pm h)-\Gamma_n h^2=\mp\Lambda_n h^3+O_n(h^4)$,
which yields \eqref{eq:quadratic-sides}.
\subsection{Separation on the quadratic curve}\label{sec:foldcomparison}
The displacement of each root from the maximizer determines the
leading term in \eqref{eq:height}. The change in the normalized
central value contributes only to the error.

\begin{proof}[Proof of Corollary~\ref{cor:split}]
Write $\mu_*=\mu_*(\eps)$ and let $\mu_1<\mu_*<\mu_2$ be the two
roots of $D(\mu,\eps)=\Gamma_n\eps^2$. For $i=1,2$, define $u_i$ by
\eqref{eq:recover} with $\mu=\mu_i$ and $x_0=0$. Since $M<0$,
the monotonicity of \eqref{eq:aux} gives $u_1(0)<u_2(0)$.
By Theorem~\ref{th:cubic}, the gap below the maximum is $\Lambda_n\eps^3+O_n(\eps^4)$. By Proposition~\ref{prop:fold}, both roots are $O_n(\eps)$. Since $D_{\mu\mu}(0,0)=-2\Gamma_n/\lambda_*^2$, smoothness gives $D_{\mu\mu}=-2\Gamma_n/\lambda_*^2+O_n(\eps)$ uniformly between the roots. Taylor's theorem at the maximum gives
\[
 \mu_i=\mu_*+(-1)^i\lambda_*\sqrt{\Lambda_n/\Gamma_n}\,\eps^{3/2}(1+O_n(\eps)),\qquad i=1,2.
\]
Since $\mu_*=\lambda_*\eps+O_n(\eps^2)$, we have
\[
 \frac{\mu_i}{\mu_*}=1+(-1)^i\sqrt{\Lambda_n/\Gamma_n}\,\eps^{1/2}
       +O_n(\eps^{3/2}).
\]
Expanding the difference of the two logarithms to second order,
the quadratic terms cancel and give
\[
 \log(\mu_2/\mu_1)=2\sqrt{\Lambda_n/\Gamma_n}\,\eps^{1/2}+O_n(\eps^{3/2}).
\]
By Proposition~\ref{prop:IFT},
$\log w_{\mu_2,\eps}(0)-\log w_{\mu_1,\eps}(0)=O_n(\eps^{3/2})$.
Subtracting \eqref{eq:aux} at $\mu_1$ from its value at $\mu_2$
cancels the factor involving $|M|$. Since $\kappa=\kappa(P,P)+O_n(\eps)$,
we obtain \eqref{eq:height}.
\end{proof}
\paragraph{Comparison with the Serrin--Zou criterion.}
For $q=P-\eps$ with $\eps>0$, the equality curve in
\eqref{eq:SZ} through $(P,P)$ satisfies
\[
 P-p=\frac{n-1}{4P^2}\eps^2+O_n(\eps^3),\qquad
 \frac{n-1}{4P^2}>\frac{(n-2)X_n}{4P^2}=\Gamma_n .
\]
Indeed, the left side of \eqref{eq:SZ} minus the right side is
$(n-1)(\eps-\delta)^2-2(n-2)\delta q\kappa(p,q)$. Its $\delta$-derivative
at $(\eps,\delta)=(0,0)$ is $-4P^2$, and its restriction to
$\delta=0$ is $(n-1)\eps^2$. The implicit function theorem gives the
expansion. Strict Cauchy--Schwarz applied to $\sech^{n/2}\theta$
and $\sech^{(n+2P)/2}\theta$ gives $X_n<1$.

Fix $0<c<(n-1)/(4P^2)$ and set $\delta=c\eps^2$. For small $\eps>0$,
$n/(n-2)<p<P$, $q_{\mathrm b}(p)<q<p$ and \eqref{eq:SZ} fails.
In this range left open by the radial test, Theorems~\ref{th:main}
and~\ref{th:cubic} exclude all positive solutions for $M<0$ if
$c>\Gamma_n$ and give at least two fast-decaying radial solutions if
$c\le\Gamma_n$. The endpoint uses $\Lambda_n>0$.

\section{Radial branches and the sharp Liouville threshold}\label{sec:branch}

The fold describes the regime in which $p$ and $q$ are both close
to $P$. To prove Corollary~\ref{cor:sharp} we need existence for
each fixed $q$ on the appropriate side of $P$. For $q>P$ we construct
a locally unique branch at unit central value
and compute its first-order coefficient. Both conclusions are needed
in Theorems~\ref{thm:gap} and~\ref{thm:multi}. For absorption,
Subsection~\ref{sec:below} uses the known existence result of Serrin
and Zou below the scaling curve and the local branch above it.

At $\delta=\nu=0$, the bubble $U$ solves \eqref{eq:normalized}.
Prescribing $v(0)=1$ removes the dilation mode $Z$ in \eqref{eq:bubble}
since $Z(0)=\frac{n-2}{2}$. Varying $\nu$ supplies the missing range
direction when $K_q\ne0$, and the sign of $K_q$ determines the
branch direction. We allow both signs of $\delta$ and $\nu$ locally.
The set $\M_{p,q}$ in Theorem~\ref{thm:gap} contains only positive coefficients.

The central value matters in comparing small coefficients. For
$1<p<P$, BGV \cite[Theorems~5.3 and~5.4]{BGV} explicitly impose
$u(0)=1$ in Theorem~5.3. They do not repeat this condition in
Theorem~5.4. In light of their discussion following (5.1), we
interpret the small-coefficient assertion for $q>p$ in their
Theorem~5.4 as applying to $u(0)=1$. Indeed, in part~(iii) of the proof, writing
$u(r)=A v(A^{(p-1)/2}r)$ with $v(0)=1$ gives
\[
 Mr|u'(r)|^{q-1}=\nu A^{(p-1)/2}r
 |v'(A^{(p-1)/2}r)|^{q-1},
 \qquad \nu=MA^\kappa .
\]
If $\kappa>0$ and $A$ is free, small $M$ alone gives no upper bound
on $\nu$. Returning to fixed $q>P$, we will construct coefficients
$\nu_\delta\to0$ as $p\uparrow P$. Thus the smallness threshold for
normalized radial nonexistence cannot be uniform in this limit.
\subsection{Construction of local radial branches}\label{sec:localbranch}
The construction applies to $q\ge q_{\mathrm b}(P)$, $q\ne P$.
We first obtain the branch for $q>P$ and return to
$q_{\mathrm b}(P)\le q<P$ in Subsection~\ref{sec:below}.
Write $v=U+h$. For $h$ sufficiently small in $X$
and $(\nu,\delta)$ near $(0,0)$ consider the map
\begin{equation}\label{eq:map}
 (h,\nu,\delta)\longmapsto
 \left(h-\N \big[(U+h)^{P-\delta}-U^P+\nu|(U+h)'|^q\big],\,h(0)\right).
\end{equation}
Choose the neighborhood so that $U/2\le U+h\le3U/2$.
For $q\ge q_{\mathrm b}(P)$ and small $|\delta|$ we have
\[
 (n-2)(P-\delta)>n+1/4,\qquad (n-1)q\ge n+1-2/n>n+1/4 .
\]
Thus the source in \eqref{eq:map} is $C^1$ into $Y_{1/4}$.
Indeed, the reaction term has two bounded derivatives in $(h,\delta)$,
since the decay absorbs $\log^2(1+r)$. For the gradient term,
apply the $C^1$ function $s\mapsto|s|^q$ to the bounded function
$(1+r)^{n-1}(U+h)'$ and restore the factor $(1+r)^{-(n-1)q}$.
Lemma~\ref{lem:newton} then shows that \eqref{eq:map} is $C^1$ with values
in $X\times\R$.
\begin{lemma}[The two projections and invertibility]\label{lem:inverse}
For $q\ge q_{\mathrm b}(P)$, $q\ne P$, the derivative of
\eqref{eq:map} in $(h,\nu)$ at zero is an isomorphism.
For $G$ and $K_q$ as in \eqref{eq:GK}, we have
\[
 \int_{\Rn} ZU^P\log U\dx=G>0.
\]
For all $q>2/(n-1)$, we have
\begin{equation}\label{eq:projectionq}
 K_q=\frac{\sphere[n(n-2)]^{n/2}(n-2)^2}{4}
 \left(\frac{n-2}{n}\right)^{q/2}
 \B\left(\frac{n+q}{2},\frac{(n-1)q-2}{2}\right)
 \frac{q-P}{n-2+nq}.
\end{equation}
In particular, $K_q$ has the sign of $q-P$.
\end{lemma}
\begin{proof}
The first projection follows by rescaling \eqref{eq:projection0}. For the second, set
$t=r^2/(n(n-2)+r^2)$. Then
\[
 K_q=\frac{\sphere[n(n-2)]^{n/2}(n-2)}{4}
 \left(\frac{n-2}{n}\right)^{q/2}
 \int_0^1 t^{(n+q)/2-1}(1-t)^{((n-1)q-2)/2-1}(1-2t)\dd t .
\]
The identity $\B(a+1,b)=a\,\B(a,b)/(a+b)$
gives \eqref{eq:projectionq}.

By Lemma~\ref{lem:newton}, the derivative
\[
 (h,\nu)\longmapsto
 \left(h-\N(PU^{P-1}h+\nu |U'|^q),\,h(0)\right)
\]
is a compact perturbation of the identity on $X\times\R$.
For a kernel element, testing $(-\Delta-PU^{P-1})h=\nu|U'|^q$
against $Z$ gives $\nu K_q=0$. The boundary term on $\partial B_R$
is $O(R^{2-n})$ since $h,Z\in X$, even when $Z\notin L^2$.
Thus $\nu=0$. Radial uniqueness at $h(0)=h'(0)=0$ gives $h=0$,
and the Fredholm alternative concludes the proof.
\end{proof}

\begin{lemma}[Local radial branch]\label{lem:localbranch}
Fix $n\ge3$ and $q>P$. For all sufficiently small $|\delta|$ there
exists a $C^1$ curve $\delta\mapsto(v_\delta,\nu_\delta)$ in
$X\times\R$ through $(U,0)$, locally unique among solutions of the
normalized radial problem in a fixed neighborhood of $(U,0)$.
For sufficiently small $\delta>0$, $\nu_\delta>0$, the profile
$v_\delta$ is positive, strictly decreasing for $r>0$, satisfies
\eqref{eq:branch} and has fast decay. Moreover,
\[
 \norm{v_\delta-U}_X=O(\delta),\qquad
 \nu_\delta=\frac{G}{K_q}\delta+O(\delta^2).
\]
For every $M>0$ this yields, by dilation, a positive fast-decaying
radial solution of \eqref{eq:main}. The allowed interval of $\delta$
depends only on $n,q$.
\end{lemma}

\begin{proof}
By Lemma~\ref{lem:newton}, zeros of \eqref{eq:map} correspond to
normalized solutions with $v-U\in X$ near zero, since $\N U^P=U$.
The implicit function theorem and Lemma~\ref{lem:inverse} give
a locally unique $C^1$ branch through $(U,0)$ with
$\norm{v_\delta-U}_X+|\nu_\delta|=O(|\delta|)$.
Project the equation for $v_\delta-U$ on $Z$ as in the preceding
proof. The linearized term drops out and
\[
 0=-\delta G+\nu_\delta K_q+O(\delta^2).
\]
Indeed, the reaction remainder is $O(\delta^2)$ in $Y_{1/4}$, while
\[
 |\nu_\delta|\,
 \norm{|v_\delta'|^q-|U'|^q}_{Y_{1/4}}
 \le C|\nu_\delta|\norm{v_\delta-U}_X=O(\delta^2).
\]
This suffices even for $1<q<2$, since pairing with $Z$ is bounded
on $Y_{1/4}$. It proves \eqref{eq:expansion}.

For small $\delta>0$, $K_q>0$ gives $\nu_\delta>0$.
By construction $v_\delta(0)=1$ and $v_\delta\ge U/2$.
Its source is positive, so Lemma~\ref{lem:newton} and the radial
flux formula give strict decrease and fast decay.
Since $q>P>p>1$, we have $\kappa>0$. Given $M>0$, take
\begin{equation}\label{eq:rescale}
 A=(\nu_\delta/M)^{1/\kappa},\qquad
 u(x)=A v_\delta(A^{(p-1)/2}x).
\end{equation}
By \eqref{eq:change}, $u$ solves \eqref{eq:main}. Dilation multiplies the
fast decay constant by $A^{1-(n-2)(p-1)/2}>0$, so $\delta_0(n,q)$ is independent of $M$.
\end{proof}
Local existence already gives the positive-coefficient case of
the converse in Corollary~\ref{cor:sharp}. To show that $\nu_\delta$
is the least admissible coefficient, we must also control radial
solutions outside the uniqueness neighborhood in $X$, without
assuming fast decay. We take up this question in
Section~\ref{sec:energy}.

\begin{remark}[Relation between the two radial constructions]\label{rem:branches}
Fix $M>0$ and $q>P$ sufficiently close to $P$, and set $\eps=P-q$.
Of the two roots of $D(\mu,\eps)=\delta$ in Proposition~\ref{prop:fold},
the one of smaller modulus tends to zero as $\delta\downarrow0$.
The other tends to the nonzero root at $\delta=0$.
For $w=w_{\mu,\eps}$, \eqref{eq:recover} and \eqref{eq:change}
give the profile and coefficient in \eqref{eq:normalized},
\[
 v(r)=\frac{w\big(w(0)^{-(p-1)/2}r/\sqrt{n(n-2)}\big)}{w(0)},\qquad
 \nu=MA^\kappa=|\mu|[n(n-2)]^{(q-2)/2} w(0)^\kappa .
\]
Along the root of smaller modulus $w(0)\to1$ and $\nu\to0$. Proposition~\ref{prop:IFT}
and continuity of the bubble under dilation give $v\to U$ in $X$.
Lemma~\ref{lem:localbranch} now identifies $(v,\nu)=(v_\delta,\nu_\delta)$.
For the other root, $\nu$ stays bounded away from zero at fixed $q$.
It therefore differs from $\nu_{2,\delta}$ for small $\delta>0$,
since \eqref{eq:ratio} gives $\nu_{2,\delta}\to0$.

Along the branch corresponding to $\nu_\delta$, we have $\mu<0$
and $\delta/\mu\to D_\mu(0,\eps)$. Dividing $\nu=\nu_\delta$ by $\delta$ and using \eqref{eq:expansion} gives
\[
 \frac{G}{K_q}=-\frac{[n(n-2)]^{(q-2)/2}}{D_\mu(0,\eps)},\qquad
 \lim_{q\downarrow P}(q-P)\frac{G}{K_q}
 =\frac{[n(n-2)]^{(P-2)/2}}{D_{\mu\eps}(0,0)} .
\]
Indeed, by \eqref{eq:exact-mixed} and \eqref{eq:variation}, $D_\mu(0,\eps)=-(q-P)D_{\mu\eps}(0,0)+O_n((q-P)^2)$ with $D_{\mu\eps}(0,0)>0$. Thus the mixed derivative at the fold determines the singularity
of the fixed-$q$ slope. In every dimension $K_q$ vanishes linearly
as $q\downarrow P$, so this construction gives no uniform range of
$\delta$ in that limit.
\end{remark}
\subsection{Radial solutions for \texorpdfstring{$q<P$}{q < P}}\label{sec:below}

For the radial shooting problem with gradient absorption on
$q=q_{\mathrm b}(p)$, see Fila and Quittner \cite{FQ93}. Voirol
\cite[pp.~53--55]{Voirol96} discusses when a regular radial solution
has a finite first zero.
To complete the converse in Corollary~\ref{cor:sharp}, it remains to treat
$M<0$ and $0<q<P$. At $p=P$ the radial result of \cite{SZ}
applies to $M=-1$. At $q=q_{\mathrm b}(P)$, where scaling
preserves $M$, existence for every $M<0$ follows from
\cite[Theorem~4.11]{BGVrad}. For the open interval in Corollary~\ref{cor:sharp}, however,
we need $p<P$. In both cases below, the interval of admissible $p$
depends only on $n,q$.

Suppose first that $0<q<q_{\mathrm b}(P)$. For $p<P$ sufficiently
close to $P$ we have $q<q_{\mathrm b}(p)$.
Serrin and Zou \cite[pp.~107--108, (2.4) and Theorem~1]{SZ}
give positive radial ground states for $M=-1$, including
$0<q\le1$ (see also \cite{CW} for $q>1$).
Since $\kappa<0$, the dilation of Subsection~\ref{sec:previous}
with amplitude $|M|^{-1/\kappa}$ gives the prescribed $M<0$.

If $q_{\mathrm b}(P)\le q<P$, Lemma~\ref{lem:inverse} still applies,
now with $K_q<0$.
The implicit function and projection arguments in the proof of
Lemma~\ref{lem:localbranch} therefore give a positive unit-height
profile with $\nu=(G/K_q)\delta+O(\delta^2)<0$ for small $\delta>0$.
Since $q\ge q_{\mathrm b}(P)>q_{\mathrm b}(p)$, we have $\kappa>0$
even at $q=q_{\mathrm b}(P)$. Taking $A=(\nu/M)^{1/\kappa}$ in
\eqref{eq:change} restores the prescribed $M<0$.
\subsection{Proofs of Corollaries \ref{cor:sharp} and \ref{cor:rectangle}}\label{sec:uniform}
For $M(q-P)>0$ and $q$ sufficiently close to $P$, the largest possible
width $\eta_-$ in Corollary~\ref{cor:sharp} is $\F(q-P)$.
Indeed, Theorem~\ref{th:main} gives positive radial solutions throughout
$0<P-p<\F(q-P)$. Since $\F(q-P)<\eta_n$, every wider interval contains
an exponent just beyond the fold for which no positive solution exists.
Thus the width can be independent of $|M|$ but must shrink as $q\to P$.

\begin{proof}[Proof of Corollary~\ref{cor:sharp}]
If $M(q-P)\le0$, then either $M>0$ and $q\le P$, or $M<0$
and $q\ge P$. In the first case Theorem~\ref{thm:L}(i) applies.
In the second, $q\ge P\ge p$, so part~(ii) applies.
Thus only the zero solution exists for every $1<p\le P$.
	
	Conversely, suppose that $M(q-P)>0$.
	By \eqref{eq:rescale} for $M>0$ and
	Subsection~\ref{sec:below} for $M<0$,
	there exists $\eta_-=\eta_-(n,q)>0$, independent of $|M|$,
	such that \eqref{eq:main} admits a positive radial solution
	for every $P-\eta_-<p<P$.
	This proves the claimed equivalence for both
	$1<p<P$ and $1<p\le P$.
\end{proof}

\begin{proof}[Proof of Corollary~\ref{cor:rectangle}]
By Theorem~\ref{thm:L}(i), \eqref{eq:main} admits no positive
solution for $(p,q)\in(1,P]\times(0,P]$.
For each $q>P$, Corollary~\ref{cor:sharp} gives a positive radial
solution for every $p$ sufficiently close to $P$ from below.
Thus the rectangle cannot be enlarged in the $q$-direction.

For the $p$-direction we use BGV \cite[Theorem~5.5]{BGV}.
Fix $q_{\mathrm b}(P)<q\le P$. By continuity, $q>q_{\mathrm b}(p)$
for all $P<p<P+\eta_+$ with $\eta_+=\eta_+(n,q)>0$ sufficiently small.
The cited result gives a positive radial solution for some positive
coefficient, and since $\kappa(p,q)>0$, dilation yields one for
each prescribed $M>0$.

Taking $q=P$ shows that the rectangle cannot be enlarged
in the $p$-direction either. This proves maximality.
\end{proof}

\section{Sharp gap and quantitative radial multiplicity}\label{sec:energy}\label{sec:count}

For the rest of the paper we fix $q>P$. Lemma~\ref{lem:localbranch}
gives a fast-decaying solution at $\nu_\delta$. To prove the sharp gap
and count solutions at a prescribed $M>0$, we vary $\nu$ in the
initial value problem for \eqref{eq:normalized}. The estimates must
hold up to the first zero, if any, and remain uniform as the number
of turns increases.

For the slightly supercritical Brezis--Nirenberg problem on a ball,
del Pino, Dolbeault and Musso constructed radial solutions with
bubbles at separated scales \cite{DDM03} and studied the associated
phase portrait \cite{DDM04}. Here $p<P$, and we count fast-decaying
entire solutions for each fixed $M>0$.
\subsection{Radial trajectories and energy estimates}
Fix $p_0\in(n/(n-2),P)$ sufficiently close to $P$ and let $p_0\le p\le P$.
We use the parameters
\begin{equation}\label{eq:efparams}
\begin{gathered}
 \beta=\frac{2}{p-1},\qquad b=\beta(n-2-\beta),\qquad
 \eta=2\beta-(n-2)=\frac{(n-2)\delta}{p-1},\\
 \omega=q(\beta+1)-\beta-2=q+\beta(q-p).
\end{gathered}
\end{equation}
At $p=P$, write $\beta_0=(n-2)/2$ and
$\omega_0=q(\beta_0+1)-\beta_0-2$ for the corresponding values.
Choose $p_0$ so that $\beta_0\le\beta\le3(n-2)/4$. Thus $b\ge b_*>0$
and $\omega>q$. The small parameter for estimates at fixed $q$
will be $\sigma=\delta+\nu$. Throughout this section, $c,C>0$ denote
constants that may change from line to line and depend only on
$n,q$ and the fixed auxiliary choices made in terms of $n,q$.

Use the Emden--Fowler variables (cf.~\cite[Section~5.1]{BGV})
\[
 t=\log r,\qquad x(t)=r^\beta v(r),\qquad z(t)=-r^{\beta+1}v'(r).
\]
A dot denotes differentiation with respect to the logarithmic radius $t$. On the interval of positivity,
the equations for $x,z$ are
\begin{equation}\label{eq:ef}
 \dot x=\beta x-z,\qquad
 \dot z=-(n-2-\beta)z+x^p+\nu e^{-\omega t}z^q .
\end{equation}

\begin{lemma}[Bounds before the first zero]\label{lem:flux}
There is a $\bar\nu\in(0,1]$ such that for $0\le\nu\le\bar\nu$
the radial initial data $v(0)=1$, $v'(0)=0$ determine a unique
classical solution up to its first zero, or on $[0,\infty)$ if
there is no zero. We have
\begin{equation}\label{eq:vdecay}
 0<v(r)\le\left(1+\frac{p-1}{2n}r^2\right)^{-1/(p-1)}
 \qquad\text{throughout the interval of positivity}.
\end{equation}
For $0<r\le1$ we have $0<-v'(r)\le2r/n$.
The functions $x,z,\dot x$ and $\ddot x$ are uniformly bounded
on the entire interval of positivity, with bounds independent of
$p\in[p_0,P]$ and $\nu\in[0,\bar\nu]$.
Every finite first zero is transverse. As $\sigma\to0$ the
solutions converge to $U$ in $C^1$ on each fixed compact radial interval.
\end{lemma}
\begin{proof}
To allow continuation just beyond a zero, use $v_+=\max(v,0)$ and write
\begin{equation}\label{eq:flux}
 v(r)=1+\int_0^r v'(s)\dd s,\qquad
 -v'(r)=r^{1-n}\int_0^r s^{n-1}
 \big(v_+(s)^p+\nu |v'(s)|^q\big)\dd s .
\end{equation}
Treat $v$ and $v'$ in \eqref{eq:flux} as independent unknowns.
For small $r_0$, the integral map preserves the set of continuous
pairs on $[0,r_0]$ with $|v-1|\le1/2$ and $|v'|\le1$ and has
Lipschitz constant $O(r_0)$ in the supremum norm.
This gives local existence, uniqueness and continuous dependence.
Since $-v'/r,-v''\to1/n$, the solution is $C^2$ at the center.
Standard continuation and continuous dependence for $r>0$ give
convergence to $U$ on compact intervals as $\sigma\to0$.

By \eqref{eq:flux}, $-v'\ge rv^p/n>0$ while $v>0$, and integration
gives \eqref{eq:vdecay}. For $r\le1$, a first contact with $-v'=1$
would give $1\le2r/n<1$. Thus $-v'\le2r/n$ and $v\ge1-r^2/n$,
which also ensures continuation to radius one.

By \eqref{eq:vdecay}, $x^p\le C$. Take $K>2/n$ so large that
$\frac{(n-2)K}{4}>C+1$, then choose $\bar\nu K^q<1/2$. At a first contact
with $z=K$ for $t\ge0$, \eqref{eq:ef} gives $\dot z<-1/2$,
since $(n-2)-\beta\ge \frac{n-2}{4}$. This proves the uniform bound for $z$.
For $t\le0$ we have $z\le Ce^{(\beta+2)t}$ and
$|\dot x|\le Ce^{\beta t}$. Now \eqref{eq:ef} and
\begin{equation}\label{eq:efsecond}
 \ddot x=\eta\dot x+bx-x^p-\nu e^{-\omega t}z^q
\end{equation}
give the remaining bounds. A finite endpoint of the positive
interval must therefore be a zero. There $\dot x=-z<0$ by
\eqref{eq:flux}.
\end{proof}

To compare trajectories with the critical bubble, define
\[
 E(S)=\tfrac12\dot x(S)^2-\tfrac b2 x(S)^2+
             \frac{x(S)^{p+1}}{p+1},\qquad
 F(t)=e^{-\omega t}z(t)^q\dot x(t).
\]
At $(p,\nu)=(P,0)$, write $x_0(t)=e^{\beta_0 t}U(e^t)$,
$z_0=\beta_0 x_0-\dot x_0$ and $F_0=e^{-\omega_0 t}z_0^q\dot x_0$. Set
\[
 I_0=\int_{\R}\dot x_0^2\dd t,\qquad J_0=\int_{\R}F_0\dd t .
\]

\begin{lemma}[Energy identity and critical integrals]\label{lem:energy}
Under the assumptions of Lemma~\ref{lem:flux}, for every finite
time $S$ up to and including the first zero, if any, we have
\begin{equation}\label{eq:energy}
 E(S)=\eta I(S)-\nu J(S),\qquad
 I(S)=\int_{-\infty}^{S}\dot x^2\dd t,\qquad
 J(S)=\int_{-\infty}^{S}F(t)\dd t .
\end{equation}
The density satisfies
\begin{equation}\label{eq:integrable}
 |F(t)|\le C
 \begin{cases}
 e^{(n+q)t},&t\le0,\\
 e^{-qt},&t\ge0 .
 \end{cases}
 \qquad \int_{-\infty}^S|F(t)|\dd t\le C .
\end{equation}
In particular, $E(S)\ge-C\nu$. The critical trajectory satisfies
\begin{equation}\label{eq:critical-arc}
\begin{gathered}
 x_0(t)=\left(\frac{\sqrt{n(n-2)}}{2\cosh\left(t-\frac12\log[n(n-2)]\right)}\right)^{\beta_0},\\
 \dot x_0^2=V(x_0),\qquad V(y)=\beta_0^2y^2-\frac{2y^{P+1}}{P+1}.
\end{gathered}
\end{equation}
The integrals $I_0,J_0$ are finite and positive, and as $\delta\downarrow0$,
\begin{equation}\label{eq:A0}
 \frac{(n-2)I_0}{(P-1)J_0}=\frac{G}{K_q},\qquad
 \frac{\nu_\delta}{\eta}\longrightarrow\frac{I_0}{J_0}.
\end{equation}
\end{lemma}

\begin{proof}
For $t\le0$, the estimates in the proof of Lemma~\ref{lem:flux}
give $z\le Ce^{(\beta+2)t}$ and $|\dot x|\le Ce^{\beta t}$.
Since $q(\beta+2)+\beta-\omega=n+q+\eta\ge n+q$,
this gives the first bound in \eqref{eq:integrable}.
For $t\ge0$, use the uniform bounds on $z,\dot x$ and $\omega>q$.
Multiplying \eqref{eq:efsecond} by $\dot x$ and integrating from
$-\infty$ to $S$ gives \eqref{eq:energy}, since $E(-\infty)=0$.
The lower bound follows from $\eta\ge0$ and \eqref{eq:integrable}.

At $(p,\nu)=(P,0)$ the energy vanishes identically.
The explicit formula for $U$ then gives \eqref{eq:critical-arc}.
This is the homoclinic orbit of the autonomous equation in Fowler
coordinates, as described in \cite[Section~2]{KMPS99}.
The change of variables
$F(t)\dd t=r^{2\beta+1}|v'|^q(\beta v+r v')\dr$
and the identity $2\beta+1=n-1$ at $p=P$ give
\[
 J_0=\int_0^\infty r^{n-1}|U'|^q Z\dr=K_q/\sphere>0
\]
by \eqref{eq:projectionq}. Multiplying $\ddot x_0=\beta_0^2x_0-x_0^P$
by $x_0$, integrating, and using \eqref{eq:critical-arc} to
eliminate the integral of $x_0^2$, we find
\[
 I_0=\frac{P-1}{2(P+1)}\int_{\R}x_0^{P+1}\dd t
     =\frac{1}{n\sphere}\int_{\Rn}U^{P+1}\dx .
\]
The first identity in \eqref{eq:A0} follows from \eqref{eq:GK}.
Combining it with \eqref{eq:expansion} and \eqref{eq:efparams}
gives the limit.
\end{proof}

We use \eqref{eq:energy} at an infinite endpoint only after
checking convergence of the integrals.
\subsection{Uniform estimates for successive excursions}
While $v>0$, the profile $v$ is strictly decreasing. We count
the local maxima of $x(t)=r^{2/(p-1)}v(r)$. A \emph{turn} is a
positive local minimum of $x$ between successive maxima.
The energy identity in Lemma~\ref{lem:energy} lets us compare
each passage through a maximum with the critical trajectory $x_0$.
Let
\[
 m_*=\beta_0^{2/(P-1)},\qquad H_*=\left(\frac{(P+1)\beta_0^2}{2}\right)^{1/(P-1)} .
\]
Here $m_*$ is the positive equilibrium of the critical equation
and $H_*$ is the maximum of $x_0$. Fix $m_*<g<H_*$. Choose
$\gamma$ with $\max\{\frac{3(n-2)}{4},n/p_0\}<\gamma<n-2$. Fix $h\in(0,\min\{1,m_*\})$
so small that
\begin{equation}\label{eq:hchoice}
 h^{p_0-1}+(n-2)^q h^{q-1}<\tfrac12\min\{b_*,\beta_0(n-2-\gamma)\}.
\end{equation}
We may decrease $h$ once more to fix the first crossing. In fact,
choose $r_*\in(0,1)$ so that $\beta_0(1-r_*^2/n)>2r_*^2/n$. The center
bounds of Lemma~\ref{lem:flux} show that $\dot x>0$ for $r\le r_*$
and $x\ge r_*^{3(n-2)/4}(1-1/n)$ for $r_*\le r\le1$. Taking $h$ below
this lower bound ensures that $x$ crosses $h$ upwards and that all
downward crossings occur at positive times.

\begin{lemma}[One excursion]\label{lem:excursion}
For $\sigma$ sufficiently small, every upward crossing of $h$ is
followed by exactly one maximum before a transverse downward crossing
of $h$. The ensuing descent has exactly one of three outcomes.
\begin{enumerate}
\item[(i)] It reaches zero at a finite time, with $E>0$.
\item[(ii)] It turns at a finite positive minimum, with $E<0$,
and rises to $h$ again in finite time.
\item[(iii)] It stays positive and strictly decreasing forever,
with $x,\dot x,E\to0$.
\end{enumerate}
Every finite minimum on such a descent satisfies
$x^2\le4C\nu/b_*$.
\end{lemma}
\begin{proof}
On the bounded range of $x$, the identity $b-\beta_0^2=-(\beta-\beta_0)^2$
and the boundedness of $y^{p+1}|\log y|$ near $y=0$ give
\[
 \dot x^2=V(x)+2E+O(\delta)\ge V(x)-C\sigma .
\]
Since $V>0$ on $[h,g]$, we have $|\dot x|\ge c>0$ there.
For $x\ge g$, the choice $g>m_*$ gives $x^{p-1}-b\ge c>0$
when $\delta$ is small. By \eqref{eq:efsecond},
$\ddot x\le\eta|\dot x|-cg\le-cg/2$.
The trajectory therefore crosses $g$, reaches a unique maximum,
returns to $g$ and continues down to $h$, all in finite time.

At any stationary point with $t\ge0$ and $0<x\le h$, we have
$z=\beta x$, so \eqref{eq:hchoice} gives
\begin{equation}\label{eq:turn}
 \ddot x\ge b_*x/2,\qquad -C\nu\le E\le-b_*x^2/4 .
\end{equation}
Such a point is a strict minimum. A monotone trajectory staying
in this strip forever has a limit and $\dot x\to0$, since
$\int|\dot x|\dd t<\infty$ on the tail and $\ddot x$ is bounded.
A positive limit $l$ would give $\ddot x\to bl-l^p>0$. Hence the
only possible limit is zero. This also proves that an ascent from
a minimum reaches $h$ in finite time. At a finite zero,
$E=\dot x^2/2>0$ by Lemma~\ref{lem:flux}.
\end{proof}

Set $T_0=-\infty$. Let $D_j$ be the time of the $j$th downward crossing of
$h$ and $T_j$ the time of the first subsequent zero or positive minimum, with
$T_j=\infty$ in case (iii). We call the passage from $T_{j-1}$
to $T_j$ the $j$th excursion. It is defined exactly when the first
$j-1$ descents have all ended in case (ii). Write
$\mathcal I_j=I(T_j)-I(T_{j-1})$ with $I(T_0)=0$.

\begin{proposition}[Uniform estimates for the shooting problem]\label{prop:excursion}
For every excursion that is defined, we have, uniformly in $j$,
\begin{equation}\label{eq:oneA}
 |\mathcal I_j-I_0|\le C_h\sigma(1+|\log\sigma|),\qquad
 J(T_j)=J_0+o(1)\qquad(\sigma\downarrow0).
\end{equation}
Consequently, after decreasing $\bar\nu$ if necessary, there exists $\delta_0>0$ such
that, for $0<\delta<\delta_0$ and $0\le\nu\le\bar\nu$,
\begin{equation}\label{eq:coarse}
 \frac{I_0}{2}\le\mathcal I_j\le2I_0,\qquad
 \frac{J_0}{2}\le J(T_j)\le2J_0
\end{equation}
whenever the first $j-1$ descents have ended at positive minima.
\end{proposition}
\begin{proof}
The time spent near a small minimum may be arbitrarily long.
We estimate the integral of $\dot x^2$ using $x$ as the variable
on either side of each maximum.

\emph{Step 1. Estimate of $\mathcal I_j$.}
Let $H_j$ be the maximum of $x$ on the $j$th excursion, with
$x(T_0)=0$ and $x(T_j)=0$ at any infinite endpoint.
By \eqref{eq:turn}, $x(T_{j-1}),x(T_j)\le C\sqrt\nu$.
The two monotone parts and the speed bound on $[h,g]$ give
\[
 2c(g-h)\le\mathcal I_j
 \le2H_j\sup|\dot x|\le C.
\]
The upper bound, first applied to finite subintervals, justifies
the integral at $T_j=\infty$ as well as \eqref{eq:energy} there.
Since $-C\nu\le E(T_{j-1})\le0$, subtracting \eqref{eq:energy}
at $T_{j-1}$ from the identity at any subsequent time in the same
excursion yields
\begin{equation}\label{eq:singleE}
 \sup_{T_{j-1}\le t\le T_j}|E(t)|\le 2C\nu+C\eta,\qquad
 |\dot x^2-V(x)|\le C\sigma .
\end{equation}
In particular the error at the start of this argument is independent
of the number of earlier excursions.

Since $H_j\ge g$ and $V'$ is bounded above by a negative constant
on $[g,\infty)$, \eqref{eq:singleE} gives $|H_j-H_*|\le C\sigma$.
Write $W_+(y),W_-(y)$ for the speeds $|\dot x|$ at height $y$
on the ascent and descent, respectively. Then
\[
 \mathcal I_j=\int_{x(T_{j-1})}^{H_j}W_+(y)\dd y+
             \int_{x(T_j)}^{H_j}W_-(y)\dd y,\qquad
 I_0=2\int_0^{H_*}\sqrt{V(y)}\dd y .
\]
These changes of variable hold first on the open monotone arcs
and then by passage to the endpoints. On the common part of each
interval with $(0,H_*)$, the difference of the squares in
\eqref{eq:singleE} gives
\[
 |W_\pm(y)-\sqrt{V(y)}|
 \le C\min\left\{\sqrt\sigma,\frac{\sigma}{\sqrt{V(y)}}\right\}.
\]
For $y\le h$ we have $\sqrt{V(y)}\ge c_h y$. Splitting at $\sqrt\sigma$
bounds the integral of the error by $C_h\sigma(1+|\log\sigma|)$.
On $[h,H_*]$, $V^{-1/2}$ is integrable because $V$ has a simple zero
at $H_*$. The omitted integral at either low endpoint is
$O(\nu)$ since $x(T_{j-1}),x(T_j)\le C\sqrt\nu$ and
$\sqrt{V(y)}\le Cy$. Between $H_j$ and $H_*$ the relevant speed
is $O(\sqrt\sigma)$ on an interval of length $O(\sigma)$.
Together these estimates prove the first part of \eqref{eq:oneA}.

\emph{Step 2. Estimate of $J(T_j)$.}
By Lemma~\ref{lem:flux}, $x\to x_0$ in $C^1$ on compact time
intervals as $\sigma\to0$. In particular $D_1$ tends to the
downward crossing time of $h$ by $x_0$. The crossing is transverse,
and $x_0$ stays positive with strictly negative derivative from
that time to any fixed later time. Thus $T_1\to\infty$.
For any sufficiently large fixed $S$, eventually $T_j\ge T_1>S$
for every defined $T_j$. By \eqref{eq:integrable},
\[
 |J(T_j)-J_0|
 \le\int_{-S}^S |F-F_0|\dd t+C e^{-qS}+C e^{-(n+q)S}.
\]
Choose $S$ large and then $\sigma$ small. This proves the uniform
limit without a sign assumption on $F$. In particular $J(T_j)$
approaches a single copy of $J_0$, however many excursions preceded
$T_j$.

Choose $0<\delta_0<P-p_0$ and decrease $\bar\nu$ so that
the errors in \eqref{eq:oneA} are less than $I_0/2$ and $J_0/2$
throughout the rectangle. This gives \eqref{eq:coarse}.
\end{proof}
\subsection{Separation of radial branches}
The two estimates in Proposition~\ref{prop:excursion} serve different
purposes. The asymptotics in \eqref{eq:oneA} identify the limiting
coefficient ratios. The bounds in \eqref{eq:coarse} remain valid
for a growing number of turns and yield the count in \eqref{eq:count}.
We work in the rectangle of that proposition, shrinking $\delta_0$
when necessary and keeping $\bar\nu$ fixed.
\begin{lemma}[The final descent]\label{lem:tail}
Every positive entire radial solution of \eqref{eq:normalized}
in this rectangle has a finite number $k\ge1$ of excursions,
with $T_k=\infty$, and has fast decay. If $\delta_i\downarrow0$,
$\nu_i\to0$ and the corresponding entire trajectories have just one
excursion, then $\norm{v_i-U}_X\to0$ and
$(v_i,\nu_i)=(v_{\delta_i},\nu_{\delta_i})$ for all sufficiently large $i$.
\end{lemma}
\begin{proof}
At a finite positive minimum, \eqref{eq:energy} and
\eqref{eq:coarse} give
\[
 0>E(T_j)\ge j\eta I_0/2-2\nu J_0 .
\]
Since $\eta>0$, there are only finitely many positive minima.
Global positivity and Lemma~\ref{lem:excursion} then give a final
descent to zero at infinity.

Since $v(\infty)=0$ by \eqref{eq:vdecay} and $-r^{n-1}v'(r)$ is increasing,
$v(r)=\int_r^\infty(-v'(s))\dd s\ge-rv'(r)/(n-2)$.
Thus $\chi(t)=-rv'/v$ satisfies $0<\chi\le n-2$. On the final
descent, $\dot x=x(\beta-\chi)<0$, so $\chi>\beta$. Moreover,
\[
 \dot\chi=-\chi(n-2-\chi)+x^{p-1}+\nu e^{-\omega t}\chi^q x^{q-1}.
\]
For $t\ge D_k>0$ we have $x\le h$, so \eqref{eq:hchoice} gives
$\dot\chi\le-\frac{n-2}{4}(n-2-\gamma)$ if $\beta<\chi\le\gamma$.
Entering this interval would force $\chi$ to reach $\beta$ in finite
time, a contradiction. Hence $\chi>\gamma$; for $R\ge e^{D_k}$,
\begin{equation}\label{eq:faster}
 v(r)\le R^\gamma r^{-\gamma},\qquad
 |v'(r)|\le (n-2) R^\gamma r^{-\gamma-1}\qquad(r\ge R).
\end{equation}
As $\gamma p_0>n$ and $(\gamma+1)q>n$, the source belongs to
$Y_\alpha$ for a fixed $0<\alpha\le1$. Lemma~\ref{lem:newton}
gives fast decay with positive leading coefficient.

For a single excursion, local convergence to the critical orbit
and transversality bound $D_1$ uniformly, so \eqref{eq:faster}
holds with a common $R$. The sources are therefore bounded in
$Y_\alpha$, and compactness of the Newton operator together with
local convergence gives $v_i\to U$ in $X$. Lemma~\ref{lem:localbranch}
identifies the branch.
\end{proof}

For a positive entire trajectory, the energy tends to zero on the final descent.
As $\sigma\to0$, each excursion contributes $I_0+o(1)$ to $I$ in
\eqref{eq:energy}, while the cumulative integral $J$ at the end of
each excursion is $J_0+o(1)$.
This gives a relative estimate even for a growing number of excursions.
\begin{proposition}[Separation from the first branch]\label{lem:second}
Suppose $\delta_i\downarrow0$ and
$\nu_i\in\M_{P-\delta_i,q}$ with $\nu_i\to0$.
Let $k_i$ be the number of excursions of the corresponding entire
trajectory $x_i$. Then
\begin{equation}\label{eq:meanA}
 \frac{\nu_i}{k_i \nu_{\delta_i}}\longrightarrow1 .
\end{equation}
If $\nu_i\ne\nu_{\delta_i}$ for every $i$, then $k_i\ge2$ for
all sufficiently large $i$.
\end{proposition}
\begin{proof}
By Lemma~\ref{lem:tail}, $E_i(T_{k_i})=0$. With subscripts $i$
on the integrals and on $\eta$, \eqref{eq:energy} gives
\[
 \frac{\nu_i}{k_i \nu_{\delta_i}}
 =\frac{\eta_i I_0}{\nu_{\delta_i}J_0}\,
  \frac{I_i(T_{k_i})}{k_i I_0}\,
  \frac{J_0}{J_i(T_{k_i})}.
\]
By the uniform estimate \eqref{eq:oneA}, averaging the errors over
the $k_i$ excursions gives
\[
 \left|\frac{I_i(T_{k_i})}{k_i I_0}-1\right|
 \le C_h\sigma_i(1+|\log\sigma_i|),\qquad \sigma_i=\delta_i+\nu_i .
\]
The other factors tend to one by \eqref{eq:A0} and \eqref{eq:oneA},
proving \eqref{eq:meanA} even if $k_i$ is unbounded.
If the coefficients differ from $\nu_{\delta_i}$, a subsequence
with just one excursion would contradict Lemma~\ref{lem:tail}.
\end{proof}

\begin{remark}[A second critical profile]\label{rem:second-profile}
Suppose $\nu_i\ne\nu_{\delta_i}$ in Proposition~\ref{lem:second}.
Let $s_i$ be the second upward crossing time of $h$ by $x_i$ and
let $\tau_h$ be the upward crossing time of $h$ by $x_0$. Then
\[
 s_i\to\infty,\qquad
 x_i(s_i+\cdot)\longrightarrow x_0(\tau_h+\cdot)
 \quad\text{in }C^1_{\loc}(\R).
\]
Indeed, $s_i>T_{1,i}\to\infty$ by Step~2 of the proof of
Proposition~\ref{prop:excursion}, where $T_{1,i}$ is the first
positive minimum time. By \eqref{eq:singleE},
$\dot x_i(s_i)\to\sqrt{V(h)}>0$. Lemma~\ref{lem:flux} gives
local $C^1$ compactness after translation, and
$\nu_i e^{-\omega_i(s_i+t)}z_i(s_i+t)^q\to0$ uniformly on compact
$t$-intervals. By \eqref{eq:efsecond}, every limit solves
$\ddot y=\beta_0^2y-y^P$ with initial data $(h,\sqrt{V(h)})$.
Uniqueness and \eqref{eq:critical-arc} identify the limit.

The unit-height profiles $v_i$ converge to $U$ in
$C^1_{\loc}([0,\infty))$ by Lemma~\ref{lem:flux}. Yet at
$\rho_i=e^{s_i}$, with $\beta_i=2/(P-\delta_i-1)$, we have
\[
 \rho_i^{n-2}v_i(\rho_i)=h\rho_i^{n-2-\beta_i}\longrightarrow\infty,
 \qquad n-2-\beta_i\longrightarrow \beta_0>0 .
\]
Since $r^{n-2}U(r)$ is bounded, \eqref{eq:X} gives
$\norm{v_i-U}_X\to\infty$.
\end{remark}

\paragraph{Shooting parameters for successive turns.}
Fix $0<\delta<\delta_0$. Set $\mathcal R_0=[0,\bar\nu]$ and
\[
 \mathcal R_k=\{\nu\in\mathcal R_0:\text{the first $k$ descents all end at
 finite positive minima of $x$}\},\qquad k\ge1 .
\]
Then $\mathcal R_{k+1}\subseteq\mathcal R_k$. In particular,
\eqref{eq:coarse} holds at $T_j$ on all of $\mathcal R_{j-1}$.
We take closures relative to $\mathcal R_0$.

\begin{lemma}[Separation of successive turning sets]\label{lem:separate}
Each $\mathcal R_k$ is relatively open and, for $k\ge1$,
\begin{equation}\label{eq:separate}
 \overline{\mathcal R_k}\subseteq\mathcal R_{k-1},\qquad
 \nu\in\overline{\mathcal R_k}\setminus\mathcal R_k
 \quad\Longrightarrow\quad T_k(\nu)=\infty .
\end{equation}
\end{lemma}
\begin{proof}
By \eqref{eq:turn} and Lemmas~\ref{lem:flux} and~\ref{lem:excursion},
the crossings of $h$ and finite zeros are transverse, and positive
minima are nondegenerate. Continuous dependence preserves each finite
sequence of these events, with continuous event times, proving relative
openness.

Take $\nu_*\in\overline{\mathcal R_k}\setminus\mathcal R_k$.
Let $\ell\le k$ be the first index for which the descent does
not end at a finite positive minimum. A finite zero would persist,
contrary to $\nu_*\in\overline{\mathcal R_k}$. Thus $T_\ell(\nu_*)=\infty$
and $x_*(t),E_*(t)\to0$ by Lemma~\ref{lem:excursion}.

Suppose $\ell<k$. Choose a finite time $S>D_\ell(\nu_*)$ so large that
\[
 |E_*(S)|<\eta I_0/16,\qquad C\bar\nu e^{-qS}<\eta I_0/8,
\]
where the uniform tail bound from \eqref{eq:integrable} is
$\int_S^{S'}|F(t)|\dd t\le Ce^{-qS}$ for $S'\ge S$ before the first zero.
Since $\delta>0$ is fixed, such an $S$ exists. On the compact
interval $[D_\ell(\nu_*),S]$, both $x_*$ and $-\dot x_*$ are positive.
Continuity of the preceding events and local continuous dependence
ensure that nearby trajectories are still on their $\ell$th descent
at $S$ with $|E(S)|<\eta I_0/8$.
Choose such a parameter in $\mathcal R_k$. Then $S<T_\ell<T_{\ell+1}$,
and the interval $[S,T_{\ell+1}]$ contains a full excursion. Hence
\begin{align*}
 E(T_{\ell+1})
 &\ge E(S)+\eta\mathcal I_{\ell+1}
             -\bar\nu\int_S^{T_{\ell+1}}|F(t)|\dd t\\
 &\ge E(S)+\eta I_0/2-C\bar\nu e^{-qS}>\eta I_0/4
\end{align*}
by \eqref{eq:coarse}. This contradicts the negative energy
at a positive minimum. Hence $\ell=k$, and \eqref{eq:separate}
follows by nesting.
\end{proof}

The boundary of each nonempty turning set now gives a coefficient
for which the trajectory has a prescribed number of excursions.

\begin{proposition}[Radial solutions with a prescribed number of excursions]
\label{prop:construction}
Fix $q>P$. For some $C_{n,q}>0$ and all sufficiently small
$\delta=P-p>0$, let $N_\delta$ be as in \eqref{eq:count}.
For $1\le k\le N_\delta$, the sets $\mathcal R_k$ are nonempty
and their infima $\lambda_k=\inf\mathcal R_k$ satisfy
\[
 0<\nu_\delta=\lambda_1<\lambda_2<\cdots<\lambda_{N_\delta}<\bar\nu .
\]
Each $\lambda_k$ belongs to $\M_{p,q}$ and gives a fast-decaying
profile whose trajectory has exactly $k$ excursions. Uniformly in
this range of $k$, at $\nu=\lambda_k$ we have
\begin{equation}\label{eq:lambda-bounds}
 \frac{\eta k I_0}{4J_0}\le\lambda_k
 =\eta\,\frac{I(T_k)}{J(T_k)}
 \le\frac{4\eta k I_0}{J_0}.
\end{equation}
For each fixed $k$, $\lambda_k/\nu_\delta\to k$ as $\delta\downarrow0$.
\end{proposition}

\begin{proof}
Take $C_{n,q}=\bar\nu J_0(p_0-1)/(8(n-2)I_0)$ in \eqref{eq:count}.
By \eqref{eq:efparams}, $N_\delta\le\bar\nu J_0/(8\eta I_0)$.
Decrease $\delta_0$ so that $N_\delta\ge3$.
At $\nu=\bar\nu$, whenever the $j$th excursion is defined and
$j\le N_\delta$, \eqref{eq:coarse} gives
\[
 E(T_j)\le 2j\eta I_0-\bar\nu J_0/2\le-\bar\nu J_0/4<0.
\]
The first excursion is always defined. Each negative endpoint
energy forces a positive turn and hence another excursion, by
Lemma~\ref{lem:excursion}. Induction gives
$\bar\nu\in\mathcal R_{N_\delta}$. At $\nu=0$,
$E(T_1)=\eta I(T_1)>0$, so the first descent crosses zero at
a finite time. Transversality gives the same conclusion for all sufficiently small $\nu>0$ at fixed $\delta$.

For each $1\le k\le N_\delta$, relative openness and the two
endpoint properties give $0<\lambda_k<\bar\nu$ and
$\lambda_k\in\overline{\mathcal R_k}\setminus\mathcal R_k$.
By Lemma~\ref{lem:separate}, $T_k(\lambda_k)=\infty$ and, for
$k<N_\delta$, $\lambda_{k+1}\in\mathcal R_k$.
Since $\lambda_k\notin\mathcal R_k$, this gives
$\lambda_k<\lambda_{k+1}$. At $\lambda_k$ the trajectory makes
$k-1$ turns before its final descent. Hence it has exactly $k$
excursions, and Lemma~\ref{lem:tail} gives fast decay.

At the end of this descent $E(T_k)=0$. By \eqref{eq:energy},
$\lambda_k J(T_k)=\eta I(T_k)$. Summing the bounds on $\mathcal I_j$
in \eqref{eq:coarse} for $1\le j\le k$ and applying the bounds
on $J(T_k)$ gives \eqref{eq:lambda-bounds}.
For fixed $k$ we obtain $\lambda_k\to0$, so Proposition~\ref{lem:second}
gives $\lambda_k/\nu_\delta\to k$. For $k=1$ the uniqueness assertion
of Lemma~\ref{lem:tail} gives $\lambda_1=\nu_\delta$ for all
sufficiently small $\delta$.
\end{proof}
\subsection{Proof of Theorem \ref{thm:gap}}\label{sec:proofgap}
\begin{proof}[Part (i)]
By Lemmas~\ref{lem:inverse} and~\ref{lem:localbranch}, $K_q>0$
and the local branch satisfies \eqref{eq:expansion}. In particular,
$\nu_\delta\in\M_{p,q}$ for all sufficiently small $\delta>0$.
To prove that this coefficient is an isolated minimum, we first establish
the stronger gap estimate \eqref{eq:gap} in part~(ii).

Suppose that \eqref{eq:gap} fails for some fixed $\theta\in(0,1)$.
Then there exist $\delta_i\downarrow0$ and coefficients
\[
 \nu_i\in\M_{P-\delta_i,q}\setminus\{\nu_{\delta_i}\},
 \qquad \nu_i\le(2-\theta)\nu_{\delta_i}.
\]
By \eqref{eq:expansion}, $\nu_i\to0$. Proposition~\ref{lem:second}
gives $k_i\ge2$ for all sufficiently large $i$. Hence, by
\eqref{eq:meanA},
\[
 \liminf_{i\to\infty}\frac{\nu_i}{\nu_{\delta_i}}\ge2,
\]
contradicting the upper bound $2-\theta$ for these ratios.
This proves \eqref{eq:gap}.

Taking $\theta=1/2$ in \eqref{eq:gap} shows that $\nu_\delta$
is the isolated minimum of $\M_{p,q}$ for all sufficiently
small $\delta>0$. Uniqueness at $\nu_\delta$ follows from
Lemma~\ref{lem:flux}. This completes the proof of part~(i).

\medskip\noindent\textit{Part (ii).}
By Proposition~\ref{prop:construction} and \eqref{eq:gap} with
$\theta=1/2$, the set $\M_{p,q}\cap[3\nu_\delta/2,\lambda_2]$
contains $\lambda_2$ for all small $\delta$. It is compact since
failure of positivity in this interval entails a finite transverse
zero by Lemma~\ref{lem:flux}, an open condition. By \eqref{eq:gap},
its minimum $\nu_{2,\delta}$ is the least element of
$\M_{p,q}\setminus\{\nu_\delta\}$.
For every fixed $0<\theta<1$, eventually
\[
 2-\theta<\frac{\nu_{2,\delta}}{\nu_\delta}
 \le\frac{\lambda_2}{\nu_\delta}\longrightarrow2 .
\]
This proves \eqref{eq:ratio}. Lemmas~\ref{lem:flux} and~\ref{lem:tail}
give uniqueness in the normalized radial class, strict decrease and fast decay. By \eqref{eq:meanA}
the number of excursions at $\nu_{2,\delta}$ tends to two and hence
equals two for all small $\delta$. We do not need uniqueness of the
coefficient producing two excursions. This completes the proof of part~(ii).

\medskip\noindent\textit{Part (iii).} Fix $M>0$. Since $\kappa(p,q)>0$,
the map $A\mapsto MA^{\kappa(p,q)}$ is a strictly increasing
bijection of $(0,\infty)$ onto itself. By \eqref{eq:change},
the two smallest admissible coefficients therefore correspond
to the two smallest central values of positive radial solutions.
By \eqref{eq:ratio} and the continuity of $\kappa$, as
$\delta\downarrow0$ we have
\[
 \frac{A_{\mathrm{next}}}{A_{\min}}
 =\left(\frac{\nu_{2,\delta}}{\nu_\delta}\right)^{1/\kappa(p,q)}
 \longrightarrow 2^{1/\kappa(P,q)}.
\]
This proves \eqref{eq:central-gap}.
\end{proof}
\subsection{Proof of Theorem \ref{thm:multi}}\label{sec:uniformindices}
\begin{proof}
Take $\nu_{1,\delta}=\lambda_1=\nu_\delta$ and
$\nu_{k,\delta}=\lambda_k$ for $3\le k\le N_\delta$.
For $k=2$ use Theorem~\ref{thm:gap}(ii), so
$\nu_\delta<\nu_{2,\delta}\le\lambda_2<\lambda_3$.
By Proposition~\ref{prop:construction} and, for $k=2$, the proof
of Theorem~\ref{thm:gap}(ii), each profile has fast decay and the
corresponding trajectory has exactly $k$ excursions.
By Lemma~\ref{lem:excursion}, $x(t)=r^{2/(p-1)}v(r)$ has exactly
one local maximum per excursion.
Rescaling by \eqref{eq:change} preserves fast decay and gives distinct
central values $u_{k,\delta}(0)=(\nu_{k,\delta}/M)^{1/\kappa}$,
proving \eqref{eq:count}. For fixed $k$, \eqref{eq:ratio} and
Proposition~\ref{prop:construction} give
$\nu_{k,\delta}/\nu_\delta\to k$. Now \eqref{eq:integer} follows
from \eqref{eq:expansion} and $\kappa(p,q)\to\kappa(P,q)>0$.

To prove \eqref{eq:uniform-k}, let $2\le k\le N_\delta$ vary with
$\delta$ so that $k\delta\to0$. Write $\nu=\nu_{k,\delta}$ and
recall that $d=(k-1)\delta$ and $\sigma=\delta+\nu$.
Since $\nu\le\lambda_k$, \eqref{eq:lambda-bounds} gives $\nu\to0$.
At $T_k=\infty$ the energy vanishes, so \eqref{eq:energy}
and \eqref{eq:coarse} yield
\begin{equation}\label{eq:balance-k}
 \nu J(\infty)=\eta I(\infty),\qquad
 \nu\asymp k\eta,\qquad \sigma\asymp d.
\end{equation}
We estimate the loss in $I(\infty)$ near the minima and the
contribution of the second peak to $J(\infty)$. All estimates
are uniform in $k$. By \eqref{eq:efparams} and the definition
of $\vartheta$ in Theorem~\ref{thm:multi},
\[
 b=\beta_0^2-(\beta-\beta_0)^2,\qquad
 \omega_0=\beta_0\vartheta,\qquad
 0\le\omega-\omega_0=(q-1)(\beta-\beta_0)=O(\delta).
\]

\emph{Step 1. Energies at the minima.}
Write $e_j=-E(T_j)$, so $e_0=e_k=0$ and $0<e_j\le C\nu$
for $1\le j<k$. Let $m=x(T_1)$. On $[D_1,T_1]$,
\eqref{eq:singleE} gives $-\dot x\le \beta_0 x+C\sqrt{\sigma}$.
Integrating and using
$m\le C\sqrt{\sigma}$ gives
$h=x(D_1)\le (m+C\sqrt{\sigma})e^{\beta_0(T_1-D_1)}$.
Since $D_1>0$, we obtain
\begin{equation}\label{eq:turn-time}
 T_1\ge\frac1{2\beta_0}\log(1/\sigma)-C,\qquad
 \int_{T_1}^{\infty}|F(t)|\dd t
 \le C e^{-\omega_0 T_1}\le C\sigma^{\vartheta/2}.
\end{equation}
Here we used the bounds on $z,\dot x$ in Lemma~\ref{lem:flux}.
For $1\le j<k$, we subtract \eqref{eq:energy} at $T_j$ from its
value at infinity. Since $T_j\ge T_1$, \eqref{eq:oneA},
\eqref{eq:balance-k} and \eqref{eq:turn-time} give
\begin{equation}\label{eq:turn-energies}
 e_j=\eta\sum_{i=j+1}^k\mathcal I_i-\nu\int_{T_j}^\infty F(t)\dd t
 =(k-j)\eta I_0+O\bigl(\sigma^2\log(1/\sigma)+\sigma^{1+\vartheta/2}\bigr).
\end{equation}
The error is absolute and uniform even at the last minimum.
For $j=1$, since $\eta/\delta\to \beta_0^2$, it gives
\begin{equation}\label{eq:first-depth}
 e_1=\frac b2 m^2-\frac{m^{p+1}}{p+1}\sim \beta_0^2 I_0 d,
 \qquad m^2\sim 2I_0 d .
\end{equation}

\emph{Step 2. The logarithmic loss near the minima.}
At each interior minimum $T_j$, let $W_-(y)$ and $W_+(y)$ be the
speeds $|\dot x|$ at height $y=x(t)$ on the descent of excursion $j$
and the ascent of excursion $j+1$, respectively. At $T_0=-\infty$
and $T_k=\infty$ only one arc occurs, with $x(T_0)=x(T_k)=0$.
On each open arc,
\[
 \frac{\dd E}{\dd y}=\eta\dot x-\nu e^{-\omega t}z^q=O(\sigma).
\]
For $t\ge0$ this follows from Lemma~\ref{lem:flux}. For $t\le0$,
use $z\le Ce^{(\beta+2)t}$ and $q(\beta+2)-\omega=q+\beta+2>0$.
Since $E(T_j)=-e_j$ and
$|y^{p+1}/(p+1)-y^{P+1}/(P+1)|\le C\delta y$ on $[0,h]$,
integration from $x(T_j)$ gives
\[
 W_\pm(y)^2=V(y)-2e_j+O(\sigma y),\qquad x(T_j)\le y\le h.
\]
It follows that
\[
 \int_{x(T_j)}^h W_\pm(y)\dd y
 =\int_0^h\sqrt{(V(y)-2e_j)_+}\dd y+O(\sigma).
\]
Indeed, $x(T_j)=O(\sqrt\sigma)$. Below a sufficiently large fixed
multiple of $\sqrt\sigma$, both speeds are $O(\sqrt\sigma)$ and
contribute $O(\sigma)$ to their respective integrals. Above this
level, $V(y)-2e_j\ge cy^2$, so the speeds differ by $O(\sigma)$.

Since $h<m_*$, the substitution $\xi=\sqrt{V(y)}$ gives
$\dd y/\dd\xi=1/\beta_0+O(\xi^{P-1})$. The bound
$0\le\xi-\sqrt{(\xi^2-2e_j)_+}\le\min\{\xi,2e_j/\xi\}$
makes the error from the Jacobian $O(e_j)$. Thus
\[
 \begin{aligned}
 \int_0^h\sqrt{V(y)}\dd y-\int_{x(T_j)}^h W_\pm(y)\dd y
 &=\frac1{\beta_0}\int_0^{\sqrt{V(h)}}
   \bigl(\xi-\sqrt{(\xi^2-2e_j)_+}\bigr)\dd\xi+O(\sigma)\\
 &=\frac{e_j}{2\beta_0}\log(1/\sigma)+O(\sigma).
 \end{aligned}
\]
Indeed, direct integration gives $e_j\log(1/e_j)/(2\beta_0)+O(e_j)$
for the integral with prefactor $1/\beta_0$. Since $0\le e_j\le C\sigma$,
$e_j\log(\sigma/e_j)=O(\sigma)$ uniformly, with value zero at $e_j=0$.

Above $h$ the error on each arc is $O(\sigma)$ by Step~1 of the
proof of Proposition~\ref{prop:excursion}. Each interior minimum
contributes twice, while $e_0=e_k=0$. Summing over the $2k$ arcs,
dividing by $kI_0$ and using \eqref{eq:turn-energies}, we obtain
\begin{equation}\label{eq:kinetic-loss}
 \begin{aligned}
 1-\frac{I(\infty)}{kI_0}
 &=\frac{\log(1/\sigma)}{\beta_0 kI_0}\sum_{j=1}^{k-1}e_j+O(\sigma)\\
 &=\frac{(k-1)\eta}{2\beta_0}\log(1/\sigma)+O(\sigma)
 =\frac{n-2}{4}\,d\log(1/d)+O(d).
 \end{aligned}
\end{equation}
Indeed, $\sum_{j=1}^{k-1}(k-j)=k(k-1)/2$ and the error in
\eqref{eq:turn-energies} is $o(\sigma/\log(1/\sigma))$.
The last equality uses $\eta/(2\beta_0)=\delta/(p-1)$,
$\delta\le d$ and $\sigma\asymp d$.

\emph{Step 3. Position of the second peak.}
Let $s_h$ be the second upward crossing time of $h$ and
$\tau_h$ the upward crossing time for $x_0$. Set $\tau=s_h-\tau_h$. By Remark~\ref{rem:second-profile}
and \eqref{eq:ef},
\begin{equation}\label{eq:shifted-peak}
 (x,z,\dot x)(\tau+u)\longrightarrow(x_0,z_0,\dot x_0)(u)
 \qquad\text{locally uniformly in }u\in\R .
\end{equation}
To determine $\tau$, we match the radial fluxes at $T_1$.
Write $\ell_p=n-2-\beta$, so $b=\beta\ell_p$.
As in Lemma~\ref{lem:tail}, $0<z\le 2\beta_0 x$, so $|\dot x|\le Cx$.
Fix $\rho\in(\beta_0/p_0,\beta_0)$, so that $p_0\rho>\max\{\beta,\ell_p\}$
with a fixed margin for small $\delta$. Take $h$ in
\eqref{eq:hchoice} small enough from the outset that
$h^{p_0-1}<(\beta_0^2-\rho^2)/2$. On $[D_1,s_h]$, since $D_1>0$,
\eqref{eq:efsecond} yields
\[
 \ddot x\ge \bigl(b-C\eta-h^{p-1}-C\nu h^{q-1}\bigr)x
 \ge\rho^2 x
\]
for small $\sigma$. Since $\dot x(T_1)=0$, the quotient
$x(t)/\cosh(\rho(t-T_1))$ is nonincreasing on $[D_1,T_1]$ and
nondecreasing on $[T_1,s_h]$. Comparing with its values at $D_1$
and $s_h$, respectively, gives
\begin{equation}\label{eq:valley}
 x(t)\le
 \begin{cases}
  2h e^{-\rho(t-D_1)},&D_1\le t\le T_1,\\
  2h e^{-\rho(s_h-t)},&T_1\le t\le s_h .
 \end{cases}
\end{equation}
Also $\dot x\le\beta x$ gives $s_h-T_1\ge\beta^{-1}\log(h/m)\to\infty$,
so $T_1-\tau\to-\infty$. Let $f(t)=x(t)^p+\nu e^{-\omega t}z(t)^q$. By \eqref{eq:ef},
\begin{equation}\label{eq:two-fluxes}
 \frac{\dd}{\dd t}\bigl(e^{\ell_p t}z\bigr)=e^{\ell_p t}f,\qquad
 \frac{\dd}{\dd t}\bigl(e^{-\beta t}(2\beta_0 x-z)\bigr)=-e^{-\beta t}f .
\end{equation}
The two fluxes $-r^{n-1}v'$ and $2\beta_0 v+rv'$ vanish at zero and
infinity, respectively. Integrating \eqref{eq:two-fluxes} on either
side of $T_1$ and using $z(T_1)=\beta m$ gives
\begin{equation}\label{eq:flux-limits}
 \begin{aligned}
 \frac{\beta m}{2\beta_0}e^{\ell_p T_1}
 &=\frac1{2\beta_0}\int_{-\infty}^{T_1}e^{\ell_p t}f(t)\dd t
 \longrightarrow [n(n-2)]^{\beta_0},\\
 \frac{\ell_p m}{2\beta_0}e^{\beta(\tau-T_1)}
 &=\frac1{2\beta_0}\int_{T_1-\tau}^{\infty}e^{-\beta u}f(\tau+u)\dd u
 \longrightarrow 1 .
 \end{aligned}
\end{equation}

For the first limit, $f$ is bounded for $t\le0$ by the center
estimates in Lemma~\ref{lem:flux}. Since $D_1=O(1)$ by local
convergence, \eqref{eq:valley} bounds $e^{\ell_p t}f(t)$ by
$Ce^{-(p_0\rho-\ell_p)t}$ on $[0,T_1]$. For the second limit,
on $[T_1-\tau,\tau_h]$ we have $x(\tau+u)\le Ce^{\rho u}$
and $\tau+u\ge T_1>0$. Thus the integrand is bounded by
$Ce^{(p_0\rho-\beta)u}$ there and by $Ce^{-\beta u}$ for
$u\ge\tau_h$. The exponents have uniform positive margins.
By dominated convergence, using Lemma~\ref{lem:flux} on the
first interval and \eqref{eq:shifted-peak} on the second, the
limits in \eqref{eq:flux-limits} are the corresponding integrals
for the critical bubble. The two limits follow from
$\lim_{r\to\infty}(-r^{n-1}U'(r))/(2\beta_0)=[n(n-2)]^{\beta_0}$
and $U(0)=1$, respectively.

By \eqref{eq:first-depth} and \eqref{eq:flux-limits}, both $T_1$
and $\tau-T_1$ are $O(\log(1/d))$. Hence
\[
 \ell_p T_1+\beta(\tau-T_1)
 =\beta_0\tau+O(\delta\log(1/d))=\beta_0\tau+o(1).
\]
Multiplying the two limits in \eqref{eq:flux-limits} and using
$\beta\ell_p\to\beta_0^2$ and \eqref{eq:first-depth}, we obtain
\begin{equation}\label{eq:second-phase}
 e^{-\beta_0\tau}\sim\frac{m^2}{4[n(n-2)]^{\beta_0}}
 \sim b_n d .
\end{equation}
Here $I_0=[n(n-2)]^{n/2}\B(n/2,n/2)/(2n)$ by the substitution
$r^2/[n(n-2)]$ in the radial integral for $I_0$ in
Lemma~\ref{lem:energy}.

\emph{Step 4. Contribution of the second peak to $J(\infty)$.}
We first show that for every fixed $q>P$,
\begin{equation}\label{eq:gradient-first}
 J(T_1)=J_0+O(\sigma).
\end{equation}
On $(0,1]$, \eqref{eq:flux} gives
$|v'(r)-U'(r)|/r\le C(\sigma+\sup_{0\le s\le r}|v(s)-U(s)|)$.
Since $v(0)=U(0)$, Gronwall's inequality gives
$|v-U|+|v'-U'|/r\le C\sigma$.
Since $|v'|+|U'|\le Cr$ and $\beta\ge\beta_0$, the radial density
$r^{2\beta+1}|v'|^q(\beta v+rv')$ differs from its critical
counterpart by at most $C\sigma r^{n-1+q}(1+|\log r|)$.
Thus $\int_{-\infty}^0|F-F_0|\dd t=O(\sigma)$.

On $[0,T_1]$, the functions $x,z,|\dot x|$ and their critical
counterparts are bounded by $Ce^{-\rho t}$ by \eqref{eq:valley},
$D_1=O(1)$ and \eqref{eq:critical-arc}.
Let $Y=|x-x_0|+|z-z_0|$. The critical linear part in \eqref{eq:ef}
has eigenvalues $\pm\beta_0$ and the parameter errors are $O(\sigma)$.
Variation of constants gives
\[
 e^{-\beta_0 t}Y(t)\le C\sigma+
 C\int_0^t(x(u)+x_0(u))^{p-1}e^{-\beta_0 u}Y(u)\dd u .
\]
Since $(x+x_0)^{p-1}$ has uniformly bounded integral, Gronwall's
inequality and \eqref{eq:ef} give $Y+|\dot x-\dot x_0|\le C\sigma e^{\beta_0 t}$.
Consequently,
\[
 |F-F_0|\le C\sigma e^{-\omega_0t}
 \bigl(e^{(\beta_0-q\rho)t}+t e^{-(q+1)\rho t}\bigr).
\]
Since $q\rho>\beta_0$, the integral is $O(\sigma)$.
Finally, \eqref{eq:critical-arc} and \eqref{eq:turn-time} yield
\[
 \int_{T_1}^\infty |F_0|\dd t
 \le C e^{-(\omega_0+(q+1)\beta_0)T_1}
 \le C\sigma^{(\vartheta+q+1)/2}=o(\sigma).
\]
This proves \eqref{eq:gradient-first}.

We next estimate the contribution after the first minimum.
For $P<q\le2$ (hence $n\ge7$), $\omega_0\le \beta_0$ and
\begin{equation}\label{eq:weighted-tail}
 e^{\omega\tau}\bigl(J(\infty)-J(T_1)\bigr)
 =\int_{T_1-\tau}^\infty e^{-\omega u}
 z(\tau+u)^q\dot x(\tau+u)\dd u
 \longrightarrow J_0 .
\end{equation}
Indeed, \eqref{eq:shifted-peak} gives local convergence of the
integrand to $F_0(u)$. For $T_1-\tau\le u\le\tau_h$,
\eqref{eq:valley} bounds its absolute value by
$Ce^{((q+1)\rho-\omega)u}$, where $(q+1)\rho-\omega\ge c>0$. For $u\ge\tau_h$ the bound
$Ce^{-\omega_0 u}$ from Lemma~\ref{lem:flux} covers all subsequent
peaks, independently of their number. This proves \eqref{eq:weighted-tail}
by dominated convergence. Since $(\omega-\omega_0)\tau=o(1)$,
\eqref{eq:second-phase} gives
\[
 \frac{J(\infty)-J(T_1)}{J_0}\sim (b_n d)^\vartheta,\quad P<q\le2.
\]
For $q>2$ we have $\omega_0>\beta_0$. The same integrable bounds with
weight $e^{-\beta_0 u}$ give
$\int_{T_1}^\infty e^{-\beta_0 t}z^q|\dot x|\dd t\le Ce^{-\beta_0\tau}$.
It follows that
\[
 |J(\infty)-J(T_1)|\le C e^{-\beta_0\tau}e^{-(\omega_0-\beta_0)T_1}=o(d).
\]
At $q=2$, $\omega=\beta$ and $\vartheta=1$, so the contribution after $T_1$ is
$O(d)$ and the logarithmic term in \eqref{eq:kinetic-loss} dominates.

\emph{Step 5. Relative error in the coefficients.}
By \eqref{eq:balance-k},
\[
 \frac{\nu}{k\nu_\delta}
 =\frac{\eta I_0}{\nu_\delta J_0}\,
  \frac{I(\infty)}{kI_0}\,\frac{J_0}{J(\infty)} .
\]
The first factor is $1+O(\delta)$ by \eqref{eq:expansion},
\eqref{eq:efparams} and \eqref{eq:A0}. For $q\ge2$ the last
factor is $1+O(d)$ by Step~4, so \eqref{eq:kinetic-loss}
gives the first line of \eqref{eq:uniform-k}. For $P<q<2$,
we have $0<\vartheta<1$ and $d\log(1/d)=o(d^\vartheta)$.
Thus the first two factors are $1+o(d^\vartheta)$, while the third is
$1-(b_n d)^\vartheta+o(d^\vartheta)$. This proves \eqref{eq:uniform-k}.
The $O(d)$ constant depends only on $n,q$. Since $d\le k\delta\le2d$
and the limits hold along every admissible sequence with $k\delta\to0$,
the remainder is uniform in $k$.
\end{proof}

\Needspace{8\baselineskip}
\section*{Acknowledgements}
This work was supported by the Natural Science Foundation of Heilongjiang
Province (Grant No.~PL2025A006) and the Program for Young Talents of Basic
Research in University of \mbox{Heilongjiang} Province (Grant No.~YQJH2025116). AI tools assisted with mathematical exploration and manuscript preparation. The authors carefully revised and verified all AI-assisted content and take responsibility for the entire manuscript, including all mathematical statements and proofs.



\end{document}